%% file: main.tex
\documentclass[11pt]{amsart}
\usepackage[T1]{fontenc}
\usepackage{lmodern}
\usepackage{amssymb}
\usepackage{mathrsfs}
\usepackage{tikz}
\usepackage[hidelinks]{hyperref}

\numberwithin{equation}{section}
\newtheorem{theorem}{Theorem}[section]
\newtheorem{proposition}[theorem]{Proposition}
\newtheorem{lemma}[theorem]{Lemma}
\newtheorem{corollary}[theorem]{Corollary}

\theoremstyle{definition}
\newtheorem{definition}[theorem]{Definition}

\newtheorem{notation}[theorem]{Notation}
\newtheorem{example}[theorem]{Example}
\theoremstyle{remark}

\theoremstyle{plain}

\newcommand{\OK}{\mathcal O_K}
\newcommand{\OC}{\mathcal O_C}
\newcommand{\Sph}{\mathbb S}
\newcommand{\Zp}{\mathbf Z_p}
\newcommand{\Qp}{\mathbf Q_p}
\newcommand{\fS}{\mathfrak S}
\newcommand{\Ainf}{A_{\mathrm{inf}}}
\newcommand{\BdR}{B_{\mathrm{dR}}}
\newcommand{\Bcrys}{B_{\mathrm{crys}}}
\newcommand{\Rob}{\widetilde{\mathcal R}_{C^\flat}}

\DeclareMathOperator{\Perf}{Perf}

\DeclareMathOperator{\RHom}{RHom}
\DeclareMathOperator{\THH}{THH}
\DeclareMathOperator{\TC}{TC}
\DeclareMathOperator{\TP}{TP}

\DeclareMathOperator{\HH}{HH}
\DeclareMathOperator{\HC}{HC}
\DeclareMathOperator{\HP}{HP}
\DeclareMathOperator{\can}{can}
\DeclareMathOperator{\fib}{fib}
\DeclareMathOperator{\cofib}{cofib}
\DeclareMathOperator{\Hom}{Hom}

\DeclareMathOperator{\map}{map}
\DeclareMathOperator{\Mod}{Mod}
\DeclareMathOperator{\Ind}{Ind}

\DeclareMathOperator{\gr}{gr}
\DeclareMathOperator{\im}{im}
\DeclareMathOperator{\rank}{rank}
\DeclareMathOperator{\Gal}{Gal}

\DeclareMathOperator{\Fun}{Fun}
\newcommand{\Sp}{\mathrm{Sp}}
\newcommand{\Mot}{\mathrm{Mot}^{\mathrm{loc}}}
\newcommand{\Catperf}{\mathrm{Cat}^{\mathrm{perf}}}
\newcommand{\TCref}{\operatorname{TC}^{\mathrm{ref}}}
\newcommand{\TCmref}{\operatorname{TC}^{-,\mathrm{ref}}}
\newcommand{\TPref}{\operatorname{TP}^{\mathrm{ref}}}
\newcommand{\KTCref}{L_{K(1)}\operatorname{TC}^{\mathrm{ref}}}

\DeclareMathOperator{\Ext}{Ext}
\DeclareMathOperator{\coker}{coker}

\allowdisplaybreaks[1]

\title{$p$-adic periods of categories}
\date{11 December 2026}
\author{Keiho Matsumoto}
\address{Department of Mathematics, School of Science, Osaka University,
1-1 Machikaneyama-cho, Toyonaka, Osaka 560-0043, Japan}
\subjclass[2020]{Primary 14F30, 19D55; Secondary 14A22, 11F80}

\begin{document}
\begin{abstract}
In this paper, we study \(p\)-adic Hodge theory for smooth proper
categories. Let \(K\) be a complete discretely valued field of mixed characteristic
\((0,p)\) with perfect residue field. In earlier work we attached
crystalline representations of \(G_K\) to smooth proper
\(\mathcal O_K\)-linear categories using the Breuil--Kisin module
structure on topological negative cyclic homology. Here we
develop the corresponding theory for smooth proper \(K\)-linear
categories, using Scholze's refined topological cyclic homology and
Efimov's rigidity of localizing motives. For a smooth proper
\(K\)-linear category \(\mathcal T\), we prove that the groups
\(\pi_i L_{K(1)}\operatorname{TC}^{\mathrm{ref}}(\mathcal T_C;\mathbf
Z_p)[1/p]\) are de Rham representations of \(G_K\) whose de Rham
modules are the periodic cyclic homology groups
\(\operatorname{HP}_i(\mathcal T/K)\) with the Hodge filtration coming
from negative cyclic homology. As a consequence we obtain a
noncommutative Hodge--Tate decomposition in terms of Hochschild
homology. We also give an independent proof of a result mentioned by
Scholze in his talk in Bonn in September 2024: the crystalline
representations of our earlier work depend only on the generic fibre.
\end{abstract}
\maketitle
\tableofcontents

\input{sec1-intro}
\input{sec2-motives}
\input{sec3-derham}
\input{sec3-arithmetic}

\bibliographystyle{amsplain}
\bibliography{references}
\end{document}

%% file: sec1-intro.tex
\section{Introduction}
\label{sec:intro}

In this paper we study \(p\)-adic Hodge theory for noncommutative
algebraic varieties, that is, for smooth proper stable
\(\infty\)-categories over \(p\)-adic fields. We prove a noncommutative de Rham comparison
theorem and a noncommutative Hodge--Tate decomposition. We also give an
independent proof of a result mentioned by Scholze in his talk
\cite{ScholzeTalk}: the crystalline representations constructed in our
earlier work \cite{Matsu25} depend only on the generic fibre
(Theorem~\ref{thm:intro-independence}).

\begin{notation}\label{not:intro}
Throughout the paper \(p\) is a prime, \(K\) is a complete discretely
valued extension of \(\Qp\) with perfect residue field \(k\), as in
\cite[Notation~1.1]{Matsu25}. Then \(K\) is
finite and totally ramified over \(K_0\), and \(K/\Qp\) is finite if and only if
\(k\) is finite; this is assumed only where stated.
\(\OK\) is its ring of integers, \(\pi\) a uniformizer,
\(C=\widehat{\overline K}\), \(\OC\) its ring of integers and
\(G_K=\Gal(\overline K/K)\). We write \(K_0=W(k)[1/p]\),
\(\fS=W(k)[[z]]\) and \(E(z)\in\fS\) for the Eisenstein polynomial of
\(\pi\). We use \(\Ainf=W(\OC^\flat)\), \(\theta\colon\Ainf\to\OC\), a
generator \(\xi\) of \(\ker\theta\), \(q=[\xi\bmod p]\),
\(\mu=[\epsilon]-1\), \(t=\log[\epsilon]\), and Fontaine's rings
\(\BdR^+\subset\BdR\) and \(\Bcrys\) \cite{Fontaine}. For a stable
category \(\mathcal T\) we write \(\THH(\mathcal T;\Zp)\) for its
\(p\)-completed topological Hochschild homology, \(\TC^-\), \(\TP\) and
\(\TC\) for negative, periodic and ordinary topological cyclic homology
\cite{NSCyclotomic}, and \(\HH\), \(\HC^-\), \(\HP\) for Hochschild, negative
cyclic and periodic cyclic homology. Conventions are fixed in
Section~\ref{sec:prelim}.
\end{notation}

\subsection{Background}
Let \(X\) be a smooth proper variety over \(K\). The \(p\)-adic
\'etale cohomology \(H^n_{\mathrm{et}}(X_C,\Qp)\) is a de Rham
representation of \(G_K\), with \(D_{\mathrm{dR}}=H^n_{\mathrm{dR}}(X/K)\)
and the Hodge filtration; this is due to Faltings \cite{Faltings} and was
extended to proper smooth rigid analytic varieties by Scholze
\cite[Corollary~1.8]{ScholzeRigid}. Taking the graded pieces gives the Hodge--Tate
decomposition
\[
 H^n_{\mathrm{et}}(X_C,\Qp)\otimes_{\Qp}C\simeq
 \bigoplus_{i+j=n}H^j(X,\Omega^i)\otimes_KC(-i).
\]
If \(X\) has good reduction, the representation is crystalline
\cite{Faltings}, and if \(X\) has semistable reduction, it is
semistable \cite{Tsuji99}; see also \cite[Theorem~1.1]{TsujiSurvey}.
Bhatt--Morrow--Scholze gave an integral
refinement of these comparisons through \(\Ainf\)- and Breuil--Kisin
cohomology, and computed it through topological Hochschild homology
\cite{BMS1,BMS2}.

Noncommutative algebraic geometry replaces \(X\) by its category of perfect
complexes, and more generally studies smooth proper stable categories.
Periodic cyclic homology plays the role of de Rham cohomology, Hochschild
homology that of Hodge cohomology, and the noncommutative
Hodge-to-de Rham degeneration of Kaledin \cite[Theorem~5.4]{Kaledin17},
reproved by Mathew \cite[Theorem~1.1]{Mathew}, is the analogue of Hodge theory
(Theorem~\ref{thm:kaledin}). On the \'etale side, Thomason's theorem
\cite{Thomason} relates \(K(1)\)-local \(K\)-theory to \(p\)-adic \'etale
cohomology, so \(K(1)\)-local \(K\)-theory and topological cyclic homology are
the natural noncommutative counterparts of \'etale cohomology.

In \cite{Matsu25} we constructed, for a smooth proper \(\OK\)-linear
category \(\mathcal T_0\), a Breuil--Kisin module structure on
\(\pi_i\TC^-(\mathcal T_0/\Sph[z];\Zp)\) for large \(i\), a Breuil--Kisin
\(G_K\)-module structure in the sense of Gao \cite{Gao} on its dual, and
showed that its \'etale realization
\(T_{\Ainf}(\pi_i\TC^-(\mathcal T_0/\Sph[z];\Zp)^\vee)\) is a lattice in a
crystalline representation, with \(D_{\mathrm{crys}}\) given by
the dual of \(\pi_i\TP(\mathcal T_{0,k};\Zp)[1/p]\)
\cite[Theorems~1.9 and 1.11]{Matsu25}. This is
a noncommutative version of the crystalline comparison theorem. If
\(\mathcal T_{0,C}\) has a geometric realization in the sense of Orlov,
the \'etale realization above is isomorphic, as a \(G_K\)-module, to
\(\Hom_{\Zp}(\pi_iL_{K(1)}K(\mathcal T_{0,C}),\Zp)\) for large \(i\)
\cite[Theorem~1.11(2)]{Matsu25}.

\subsection{Motivation}
This paper has three motivations.
First, the representation of \cite{Matsu25} is defined using the integral
model \(\mathcal T_0\), and it is natural to ask whether it depends only on
the generic fibre \(\mathcal T_K\). We answer this question
(Theorem~\ref{thm:intro-independence}) by using the refinement of
topological cyclic homology discussed by Scholze in his talk
\cite{ScholzeTalk}, which is made possible by Efimov's theorem that the
category of localizing motives is dualizable \cite{EfimovRigidity}.

Second, by Theorem~\ref{thm:intro-independence}, when \(\mathcal T\) has a
smooth proper model over \(\OK\), the crystalline representations of
\cite{Matsu25} are recovered from the \(K(1)\)-localization
\(L_{K(1)}\TC^{\mathrm{ref}}(\mathcal T_C;\Zp)\) of refined topological
cyclic homology. Since \(L_{K(1)}\TC^{\mathrm{ref}}(\mathcal T_C;\Zp)\) is
defined without any integral model, it is natural to regard it as the
\'etale realization of an arbitrary smooth proper \(K\)-linear category
\(\mathcal T\). A natural question is then
whether this realization satisfies a noncommutative analogue of de Rham
\(p\)-adic Hodge theory: is it a de Rham representation of \(G_K\), with
\(D_{\mathrm{dR}}\) given by periodic cyclic homology and the Hodge
filtration? We answer this question affirmatively
(Theorems~\ref{thm:intro-derham} and~\ref{thm:intro-hodge-tate}).

Third, Shunsuke Kano considered the question whether one can attach a zeta
function to a dg category. The zeta functions which he considered are
analogues of the Selberg zeta function. An algebraic answer to this
question would be an \(L\)-function of a smooth proper category over a
number field, and this was the starting point of the study of
noncommutative crystalline \(p\)-adic Hodge theory in \cite{Matsu25}.
However, the construction of \cite{Matsu25} gives local information only
at the places where the category has a smooth proper integral model. The
de Rham comparison theorem of this paper removes this assumption. Let
\(\mathcal T\) be a smooth proper category over a number field \(F\), and
let \(v\) be a finite place of \(F\). Applying
Corollary~\ref{cor:pst} to \(K=F_v\) and to the base change
\(\mathcal T_{F_v}\), we obtain for each \(i\) a Weil--Deligne
representation and a local factor at \(v\), and they are invariant under
exact equivalences. These local factors define a formal Euler product
for \(\mathcal T\) over all finite places.
If \(\mathcal T_{F_v}\) has a smooth proper model \(\mathcal T_0\) over
\(\OK\) with \(K=F_v\), then by Theorem~\ref{thm:generic-independence} the
representation at \(v\) is crystalline with
\(D_{\mathrm{crys}}\simeq\pi_i\TP(\mathcal T_{0,k};\Zp)[1/p]\), so the
local factor at \(v\) is given by the Frobenius on the periodic topological
cyclic homology of the reduction. Tabuada \cite{TabuadaWeil} defined
\(L\)-functions of smooth proper dg categories over \(\mathbf Q\) with
good reduction at every prime, by using the periodic topological cyclic
homology of the reductions and its cyclotomic Frobenius. Therefore our
construction generalizes that of Tabuada to arbitrary number fields and to
places of bad reduction, where no integral model is assumed.

\subsection{Main theorems}
Let \(\mathcal T\) be a small idempotent-complete smooth proper \(K\)-linear
stable category and \(\mathcal T_C\) its base change to \(C\). Following
Scholze and Efimov, any localizing invariant of \(\OC\)-linear categories
has a refinement to \(C\)-linear categories, defined through nuclear
presentations of localizing motives (Section~\ref{subsec:refined}). We
consider the refinement \(\KTCref(\mathcal T_C;\Zp)\) of
\(L_{K(1)}\TC(-;\Zp)\); if \(\mathcal T_C\) has a smooth proper model
\(\mathcal T_0\) over \(\OC\), then
\(\KTCref(\mathcal T_C;\Zp)\simeq L_{K(1)}\TC(\mathcal T_0;\Zp)\)
(Proposition~\ref{prop:generic-descent}). The group \(G_K\) acts on
\(\pi_i\KTCref(\mathcal T_C;\Zp)\) through its action on \(C\).

For \(j\in\mathbf Z\) let
\(\mathrm{Fil}^j\HP_i(\mathcal T/K)=\im(\HC^-_{i+2j}(\mathcal T/K)\to\HP_i(\mathcal
T/K))\) be the Hodge filtration, the map being multiplication by the
\(j\)-th power of the Euler class of degree \(-2\).

\begin{theorem}[Theorem~\ref{thm:derham}]\label{thm:intro-derham}
For every \(i\in\mathbf Z\), \(\pi_i\KTCref(\mathcal T_C;\Zp)[1/p]\) is a
finite-dimensional continuous de Rham representation of \(G_K\), natural
in exact \(K\)-linear functors. There is a natural \(G_K\)-equivariant
isomorphism
\[
 \pi_i\KTCref(\mathcal T_C;\Zp)[1/p]\otimes_{\Qp}\BdR\simeq
 \HP_i(\mathcal T/K)\otimes_K\BdR
\]
identifying \(\pi_i\KTCref(\mathcal T_C;\Zp)[1/p]\otimes\BdR^+\) with
\(\sum_jt^{-j}(\mathrm{Fil}^j\HP_i(\mathcal T/K)\otimes_K\BdR^+)\). In particular
\(D_{\mathrm{dR}}(\pi_i\KTCref(\mathcal T_C;\Zp)[1/p])\simeq\HP_i(\mathcal
T/K)\) as filtered vector spaces.
\end{theorem}

The main point is a bounded, or
overconvergent, version of the negative and periodic terms of refined
topological cyclic homology over the ring \(A^\dagger_q\), on which the
canonical map and the linearized Frobenius are already equivalences for
dualizable motives (Theorem~\ref{thm:bounded-comparison}). We choose a
representative of a fixed vector at a finite radius \(r\). For this
choice of \(r\), we can specialize the representative at \(\xi_a\) for
all sufficiently large \(a\). The maps between successive completions
then give an element of the completion at
\(\xi_1\), which we identify using periodic cyclic homology. We also describe the \'etale
\((\varphi,\Gamma_K)\)-module of the representation by the periodic term
over the extended Robba ring (Theorem~\ref{thm:phi-gamma}). Combining
Theorem~\ref{thm:intro-derham} with the Kaledin--Mathew degeneration
theorem gives:

\begin{theorem}[Theorem~\ref{thm:hodge-tate}]\label{thm:intro-hodge-tate}
There is a natural \(G_K\)-equivariant isomorphism
\[
 \pi_i\KTCref(\mathcal T_C;\Zp)[1/p]\otimes_{\Qp}C\simeq
 \bigoplus_{j\in\mathbf Z}\HH_{i+2j}(\mathcal T/K)\otimes_KC(-j).
\]
\end{theorem}

For \(\mathcal T=\Perf(X)\) the Hochschild--Kostant--Rosenberg
comparison \cite{HKR1962,KellerHCSchemes,WeibelHodgeHC}
identifies the summands on the right with the Hodge cohomology
summands in the classical decompositions for the cohomological degrees
\(2m-i\) with twist \(m\). A term \(H^b(X,\Omega^a)\) has
filtration index \(j=a-m\).
Berger's \(p\)-adic monodromy theorem, which
holds for any perfect residue field, shows that these representations are
potentially semistable; when \(k\) is finite, every smooth proper
\(K\)-linear category therefore has Weil--Deligne representations and local
factors at \(p\) (Corollary~\ref{cor:pst}).

\begin{theorem}[Theorem~\ref{thm:generic-independence}]
\label{thm:intro-independence}
Let \(\mathcal T_0\) be a smooth proper \(\OK\)-linear
category with generic fibre \(\mathcal T\). For all large \(i\) there is a
\(G_K\)-equivariant isomorphism
\[
 T_{\Ainf}\bigl(\pi_i\TC^-(\mathcal T_0/\Sph[z];\Zp)^\vee\bigr)[1/p]\simeq
 \bigl(\pi_i\KTCref(\mathcal T_C;\Zp)[1/p]\bigr)^\vee .
\]
In particular the crystalline representations of \cite{Matsu25} depend only
on \(\mathcal T\).
\end{theorem}

\subsection{Strategy of the proof}
\label{subsec:intro-strategy}
In this subsection, we explain the idea of the proof of
Theorem~\ref{thm:intro-derham}. Let \(M\) be the motive of
\(\mathcal T_C\). It is dualizable, since \(\mathcal T\) is smooth and
proper.

Firstly, we recall Fontaine's map \(\theta\colon\Ainf\to\OC\)
\cite{Fontaine}. Every element of \(\Ainf=W(\OC^\flat)\) is uniquely
written as \(\sum_{n\geq0}p^n[x_n]\) with \(x_n\in\OC^\flat\), and we have
\[
 \theta\Bigl(\sum_{n\geq0}p^n[x_n]\Bigr)=\sum_{n\geq0}p^nx_n^\sharp ,
\]
where \(x^\sharp\in\OC\) is the first component of
\(x\in\OC^\flat=\lim_{y\mapsto y^p}\OC\). The map \(\theta\) is surjective,
and its kernel is generated by \(\xi\). The ring \(\BdR^+\) is the
completion of \(\Ainf[1/p]\) at \(\ker\theta\). For \(a\geq0\), we put
\(\theta_a=\theta\circ\varphi^{-a}\). The kernel of \(\theta_a\) is generated
by \(\xi_a=\varphi^a(\xi)\), and the completion of \(\Ainf[1/p]\) at \(\xi_a\)
is identified with \(\BdR^+\) by \(\varphi^{-a}\).

The representation \(\pi_i\KTCref(M;\Zp)[1/p]\) of
Theorem~\ref{thm:intro-derham} and periodic cyclic homology appear on two
different sides. On the one hand, the lattice \(\pi_i\KTCref(M;\Zp)\) is
recovered from a module over \(W(C^\flat)=(\Ainf[1/q])^\wedge_p\) with a
Frobenius. Indeed, by
Proposition~\ref{prop:K1-fibre}, \(\KTCref(M;\Zp)\) is the fibre of
\(\can-\varphi\) from \(\TCmref(M;\Zp)[1/q]^\wedge_p\) to
\(\TPref(M;\Zp)[1/q]^\wedge_p\). Here \(\can\) is invertible, and hence the
homotopy groups of \(\TPref(M;\Zp)[1/q]^\wedge_p\) carry the bijective
semilinear endomorphism \(\Psi=\varphi\can^{-1}\). Since these homotopy
groups are finite over \(W(C^\flat)\) (Theorem~\ref{thm:perfection}),
Lang's lemma (Lemma~\ref{lem:lang}) gives
\[
 \pi_i\TPref(M;\Zp)[1/q]^\wedge_p\simeq
 W(C^\flat)\otimes_{\Zp}\pi_i\KTCref(M;\Zp),
\]
where \(\pi_i\KTCref(M;\Zp)\) is the \(\Psi\)-fixed \(\Zp\)-submodule. On the
other hand, periodic cyclic homology and its Hodge filtration appear after
completion at \(\xi_a\) for \(a\geq1\). For \(a=1\), by
Proposition~\ref{prop:first-divisor}, the cyclotomic Frobenius identifies
\(\pi_i\TPref(M;\Zp)^\wedge_{\xi_1,\mathbf Q}\) with the lattice
\[
 \sum_jt^{-j}\bigl(\mathrm{Fil}^j\HP_i(\mathcal T/K)\otimes_K\BdR^+\bigr).
\]

These two sides do not meet directly, for the following two reasons.
Firstly, there is no continuous map \(W(C^\flat)\to C\) extending
\(\theta_a\colon\Ainf[1/q]\to C\). For example, the element
\(\sum_{j\geq0}p^j[\bar q^{-j^2}]\) lies in
\(W(C^\flat)\). Let \(v_C\) be a valuation of \(C\). Then the \(j\)-th term
of \(\sum_jp^j\theta_a([\bar q^{-j^2}])\) has valuation
\(jv_C(p)-j^2v_C(\theta_a(q))\), and this tends to \(-\infty\).
In fact \(\xi_a\) is a unit in \(W(C^\flat)\), so completion at \(\xi_a\)
gives zero on modules over \(W(C^\flat)\). Secondly, the
Frobenius does not act on a single completion at \(\xi_a\). Indeed, since
\(\varphi(\xi_a)=\xi_{a+1}\), the Frobenius maps the completion at \(\xi_a\)
to the completion at \(\xi_{a+1}\). Thus we cannot form the
\(\Psi\)-fixed \(\Zp\)-submodule \(\pi_i\KTCref(M;\Zp)\) on one copy of
\(\BdR^+\).

The ring \(A^\dagger_q=\bigcup_{r\geq1}A_r\), where
\(A_r=(\Ainf[p/q^r])^\wedge_p[1/q]\), lies between the two sides. We
normalize the valuation of \(C^\flat\) by \(v(\bar q)=1\). By
Lemma~\ref{lem:bounded-rings}, the ring \(A_r\) consists of the Witt
expansions \(\sum_jp^j[x_j]\) in \(W(C^\flat)\) with
\(v(x_j)+rj\to+\infty\). In other words, the valuations of the Witt
coordinates may become negative, but at most linearly in \(j\). Thus
\(A_r\) is a subring of \(W(C^\flat)\), and the \(p\)-adic completion of
\(A^\dagger_q\) is \(W(C^\flat)\). On the other hand, for \(x\in C^\flat\),
we have \(v_C(\theta_a([x]))=v(x)\,v_C(\theta_a(q))\). Thus the \(j\)-th term
of \(\theta_a(\sum_jp^j[x_j])\) has valuation
\[
 j\bigl(v_C(p)-r\,v_C(\theta_a(q))\bigr)+\bigl(v(x_j)+rj\bigr)v_C(\theta_a(q)).
\]
If \(\theta_a(q)^r\) divides \(p\), then this tends to \(+\infty\), and
\(A_r\) maps to the completion of \(\Ainf[1/p]\) at \(\xi_a\)
(Proposition~\ref{prop:one-sided}~(2)). Since
\(v_C(\theta_a(q))=v_C(\theta(q))/p^a\), for every \(r\) this holds for all
sufficiently large \(a\). Moreover, the Frobenius maps \(A_r\) into
\(A_{pr}\), and we have \(\theta_{a+1}\circ\varphi=\theta_a\) and
\(\theta_{a+1}(q)^{pr}=\theta_a(q)^r\). Thus Frobenius relates the
specialization of \(A_r\) at \(\xi_a\) to that of \(A_{pr}\) at
\(\xi_{a+1}\). If \(r'\geq r\) and both specializations at \(\xi_a\)
are defined, then the specialization from \(A_r\) factors through
that from \(A_{r'}\), since the map \(A_r\to A_{r'}\) sends \(p/q^r\)
to \(q^{r'-r}(p/q^{r'})\).
This is similar to the maps \(\varphi^{-n}\) from overconvergent rings
to \(\BdR^+\) for large \(n\) in the work of Berger \cite{Berger}.

Therefore we construct the bounded negative and periodic terms
\(\TCmref(M;\Zp)^\dagger\) and \(\TPref(M;\Zp)^\dagger\) over \(A^\dagger_q\)
(Definition~\ref{def:bounded-charts}). Let \(Z\) be the value of \(\TC^-\) or
\(\TP\) on a term of the nuclear presentation of \(M\). This is a
\(p\)-complete module over \(\TC^-(\OC;\Zp)\) or over \(\TP(\OC;\Zp)\). We
adjoin a polynomial variable \(U_r\) of degree zero to \(Z\), we impose the
relation \(q^rU_r=p\), and we put
\[
 T_r(Z)=\bigl(Z[U_r]/(q^rU_r-p)\bigr)^\wedge_p[1/q],
\]
where \(Z[U_r]/(q^rU_r-p)\) denotes the cofiber of multiplication by
\(q^rU_r-p\) on \(Z[U_r]\). Thus \(U_r\) plays the role of \(p/q^r\). For
\(Z=\TP(\OC;\Zp)\), the homotopy group of \(T_r(Z)\) in degree zero is
\(A_r=(\Ainf[p/q^r])^\wedge_p[1/q]\). The bounded terms are the colimits of
the values of \(T_r\) over \(r\) and over the terms of the nuclear
presentation.

\begin{figure}[ht]
\centering
\begin{tikzpicture}[>=stealth,every node/.style={align=center},scale=0.95,transform shape]
\node (top) at (-3.4,2.4)
 {\(\pi_i\TPref(M;\Zp)^\dagger\)\\
  {\footnotesize over \(A^\dagger_q\) with Frobenius \(\Psi\)}};
\node (radius) at (3.4,2.4)
 {\(\pi_i X_r(M)\)\\
  {\footnotesize over \(A_r\), \(r\geq r_0(M)\)}};
\node (left) at (-3.4,0)
 {\(\pi_i\TPref(M;\Zp)[1/q]^\wedge_p\)\\
  {\footnotesize over \(W(C^\flat)\)}\\[2pt]
  {\footnotesize \(\Psi\)-fixed \(\Zp\)-submodule:}\\
  {\footnotesize \(\pi_i\KTCref(M;\Zp)\)}};
\node (right) at (3.4,0)
 {\(\pi_i\TPref(M;\Zp)^\wedge_{\xi_a,\mathbf Q}\)\\
  {\footnotesize over \(\BdR^+\) via \(\varphi^{-a}\)}};
\node (low) at (3.4,-2.6)
 {\(\pi_i\TPref(M;\Zp)^\wedge_{\xi_1,\mathbf Q}\)\\[2pt]
  {\footnotesize \(\simeq\sum_jt^{-j}\bigl(\mathrm{Fil}^j\HP_i(\mathcal T/K)\otimes_K\BdR^+\bigr)\)}};
\draw[->] (radius.west) -- (top.east);
\draw[->] (top.south) -- node[left,font=\footnotesize]{\(p\)-completion} (left.north);
\draw[->] (radius.south) -- node[right,font=\footnotesize]
 {specialization at \(\xi_a\)\\ if \(\theta_a(q)^r\mid p\)} (right.north);
\draw[->] (right.south) -- node[left,font=\footnotesize]
 {\((\varphi_{b+1}\can_b^{-1})^{-1}\)\\ \(b=a-1,\ldots,1\)} (low.north);
\end{tikzpicture}
\caption{\(p\)-completion and specialization at \(\xi_a\).}
\label{fig:strategy}
\end{figure}
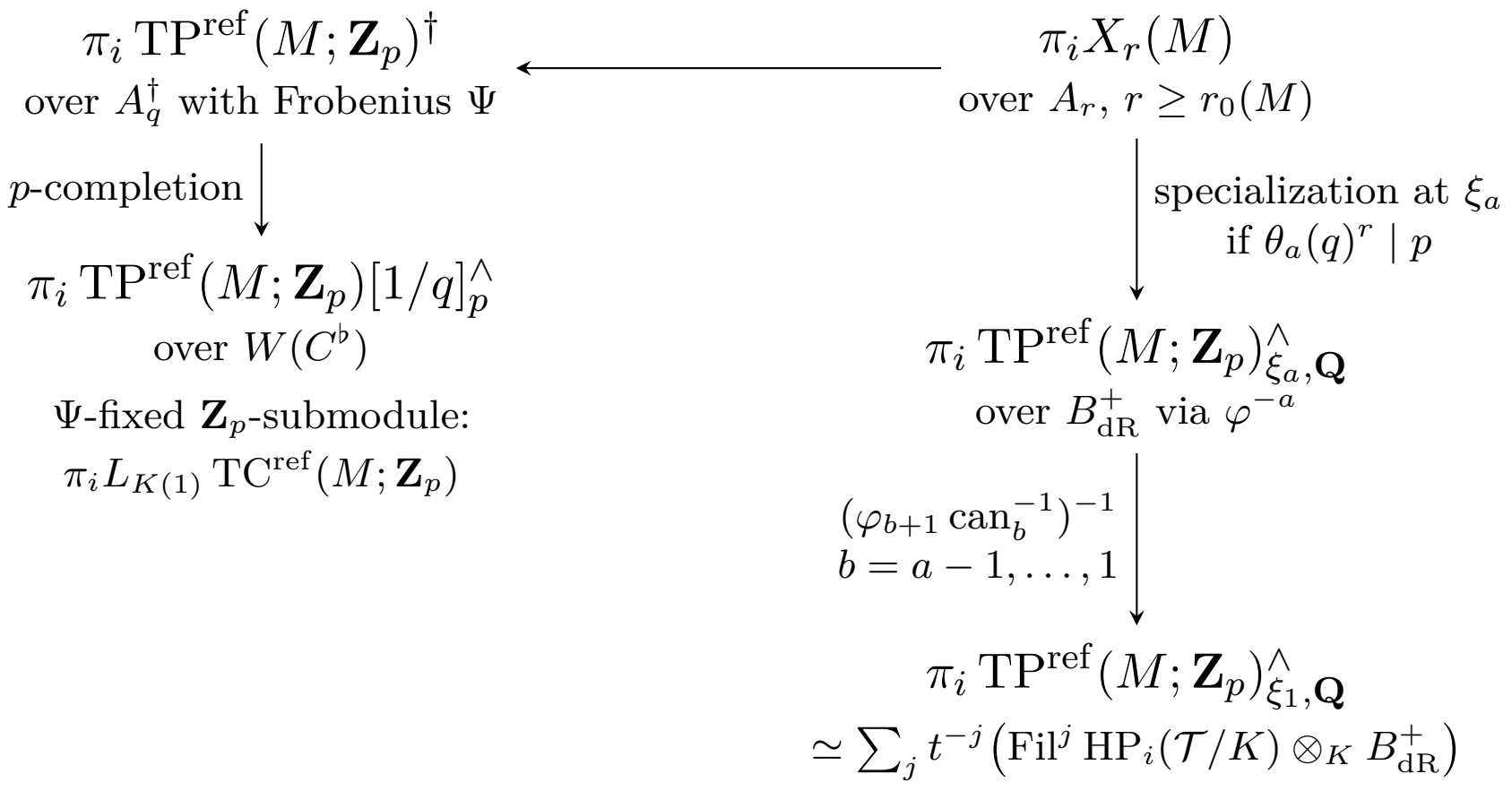

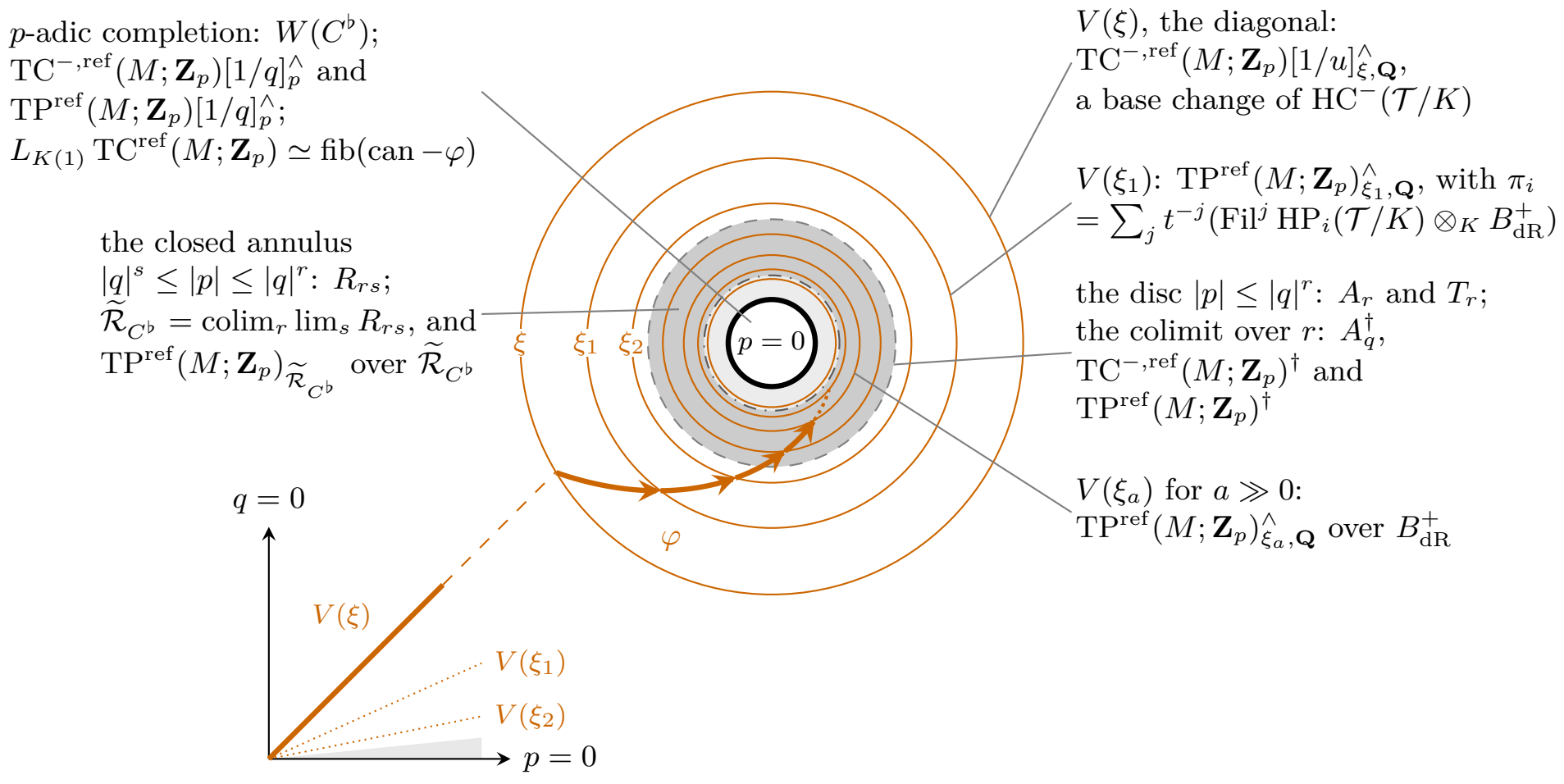
\begin{figure}[ht]
\centering
\begin{tikzpicture}[>=stealth,scale=0.78,transform shape,
 lab/.style={font=\footnotesize,align=left,inner sep=1pt},
 lead/.style={gray,thin},
 orb/.style={orange!80!black}]
\fill[gray!15] (0,0) circle (1.28);
\fill[gray!40,even odd rule] (0,0) circle (1.28) (0,0) circle (0.7);
\draw[gray,dashed] (0,0) circle (1.28);
\draw[gray!70!black,dash dot] (0,0) circle (0.7);
\foreach \a in {0,...,6}
 \draw[orb] (0,0) circle ({0.45+2.15*0.68^\a});
\foreach \a in {0,...,3}
 \draw[orb,line width=1.2pt,->,domain=\a:\a+1,samples=20,variable=\t]
  plot ({211+22*\t}:{0.45+2.15*0.68^\t});
\draw[orb,thick,densely dotted,domain=4:5,samples=20,variable=\t]
 plot ({211+22*\t}:{0.45+2.15*0.68^\t});
\node[orb,font=\footnotesize,fill=white,inner sep=1pt] at (243:2.3) {\(\varphi\)};
\foreach \a/\n in {0/\xi,1/\xi_1,2/\xi_2}
 \node[orb,font=\scriptsize,fill=white,inner sep=0.5pt]
  at (180:{0.45+2.15*0.68^\a}) {\(\n\)};
\draw[very thick,fill=white] (0,0) circle (0.45);
\node[font=\scriptsize] at (0,0) {\(p=0\)};
\fill[gray!18] (-5.2,-4.3) -- (-3.0,-4.3) -- (-3.0,-4.08) -- cycle;
\draw[->] (-5.2,-4.3) -- (-2.7,-4.3) node[right,font=\footnotesize]{\(p=0\)};
\draw[->] (-5.2,-4.3) -- (-5.2,-1.9) node[above,font=\footnotesize]{\(q=0\)};
\draw[orb,densely dotted] (-5.2,-4.3) -- (-3.0,-3.31) node[right,font=\scriptsize]{\(V(\xi_1)\)};
\draw[orb,densely dotted] (-5.2,-4.3) -- (-3.0,-3.86) node[right,font=\scriptsize]{\(V(\xi_2)\)};
\draw[orb,very thick] (-5.2,-4.3) -- (-3.4,-2.5);
\node[orb,font=\scriptsize,above left] at (-4.0,-3.1) {\(V(\xi)\)};
\draw[orb,dashed] (-3.4,-2.5) -- (-2.23,-1.33);
\node[lab,anchor=east] (A) at (-3.0,2.6)
 {\(p\)-adic completion: \(W(C^\flat)\);\\
  \(\TCmref(M;\Zp)[1/q]^\wedge_p\) and\\
  \(\TPref(M;\Zp)[1/q]^\wedge_p\);\\
  \(\KTCref(M;\Zp)\simeq\fib(\can-\varphi)\)};
\draw[lead] (A.east) -- (135:0.3);
\node[lab,anchor=east] (F) at (-3.0,0.3)
 {the closed annulus\\ \(\lvert q\rvert^s\leq\lvert p\rvert\leq\lvert q\rvert^r\): \(R_{rs}\);\\
  \(\Rob=\operatorname*{colim}_r\lim_sR_{rs}\), and\\
  \(\TPref(M;\Zp)_{\Rob}\) over \(\Rob\)};
\draw[lead] (F.east) -- (160:1.02);
\node[lab,anchor=west] (E) at (3.1,2.9)
 {\(V(\xi)\), the diagonal:\\
  \(\TCmref(M;\Zp)[1/u]^\wedge_{\xi,\mathbf Q}\),\\
  a base change of \(\HC^-(\mathcal T/K)\)};
\draw[lead] (E.west) -- (30:2.6);
\node[lab,anchor=west] (D) at (3.1,1.45)
 {\(V(\xi_1)\): \(\TPref(M;\Zp)^\wedge_{\xi_1,\mathbf Q}\), with \(\pi_i\)\\
  \(=\sum_jt^{-j}(\mathrm{Fil}^j\HP_i(\mathcal T/K)\otimes_K\BdR^+)\)};
\draw[lead] (D.west) -- (15:1.91);
\node[lab,anchor=west] (B) at (3.1,-0.1)
 {the disc \(\lvert p\rvert\leq\lvert q\rvert^r\): \(A_r\) and \(T_r\);\\
  the colimit over \(r\): \(A^\dagger_q\),\\
  \(\TCmref(M;\Zp)^\dagger\) and\\ \(\TPref(M;\Zp)^\dagger\)};
\draw[lead] (B.west) -- (-10:1.28);
\node[lab,anchor=west] (C) at (3.1,-1.75)
 {\(V(\xi_a)\) for \({a\gg0}\):\\
  \(\TPref(M;\Zp)^\wedge_{\xi_a,\mathbf Q}\) over \(\BdR^+\)};
\draw[lead] (C.west) -- (-20:0.91);
\end{tikzpicture}
\caption{Where the objects in the proof of
Theorem~\ref{thm:intro-derham} live, modelled on a picture in Scholze's
talk \cite{ScholzeTalk}.}
\label{fig:picture}
\end{figure}

Figures~\ref{fig:strategy} and~\ref{fig:picture} summarize the proof.
Firstly, let \(X_r(M)\) denote the bounded periodic term at radius \(r\).
In Proposition~\ref{prop:formal-duals}, we use the dualizability of \(M\)
to construct these spectra for \(r\geq r_0(M)\) and prove that
\[
 \TPref(M;\Zp)^\dagger\simeq\operatorname*{colim}_{r\geq r_0(M)}X_r(M).
\]
Each \(\pi_iX_r(M)\) is finite over \(A_r\), and increasing \(r\) amounts
to extension of scalars. Thus \(\pi_i\TPref(M;\Zp)^\dagger\) is finite
over \(A^\dagger_q\), and its base change to \(W(C^\flat)\) is
\(\pi_i\TPref(M;\Zp)[1/q]^\wedge_p\) (Theorem~\ref{thm:perfection}).

Secondly, the canonical map and the linearized Frobenius are
equivalences on the bounded terms even before \(p\)-completion
(Theorem~\ref{thm:bounded-comparison}). After \(p\)-completion this follows
from the invertibility of \(u\) and \(v\) once \(q\) is inverted.
Thus \(\Psi=\varphi^\dagger(\can^\dagger)^{-1}\) acts on
\(\pi_i\TPref(M;\Zp)^\dagger\), and Lang's lemma gives
\[
 \pi_i\TPref(M;\Zp)^\dagger\simeq A^\dagger_q\otimes_{\Zp}\pi_i\KTCref(M;\Zp)
\]
(see \eqref{eq:fixed-lattice}). Hence every element of
\(\pi_i\KTCref(M;\Zp)\) has a representative in \(\pi_iX_r(M)\) for some \(r\).

Thirdly, we fix such an \(r\) and specialize the representative at
\(\xi_a\). This is possible for all sufficiently large \(a\), since
\(\theta_a(q)^r\mid p\) (Theorem~\ref{thm:perfection}~(3)).
Two representatives
agree at some common radius, so their specializations agree for all
sufficiently large \(a\). The isomorphisms
\(\varphi_{b+1}\can_b^{-1}\) of Proposition~\ref{prop:divisor-transport}
relate the specializations at consecutive divisors. Applying their
inverses gives an element of the completion at \(\xi_1\), independent of
the representative and of \(a\). There, Proposition~\ref{prop:first-divisor}
describes the completion by periodic cyclic homology. This gives the
isomorphism of Theorem~\ref{thm:intro-derham}
(Section~\ref{subsec:proof-derham}).

\subsection{Organization}
In Section~\ref{sec:prelim} we recall localizing motives, Efimov's
dualizability and rigidity, and refined invariants, and fix our conventions
on \(\THH\), \(\TC^-\), \(\TP\) and \(\TC\). In Section~\ref{sec:derham} we
prove the noncommutative de Rham comparison, the Hodge--Tate decomposition
and the independence of the integral model.

\subsection*{Use of AI}
Claude Opus 5.5 (Anthropic) was of great help in drafting and revising the English text of this paper.
GPT-6.2 Astra (OpenAI), used through ChatGPT, was helpful for computations of the $p$-adic periods in Section~3.
The author checked all mathematical content and all computations, and takes full responsibility for this paper.

\subsection*{Acknowledgments}
Discussions with Hui Gao were very helpful for my understanding of $p$-adic periods and $p$-adic representations.
I thank Shunsuke Kano, from whom I received the original motivation for this theory.
I also thank Shane Kelly for valuable advice.
I am grateful to Peter Scholze for his talk~\cite{ScholzeTalk}, which was an important motivation for this work, and for his kind reply concerning the attribution of Theorem~\ref{thm:intro-independence}.
This work was supported by JSPS KAKENHI Grant Number JP25KJ0210.

%% file: sec2-motives.tex
\section{Localizing motives and refined topological cyclic homology}
\label{sec:prelim}

In this section, we recall two inputs of this paper. The first one is
Efimov's theorem that the category of localizing motives is dualizable,
and in fact rigid \cite{EfimovLarge,EfimovRigidity}. The second one is
the refinement of localizing invariants, which is made possible by the
first one. Scholze described the refinement of topological negative
cyclic homology over perfectoid rings in the abstract of \cite{ScholzeTalk}.
For the refinement of localizing invariants, see Efimov
\cite[\S12]{EfimovRigidity} and Meyer--Wagner \cite{MW}. We
also fix our conventions on \(\THH\), \(\TC^-\), \(\TP\) and \(\TC\), and
we recall the computation of these invariants for perfectoid rings by
Bhatt--Morrow--Scholze \cite{BMS2}.

\subsection{Conventions on categories}
Let \(R\) be an \(\mathbb E_\infty\)-ring. We write \(\Catperf_R\) for
the \(\infty\)-category of small idempotent-complete \(R\)-linear stable
\(\infty\)-categories, as in \cite[Definitions~1.4--1.5]{Matsu25}. An object
\(\mathcal T\) of \(\Catperf_R\) is called \emph{proper} if its mapping
spectra are perfect
\(R\)-modules, and \emph{smooth} if the identity bimodule is a compact
object of \(\Ind(\mathcal T^{\mathrm{op}}\otimes_R\mathcal T)\). For a
map \(R\to R'\) of \(\mathbb E_\infty\)-rings, we write \(\mathcal T_{R'}\)
for the idempotent completion of \(\Perf(R')\otimes_{\Perf(R)}\mathcal
T\). In particular, for a \(K\)-linear category \(\mathcal T\), we write
\(\mathcal T_C\) for its base change to \(C\).

Let \(\Bbbk\) be a field of characteristic zero, and let
\(\mathcal T\in\Catperf_{\Bbbk}\). We write \(\HH(\mathcal T/\Bbbk)\) for the
Hochschild homology of \(\mathcal T\) with its circle action, and we put
\[
 \HC^-(\mathcal T/\Bbbk)=\HH(\mathcal T/\Bbbk)^{hS^1},\qquad
 \HP(\mathcal T/\Bbbk)=\HH(\mathcal T/\Bbbk)^{tS^1}.
\]
Let \(\tau\in\pi_{-2}\HC^-(\Bbbk/\Bbbk)\) be the Euler class of the circle.
Then \(\HP(\mathcal T/\Bbbk)\simeq\HC^-(\mathcal T/\Bbbk)[\tau^{-1}]\)
by \cite[Corollary~I.4.3]{NSCyclotomic} (see also the proof of
\cite[Proposition~4.2]{Mathew}). The filtration below does not depend
on the sign of \(\tau\).

\begin{definition}\label{def:hodge-filtration}
For \(\mathcal T\in\Catperf_{\Bbbk}\) and \(i,j\in\mathbf Z\), we put
\[
 \mathrm{Fil}^j\HP_i(\mathcal T/\Bbbk)=\im\bigl(\tau^j\colon\HC^-_{i+2j}(\mathcal T/\Bbbk)
       \longrightarrow\HP_i(\mathcal T/\Bbbk)\bigr).
\]
\end{definition}

The filtration \(\mathrm{Fil}^\bullet\) is a noncommutative analogue of the Hodge
filtration. Indeed, let \(X\) be a smooth proper scheme over \(\Bbbk\). By
Keller's trace map \cite[Theorem~5.2]{KellerHCSchemes} and the
Hochschild--Kostant--Rosenberg theorem for mixed complexes
\cite[(3.2) and Theorem~3.3]{WeibelHodgeHC}, we have
\[
 \HP_i(\Perf(X)/\Bbbk)\simeq\prod_nH^{2n-i}_{\mathrm{dR}}(X/\Bbbk).
\]
In the factor indexed by \(n\), a differential form of degree \(a\)
appears with the exponent \(a-n\) of \(\tau\). Thus, on this factor, the
filtration \(\mathrm{Fil}^j\) is the Hodge filtration \(\mathrm{Fil}^{n+j}_{\mathrm{Hdg}}\).

The following theorem is the degeneration of the noncommutative
Hodge-to-de Rham spectral sequence. It was conjectured by
Kontsevich--Soibelman and proved by Kaledin \cite[Theorem~5.4]{Kaledin17}.
Kaledin's earlier proof \cite[Theorem~5.5]{Kaledin08} assumes that the dg
algebra is concentrated in nonnegative degrees. A short proof using
topological Hochschild homology was given by Mathew
\cite[Theorem~1.1]{Mathew}.

\begin{theorem}[Kaledin, Mathew]\label{thm:kaledin}
Let \(\Bbbk\) be a field of characteristic zero and \(\mathcal T\) a smooth
proper \(\Bbbk\)-linear category. Then the noncommutative Hodge-to-de Rham
spectral sequence \(\HH_*(\mathcal T/\Bbbk)((\tau))\Rightarrow\HP_*(\mathcal
T/\Bbbk)\) degenerates. Equivalently, \(\HC^-(\mathcal T/\Bbbk)\) is
noncanonically equivalent, as a module over \(\HC^-(\Bbbk/\Bbbk)\), to
\(\HH(\mathcal T/\Bbbk)\otimes_{\Bbbk}\HC^-(\Bbbk/\Bbbk)\).
\end{theorem}

\begin{proposition}\label{prop:hodge-graded}
Let \(\mathcal T\) be smooth proper over \(\Bbbk\). The filtration
\(\mathrm{Fil}^\bullet\HP_i(\mathcal T/\Bbbk)\) is finite, exhaustive and separated,
and evaluation along \(\HC^-\to\HH\) induces a natural isomorphism
\[
 \gr^j_{\mathrm{Fil}}\HP_i(\mathcal T/\Bbbk)\simeq\HH_{i+2j}(\mathcal T/\Bbbk).
\]
\end{proposition}

\begin{proof}
By smoothness, the diagonal bimodule of \(\mathcal T\) belongs to the
thick subcategory generated by the representable bimodules. Taking
Hochschild homology with coefficients in a bimodule is exact and, by
the Yoneda lemma, sends a representable bimodule to a mapping complex
of \(\mathcal T\). These complexes are perfect over \(\Bbbk\) by
properness. Thus \(\HH(\mathcal T/\Bbbk)\) is perfect.

By reducing the negative cyclic complex modulo the Euler class, we obtain
the cofiber sequence
\[
 \Sigma^{-2}\HC^-\xrightarrow{\tau}\HC^-\longrightarrow\HH .
\]
By Theorem~\ref{thm:kaledin}, multiplication by \(\tau\) is injective on
\(\pi_*\HC^-\). The noncanonical splitting in that theorem identifies
\(\mathrm{Fil}^j\HP_i\) with the sum of the terms \(\HH_{i+2a}\tau^a\) for \(a\geq j\).
For fixed \(i\), only finitely many of these terms are nonzero as
\(a\) varies in \(\mathbf Z\). Hence the filtration is finite, exhaustive
and separated.

Let us prove the formula for the graded pieces. A class of
\(\mathrm{Fil}^j\HP_i\) has a unique preimage under \(\tau^j\) in \(\HC^-_{i+2j}\), and
we evaluate it in \(\HH_{i+2j}\). Put \(d=i+2j\). Then the above cofiber
sequence gives the exact sequence
\[
 \HC^-_{d+2}\xrightarrow{\tau}\HC^-_d\longrightarrow\HH_d
   \longrightarrow\HC^-_{d+1}\xrightarrow{\tau}\HC^-_{d-1}.
\]
Since multiplication by \(\tau\) is injective, the last arrow is
injective, and hence the evaluation is surjective. The kernel of the
evaluation is the image of the first arrow, which maps onto
\(\mathrm{Fil}^{j+1}\HP_i\) under \(\tau^j\). Thus we obtain the isomorphism
\(\gr^j_{\mathrm{Fil}}\HP_i\simeq\HH_{i+2j}\), which is natural for maps of Hochschild
complexes.
\end{proof}

\subsection{Some general facts on stable categories}
\label{subsec:general-facts}
We fix our conventions on mapping spectra and formal ind-objects.
We then collect some facts on derived completeness, cofibers of
scalars, ghosts and monoidal functors used in Section~\ref{sec:derham}.
We also study quasi-idempotents \(t\) satisfying \(t^2=x^dt\) and give
a criterion for the image of \(t\) to be finitely generated after
inverting \(x\).

Let \(\mathcal E\) be a stable monoidal category with unit
\(\mathbf 1\). If \(X\) is a module or a bimodule over an algebra in
\(\mathcal E\), we write \(\mathrm{For}(X)\) for its underlying object in
\(\mathcal E\), and we often consider the mapping spectrum
\(\map_{\mathcal E}(\mathbf 1,\mathrm{For}(X))\). This is different from
the mapping spectrum from the unit in the category of modules or
bimodules.

A map of spectra, or of module spectra, is called a \emph{ghost} if it
induces zero on all homotopy groups. A ghost need not be
nullhomotopic.

Next, we fix our notation on formal ind-objects. Let \(\mathcal D\) be a
stable category, let \(\mathcal A\) be \(\Ind(\mathcal D)\) or a
localization of it, and let \(j\colon\mathcal D\to\mathcal A\) denote the
embedding as constant ind-objects, followed by the localization when \(\mathcal A\) is a
localization of \(\Ind(\mathcal D)\). We form the ind-category in a larger
universe when \(\mathcal D\) is presentable. Let \(x\) be a scalar of
degree \(d\) acting on an object \(X\) of \(\mathcal A\). We write
\(X[1/x]\) for the colimit
\[
 X\xrightarrow{\,x\,}\Sigma^{-d}X\xrightarrow{\,x\,}\Sigma^{-2d}X
   \xrightarrow{\,x\,}\cdots
\]
formed in \(\mathcal A\), and we say that \(x\) is \emph{inverted
formally}. For \(X=j(X_0)\), this is the formal colimit
\(\operatorname*{colim}_nj(\Sigma^{-nd}X_0)\), which is different from
\(j(X_0[1/x])\) in general, while mapping out of a compact object of
\(\mathcal A\) commutes with this colimit. On the other hand, we call
\(\lim_nX/x^n\), formed in \(\mathcal A\), the \emph{internal}
\(x\)-completion of \(X\). We use this term to stress that the limit is
taken in \(\mathcal A\), and not after applying \(\map(\mathbf 1,-)\).

The following lemma is a form of the derived Nakayama lemma
\cite[Tag~0G1U]{StacksProper}.

\begin{lemma}\label{lem:complete-detection}
Let \(R\) be an \(\mathbb E_\infty\)-ring, let \(x\in\pi_*R\), and let
\(f\colon M\to N\) be a map of derived \(x\)-complete \(R\)-modules. If
\(f/x\colon M/x\to N/x\) is an equivalence, then \(f\) is an equivalence.
\end{lemma}

\begin{proof}
The cofiber of \(f\) is derived \(x\)-complete, and \(x\) acts invertibly
on it since its quotient by \(x\) vanishes. Hence it is the limit of the
tower given by multiplication by \(x\), and this limit vanishes.
\end{proof}

We use the following elementary fact on cofibers of scalars many times.

\begin{lemma}\label{lem:square-zero}
Let \(\mathcal C\) be a stable category, and let \(x\) be a natural
endomorphism of the identity functor of the homotopy category of
\(\mathcal C\) which commutes with \(\Sigma\); for instance, \(\mathcal C\)
is a category of modules over an \(\mathbb E_\infty\)-ring \(R\), or an
\(R\)-linear category such as a formal ind-category of \(R\)-modules, and
\(x\) is multiplication by an element of \(\pi_0R\). For an object \(Z\),
let \(Z/x\) be the cofiber of \(x_Z\colon Z\to Z\).
\begin{enumerate}
\item The endomorphism \(x_{Z/x}\) of \(Z/x\) satisfies \(x_{Z/x}^2=0\).
\item If every map \(\Sigma Z\to Z/x\) is zero, then \(x_{Z/x}=0\), and
hence the cofiber of \(x_{Z/x}\) is \(Z/x\oplus\Sigma Z/x\).
\end{enumerate}
\end{lemma}

\begin{proof}
Let \(i\colon Z\to Z/x\) and \(\partial\colon Z/x\to\Sigma Z\) be the maps of
the cofiber sequence. By naturality, \(x_{Z/x}\circ i=i\circ x_Z=0\) and
\(\partial\circ x_{Z/x}=(\Sigma x_Z)\circ\partial=0\). The first equality
gives \(x_{Z/x}=g\circ\partial\) for some \(g\colon\Sigma Z\to Z/x\), and then
the second gives \(x_{Z/x}^2=g\circ\partial\circ x_{Z/x}=0\). Under the
assumption of (2), \(g=0\).
\end{proof}

We also record two facts on ghosts. The second assertion of the
following lemma is the ghost lemma of Christensen.

\begin{lemma}\label{lem:ghosts}
Let \(R\) be an \(\mathbb E_\infty\)-ring.
\begin{enumerate}
\item Let \(s\) be an endomorphism of an \(R\)-module \(M\) which is a
ghost, and let \(x\in\pi_*R\). Then the square of the endomorphism of
\(M/x\) induced by \(s\) is a ghost. Similarly, for a tower \((M_n)_n\) of
\(R\)-modules with a compatible family of endomorphisms \(s_n\) which are
ghosts, the square of the induced endomorphism of \(\lim_nM_n\) is a
ghost.
\item Let \(M\) be an \(R\)-module such that the graded
\(\pi_*R\)-module \(\pi_*M\) has projective dimension at most \(\delta\).
Then every composite
\(M\to M_1\to\cdots\to M_{\delta+1}\) of \(\delta+1\) ghosts of
\(R\)-modules is nullhomotopic.
\end{enumerate}
\end{lemma}

\begin{proof}
Let us prove (1). Let \(0\to A\to B\to C\to0\) be an exact sequence of
abelian groups, and let \(s\) be an endomorphism of it which is zero on
\(A\) and on \(C\). Then \(s(B)\subset A\), and hence \(s^2=0\) on \(B\). We
apply this to the exact sequences
\[
 \begin{aligned}
 0\to\coker\bigl(x\colon\pi_{k-|x|}M\to\pi_kM\bigr)&\to\pi_k(M/x)\\
 &\to\ker\bigl(x\colon\pi_{k-1-|x|}M\to\pi_{k-1}M\bigr)\to0
 \end{aligned}
\]
and to the Milnor sequences
\[
 0\to{\lim_n}^1\pi_{k+1}M_n\to\pi_k\lim_nM_n\to\lim_n\pi_kM_n\to0 .
\]
Thus we obtain (1).

Next, we prove (2). By \cite[\S7.3]{Christensen}, retracts of sums of
shifts of \(R\) and ghosts form a projective class in the homotopy
category of \(R\)-modules. This projective class generates, and its
relative \(\Ext\)-groups are \(\Ext_{\pi_*R}(\pi_*M,\pi_*N)\) by
\cite[Theorem~7.11]{Christensen}. Hence \(M\) has relative projective
dimension at most \(\delta\) by \cite[Proposition~4.6]{Christensen}, and
length at most \(\delta+1\) by \cite[Proposition~4.7]{Christensen}. Thus
the claim follows from \cite[Theorem~3.5]{Christensen}. Concretely, one
realizes a graded projective resolution of \(\pi_*M\) by cofiber
sequences of \(R\)-modules, and a ghost out of each term factors through
the connecting map.
\end{proof}

We also need a finiteness criterion for the images of endomorphisms
\(t\) with \(t^2=x^dt\). We apply it to the homotopy groups of complete
module spectra. Let \(Z\) be a module over an \(\mathbb E_\infty\)-ring
\(R\), and let \(x\in\pi_0R\). If \(Z\) is derived \(x\)-complete, then each
\(\pi_kZ\) is a derived \(x\)-complete \(\pi_0R\)-module. Indeed, by the
Milnor sequence for the tower \(\cdots\xrightarrow{x}Z\xrightarrow{x}Z\),
the limit and the first derived limit of
\(\cdots\xrightarrow{x}\pi_kZ\xrightarrow{x}\pi_kZ\) vanish.

\begin{lemma}\label{lem:quasi-idempotent}
Let \(A\) be a commutative ring, let \(x\in A\), and assume that \(A\) is
derived \(x\)-complete. Let \(V\) be a derived \(x\)-complete
\(A\)-module, and let \(t\) be an \(A\)-linear endomorphism of \(V\) with
\(t^2=x^dt\) for some \(d\geq0\). We put \(I=t(V)\). Let \(e\geq1\) and
\(n>d+e\) be integers, and let \(J\subset I\) be a finitely generated
submodule such that
\[
 x^eI\subset J+x^nV.
\]
Then we have \(x^{d+e}I\subset t(J)\). In particular,
\(I[1/x]=t(J)[1/x]\) is finitely generated over \(A[1/x]\).
\end{lemma}

\begin{proof}
Since \(t^2=x^dt\), we have \(t(I)=x^dI\). Applying \(t\) to the assumed
inclusion, we obtain
\[
 x^{d+e}I\subset t(J)+x^nI .
\]
We put \(Q=I/t(J)\) and \(N=x^{d+e}Q\). By the above inclusion, we have
\(N\subset x^nQ=x^{n-d-e}N\subset xN\), and hence \(N=xN\). Derived
\(x\)-complete \(A\)-modules form a weak Serre subcategory
\cite[Tag~091U]{StacksProper}. Since \(A\) is derived \(x\)-complete and
\(J\) is finitely generated, the modules \(I\), \(t(J)\), \(Q\) and \(N\) are
derived \(x\)-complete; for instance, \(t(J)\) is the image of a map
\(A^{\oplus m}\to V\). By the derived Nakayama lemma
\cite[Tag~09B9]{StacksProper}, the equality \(N/xN=0\) implies \(N=0\).
Thus we have \(x^{d+e}I\subset t(J)\). Since
\(t(J)\subset t(I)=x^dI\subset I\), we obtain \(I[1/x]=t(J)[1/x]\).
\end{proof}

In Section~\ref{sec:derham} we will use the following lemma to represent
projectors after formal inversion of a scalar.

\begin{lemma}\label{lem:quasi-idempotent-representative}
Let \(R\) be an \(\mathbb E_\infty\)-ring, let \(x\in\pi_0R\), and let
\(\mathcal D\) be a full subcategory of \(R\)-modules which contains \(R\),
is closed under finite colimits, and has a symmetric monoidal structure
\(\widehat\otimes\) with unit \(R\) for which the inclusion into
\(R\)-modules is lax monoidal. For instance, if \(R\) is derived complete
for an ideal in \(\pi_0 R\), we may take the derived complete modules for
that ideal with the completed tensor product. Put \(\mathcal A=\Ind(\mathcal D)[1/x]\),
let \(\bar j\colon\mathcal D\to\mathcal A\) be the constant functor followed
by formal inversion of \(x\), and let \(X\) be a dualizable object of
\(\mathcal A\) such that \(X\) and \(X^\vee\) are retracts of \(\bar j(Z)\) and
\(\bar j(V)\) with \(Z,V\in\mathcal D\).
\begin{enumerate}
\item There are \(d\geq0\) and an endomorphism \(t\) of \(Z\) with
\(t^2\simeq x^dt\) such that \(\bar j(t)\) is \(x^d\) times the projector of
\(\bar j(Z)\) onto \(X\).
\item Let \(n\geq1\). Suppose that \(Z/x^n\) is the colimit of a filtered
diagram \((Z_{n,\alpha})\) of \(R\)-modules, and that the natural map
\((Z/x^n)\otimes_RV\to(Z/x^n)\widehat\otimes V\) given by the lax
monoidal structure is an equivalence. Then the
composite \(Z\xrightarrow{t}Z\to Z/x^n\) factors through some \(Z_{n,\alpha}\).
\item Let \(Q\) be a compact \(R\)-module. Then every object of the
localizing subcategory of \(R\)-modules generated by \(Q\) is the colimit
of a filtered diagram of objects of \(\operatorname{Thick}(Q)\).
\end{enumerate}
\end{lemma}

\begin{proof}
Firstly, we prove (1). Since constants are compact in \(\Ind(\mathcal D)\),
maps in \(\mathcal A\) between constants are computed by the colimit along
multiplication by \(x\). Thus, after multiplying by powers of \(x\), the
coevaluation and the evaluation of \(X\), composed with the retractions, are
represented by maps \(c\colon R\to Z\widehat\otimes V\) and
\(e\colon V\widehat\otimes Z\to R\). Let \(t_0\) be the composite
\[
 Z\xrightarrow{c\otimes1}Z\widehat\otimes V\widehat\otimes Z
 \xrightarrow{1\otimes e}Z .
\]
By the triangle identity, \(\bar j(t_0)\) is \(x^{d_0}\) times the projector for
some \(d_0\). Since the projector is idempotent, \(t_0^2-x^{d_0}t_0\) is
killed by a power \(x^k\). Thus \(t=x^kt_0\) satisfies \(t^2\simeq x^dt\)
with \(d=d_0+k\).

Next, we prove (2). It suffices to treat \(t_0\), since \(t=x^kt_0\).
Reducing \(c\) modulo \(x^n\) in its first factor, we obtain a map
\[
 \bar c\colon R\longrightarrow(Z/x^n)\widehat\otimes V\simeq(Z/x^n)\otimes_RV
 \simeq\operatorname*{colim}_\alpha Z_{n,\alpha}\otimes_RV .
\]
Since \(R\) is compact as an \(R\)-module, \(\bar c\) factors through
\(Z_{n,\alpha}\otimes_RV\) for some \(\alpha\). The two ways of applying the
lax monoidal maps to the three factors \(Z/x^n,V,Z\) agree by
associativity. By naturality for \(e\) and the comparison in the
assumption, the composite of \(t_0\) with the reduction modulo \(x^n\) is
\[
 Z\xrightarrow{\bar c\otimes1}(Z/x^n)\otimes_RV\otimes_RZ
 \longrightarrow(Z/x^n)\otimes_R(V\widehat\otimes Z)
 \xrightarrow{1\otimes e}Z/x^n ,
\]
and hence it factors as
\(Z\to Z_{n,\alpha}\otimes_RV\otimes_RZ\to Z_{n,\alpha}\otimes_R(V\widehat\otimes
Z)\xrightarrow{1\otimes e}Z_{n,\alpha}\to Z/x^n\).

Finally, we prove (3). The ind-extension of the inclusion of
\(\operatorname{Thick}(Q)\) into \(R\)-modules is fully faithful, since
mapping out of each object of \(\operatorname{Thick}(Q)\) commutes with
filtered colimits. Its image is closed under colimits and contains \(Q\),
and it is contained in the localizing subcategory generated by \(Q\).
Thus it is this localizing subcategory, and we obtain (3).
\end{proof}

\begin{lemma}\label{lem:monoidal-dualizable}
Let \(\Phi,\Psi\colon\mathcal E\to\mathcal E'\) be functors between monoidal
categories, where \(\Phi\) is strong monoidal and \(\Psi\) is lax monoidal, and
let \(\alpha\colon \Phi\to \Psi\) be a monoidal transformation which is an
equivalence on the unit. Then
\(\alpha_X\) is an equivalence for every object \(X\) of \(\mathcal E\)
which admits a right dual. In particular, if \(\mathcal E\) is symmetric
monoidal, then \(\alpha_X\) is an equivalence for every dualizable object
\(X\) of \(\mathcal E\).
\end{lemma}

\begin{proof}
Let us construct an inverse of \(\alpha_X\). Let \(X^\vee\) be a right dual
of \(X\), with evaluation \(\mathrm{ev}\colon X^\vee\otimes X\to\mathbf 1\)
and coevaluation \(\mathrm{coev}\colon\mathbf 1\to X\otimes X^\vee\). Since
\(\Phi\) is strong monoidal, \(\Phi(X^\vee)\) is a right dual of \(\Phi(X)\). Let
\(\beta\colon \Psi(X)\to \Phi(X)\) be the composite
\[
 \begin{aligned}
 \Psi(X)&\xrightarrow{\Phi(\mathrm{coev})\otimes1}\Phi(X)\otimes \Phi(X^\vee)\otimes \Psi(X)
 \xrightarrow{1\otimes\alpha_{X^\vee}\otimes1}
 \Phi(X)\otimes \Psi(X^\vee)\otimes \Psi(X)\\
 &\longrightarrow \Phi(X)\otimes \Psi(\mathbf 1)
 \xrightarrow{1\otimes\alpha_{\mathbf 1}^{-1}}\Phi(X),
 \end{aligned}
\]
where the third map is the lax structure of \(\Psi\) followed by
\(\Psi(\mathrm{ev})\), and we identify \(\Phi(\mathbf 1)\) with \(\mathbf 1\). Since \(\alpha\) is monoidal, the
composite \(\beta\alpha_X\) is obtained from \(\Phi(\mathrm{ev})\) and
\(\Phi(\mathrm{coev})\) in the same way. Thus \(\beta\alpha_X\) is the identity
by the triangle identity for \(\Phi(X)\). Similarly, by the monoidality of
\(\alpha\) and the naturality of the lax structure of \(\Psi\), we see that
\(\alpha_X\beta\) is the image under \(\Psi\) of the composite
\(X\to X\otimes X^\vee\otimes X\to X\) of the coevaluation and the
evaluation. This composite is the identity by the triangle identity for
\(X\). Thus \(\beta\) is an inverse of \(\alpha_X\), and we obtain the
claim.
\end{proof}

\subsection{Topological Hochschild homology and its variants}
\label{subsec:thh}
We use the formalism of cyclotomic spectra of Nikolaus--Scholze
\cite{NSCyclotomic}. Let \(R\) be a commutative ring, and let \(\mathcal T\)
be an \(R\)-linear stable category. We regard the absolute topological
Hochschild homology \(\THH(\mathcal T)\) as a cyclotomic module over
\(\THH(R)\). The cyclic bar construction and the Tate diagonal give the
cyclotomic maps on the same circle spectrum at each prime, and the
symmetric monoidal structure uses the multiplicative structure of these
maps \cite[Construction~2.5]{Mathew}.

For an absolute cyclotomic spectrum \(X\), let \(Z=X^\wedge_p\) be the
derived \(p\)-completion of its underlying circle spectrum. The composite
\[
 X\xrightarrow{\varphi_p}X^{tC_p}\longrightarrow (Z^{tC_p})^\wedge_p
\]
extends uniquely along \(X\to Z\) as a map of circle spectra, where the
residual action on the target is pulled back along \(S^1\simeq S^1/C_p\).
We use this map as the Frobenius on \(Z\). We use the same convention for
cyclotomic modules by the lax symmetric monoidality of the completed Tate
construction, and write \(\THH(\mathcal T;\Zp)\) for the resulting completion.
We put
\[
 \TC^-(Z;\Zp)=(Z^{hS^1})^\wedge_p,\qquad
 \TP(Z;\Zp)=\bigl(((Z^{tC_p})^\wedge_p)^{h(S^1/C_p)}\bigr)^\wedge_p .
\]
Then we have the canonical map and the cyclotomic Frobenius
\[
 \can,\ \varphi\colon\TC^-(Z;\Zp)\longrightarrow\TP(Z;\Zp).
\]
The map \(X\to Z\) induces an equivalence modulo \(p\). Taking the
cofiber of \(p\) commutes with homotopy fixed points and finite-group Tate
constructions by exactness. Thus \(X\) and \(Z\) give the same terms
after completion, with the two maps induced by the canonical map and the
Frobenius for \(X\). If \(X\) is bounded below, then the completed
circle Tate construction identifies with \(\TP(Z;\Zp)\) by
\cite[Lemma~II.4.2]{NSCyclotomic}.

The fibre sequence of \cite[Proposition~II.1.9(i)]{NSCyclotomic} for
\(\TC(X)\) has as its last term the product over primes \(\ell\) of
\((X^{tC_\ell})^{h(S^1/C_\ell)}\). For \(\ell\neq p\), the \(C_\ell\)-norm
on \(X/p\) is an equivalence because \(\ell\) is invertible on \(X/p\).
Thus these terms vanish after derived \(p\)-completion. Since the
cofibers of \(p^n\) commute with limits, derived \(p\)-completion commutes
with the product and with the residual homotopy fixed points. Writing
\(\TC(Z;\Zp)\) for the derived \(p\)-completion of \(\TC(X)\), we obtain
\begin{equation}\label{eq:TC-fibre}
 \TC(Z;\Zp)\simeq\fib\bigl(\can-\varphi\colon\TC^-(Z;\Zp)\to\TP(Z;\Zp)\bigr).
\end{equation}
For an \(R\)-linear stable category \(\mathcal T\), we write
\(\TC^-(\mathcal T;\Zp)\), \(\TP(\mathcal T;\Zp)\) and
\(\TC(\mathcal T;\Zp)\) for the values on \(Z=\THH(\mathcal T;\Zp)\).

\subsection{Perfectoid coefficients}
\label{subsec:coefficients}
Let \(\Ainf=W(\OC^\flat)\), and let \(\theta\colon\Ainf\to\OC\) be the
untilting map. We write \(\varphi\) for the Witt vector Frobenius. We fix
a compatible system \(\epsilon=(1,\zeta_p,\zeta_{p^2},\ldots)\), where
\(\zeta_{p^n}\) is a primitive \(p^n\)-th root of unity, and we put
\[
 \mu=[\epsilon]-1,\qquad t=\log[\epsilon]\in\BdR^+,\qquad
 \xi=\mu/\varphi^{-1}(\mu).
\]
Then \(\xi\) is a generator of \(\ker\theta\) by
\cite[Example~3.16]{BMS1}. For \(a\in\mathbf Z\), we put
\(\xi_a=\varphi^a(\xi)\) and \(\theta_a=\theta\circ\varphi^{-a}\). Let
\(\bar\xi=\xi\bmod p\) and \(q=[\bar\xi]\) be its Teichm\"uller lift. Note
that \(W(C^\flat)=(\Ainf[1/q])^\wedge_p\).

By \cite[Theorem~6.1 and Propositions~6.2--6.3]{BMS2}, with the
compatible cyclotomic generators of \cite[Lemmas~6.2 and~6.6]{AnschutzLeBras}
extended to \(\OC\) using the chosen roots of unity, we have
\begin{equation}\label{eq:BMS-coefficients}
\begin{gathered}
 \pi_*\THH(\OC;\Zp)=\OC[\bar u],\qquad
 \pi_*\TC^-(\OC;\Zp)=\Ainf[u,v]/(uv-\xi),\\
 \pi_*\TP(\OC;\Zp)=\Ainf[\sigma^{\pm1}],\\
 \can(u)=\xi\sigma,\quad\can(v)=\sigma^{-1},\qquad
 \varphi(u)=\sigma,\quad\varphi(v)=\xi_1\sigma^{-1},
\end{gathered}
\end{equation}
with \(|u|=|\sigma|=2\) and \(|v|=-2\). In degree zero \(\can\) is the
identity and \(\varphi\) is the Witt vector Frobenius, and evaluation
\(\TC^-(\OC;\Zp)\to \THH(\OC;\Zp)\) induces \(\theta\) and sends \(u\) to \(\bar u\). The
cyclotomic trace of the Bott element \(\beta\in\pi_2K(\OC;\Zp)\) maps to
\(\varphi^{-1}(\mu)u\) in \(\pi_2\TC^-(\OC;\Zp)\) and to \(\mu\sigma\) in
\(\pi_2\TP(\OC;\Zp)\) \cite[Theorem~1.3.6]{HesselholtNikolaus},
\cite[\S6]{AnschutzLeBras}. The composite
\(\varphi\can^{-1}\colon \TP(\OC;\Zp)[1/\xi]\to \TP(\OC;\Zp)[1/\xi_1]\) sends
\(\sigma\) to \(\xi_1^{-1}\sigma\) and \(\mu\) to \(\xi_1\mu\), so
\(\beta\) is fixed and \(G_K\) acts on it through the cyclotomic
character.

On \(p\)-complete modules, completion at \((p,\xi)\) or at \((p,\xi_1)\)
agrees with completion at \((p,q)\): modulo \(p^n\) the elements \(\xi\)
and \(q\), respectively \(\xi_1\) and \(q^p\), differ by a nilpotent
perturbation. Similarly inverting \(\xi\), \(\mu\) or \(q\) and then
completing at \(p\) give the same result.

\subsection{Localizing motives and Efimov's rigidity}
\label{subsec:motives}
For \(D=\OC\) or \(C\) we write \(\Mot_D\) for the presentable stable
category of \(D\)-linear finitary localizing motives and
\(\mathcal U_D\colon\Catperf_D\to\Mot_D\) for the universal finitary
localizing invariant \cite{BGT,EfimovRigidity}. It is symmetric monoidal.
Efimov proved that \(\Mot_D\) is dualizable, and in fact rigid, as a
presentable stable category \cite[Theorem~3.1(ii)]{EfimovRigidity}. Indeed,
\(\Mod_{HD}\) is rigid since its compact objects are the perfect modules,
which are dualizable. Here a
presentable stable symmetric monoidal category \(\mathcal E\) is called
\emph{rigid} if its unit is compact and the multiplication
\(\mathcal E\otimes\mathcal E\to\mathcal E\) has a colimit-preserving
\(\mathcal E\)-\(\mathcal E\)-linear right adjoint
\cite[\S1.2]{EfimovRigidity}. We use the following two consequences.

\begin{enumerate}
\item A smooth proper \(\mathcal T\in\Catperf_D\) has a dualizable motive,
with dual \(\mathcal U_D(\mathcal T^{\mathrm{op}})\); the evaluation is
the Hom functor and the coevaluation is the diagonal bimodule.
\item Scalar extension \(b\colon\Mot_{\OC}\to\Mot_C\) is a smashing
localization with fully faithful colimit-preserving right adjoint
\(b^{\OC}\) \cite[Propositions~5.1--5.2]{EfimovRigidity}, since
\(C=\OC[1/p]\) and scalar extension on modules is a localization. The
projection formula map
\[
 N\otimes\mathcal U_{\OC}(\Perf(C))\longrightarrow b^{\OC}b(N)
\]
is an equivalence. Indeed, when \(N=\mathcal U_{\OC}(\mathcal V)\), both
sides are the motive of \(\mathcal V\otimes_{\OC}\Perf(C)\) regarded
over \(\OC\), and the map is induced by the unit of scalar extension and
the multiplication of \(C\) over \(\OC\). Both sides preserve colimits,
so the claim follows for all \(N\). The same argument applies to
\(D\to D[1/p]\), with \(\mathcal U_D(\Perf(D[1/p]))\) in place of
\(\mathcal U_{\OC}(\Perf(C))\).
\end{enumerate}

Next, we explain the nuclear presentations of motives, on which the
refined invariants of Section~\ref{subsec:refined} are based. Let
\(\Ind(\Mot_{\OC})\) be the category of formal ind-objects, formed in a
larger universe. Its objects
are formal filtered colimits \(\text{``}\operatorname*{colim}\text{''}_aX_a\)
of motives, and its mapping spectra are given by
\[
 \map\Bigl(\text{``}\operatorname*{colim}\text{''}_aX_a,
 \text{``}\operatorname*{colim}\text{''}_bY_b\Bigr)
 =\lim_a\operatorname*{colim}_b\map(X_a,Y_b).
\]
We write \(j\colon\Mot_{\OC}\to\Ind(\Mot_{\OC})\) for the inclusion of
constant ind-objects, and
\(\operatorname{colim}\colon\Ind(\Mot_{\OC})\to\Mot_{\OC}\) for the functor
which takes the actual colimit and is symmetric monoidal. We call the latter the
\emph{realization}. Note that a formal colimit
\(\text{``}\operatorname*{colim}\text{''}_aj(X_a)\) and the constant
\(j(\operatorname*{colim}_aX_a)\) have the same realization, but they are
different objects of \(\Ind(\Mot_{\OC})\) in general.

\begin{definition}\label{def:trace-class}
Let \(\mathcal E\) be a presentable stable symmetric monoidal category,
and for an object \(X\) we put \(X^\vee=\underline{\Hom}(X,\mathbf 1)\).
A morphism \(\varphi\colon X\to Y\) in \(\mathcal E\) is called
\emph{trace-class} if there is a morphism
\(\eta\colon\mathbf 1\to X^\vee\otimes Y\) such that \(\varphi\) is the
composite
\[
 X\simeq X\otimes\mathbf 1\xrightarrow{1\otimes\eta}
 X\otimes X^\vee\otimes Y\xrightarrow{\mathrm{ev}\otimes1}Y .
\]
We call \(\eta\) a \emph{classifier} of \(\varphi\)
\cite[Definition~2.1]{MW}, \cite[\S1.2]{EfimovRigidity}.
\end{definition}

If \(\varphi\) is trace-class with classifier \(\eta\), then
\(g\circ\varphi\) and \(\varphi\circ h\) are trace-class for all
morphisms \(g\) and \(h\), with classifiers \((1\otimes g)\circ\eta\) and
\((h^\vee\otimes1)\circ\eta\), respectively. If \(X\) is dualizable, then
every morphism \(\varphi\colon X\to Y\) is trace-class, with classifier
\[
 (1\otimes\varphi)\circ\mathrm{coev}\colon\mathbf 1\longrightarrow
 X^\vee\otimes X\longrightarrow X^\vee\otimes Y .
\]
In particular, the identity of \(X\) is trace-class, and its classifier is
the coevaluation.

Let \(\operatorname{NucInd}(\Mot_{\OC})\subset\Ind(\Mot_{\OC})\) be the
full subcategory of nuclear ind-objects \cite[Definition~2.3 and
Remark~2.5]{MW}. It contains the formal sequential colimits
\(\text{``}\operatorname*{colim}\text{''}_nj(X_n)\) whose transition maps
\(X_n\to X_{n+1}\) are trace-class, and it is generated by them under
\(\omega_1\)-filtered colimits \cite[Theorem~2.4 and Remark~2.5]{MW}.
Since \(\Mot_{\OC}\) is dualizable, the realization has a fully faithful
left adjoint \cite[Proposition~2.3]{EfimovLarge}. Since \(\Mot_{\OC}\) is
also rigid with compact unit, realization on nuclear ind-objects is a
symmetric monoidal equivalence
\cite[Proposition~1.23 and Theorem~4.2(ii)]{EfimovInverse},
\cite[Theorem~2.4 and Remark~2.5]{MW}. We write
\[
 \rho\colon\Mot_{\OC}\longrightarrow\operatorname{NucInd}(\Mot_{\OC})
 \subset\Ind(\Mot_{\OC}),
\]
for its inverse, which is the left adjoint to realization. For a motive
\(N\), we write
\[
 \rho(N)=\text{``}\operatorname*{colim}\text{''}_{a\in A}j(N_a),
\]
and we call it the \emph{nuclear presentation} of \(N\) and the objects
\(N_a\) its terms. Then we have \(\operatorname*{colim}_aN_a\simeq N\).
Moreover, for every \(a\in A\), there is \(b\geq a\) such that
\(N_a\to N_b\) is trace-class. Indeed, since \(\rho(N)\) is nuclear and
\(j(N_a)\) is compact in \(\Ind(\Mot_{\OC})\), the structure map
\(j(N_a)\to\rho(N)\) is trace-class \cite[Definition~2.3]{MW}. Since the
unit is compact in \(\Ind(\Mot_{\OC})\) and
\(j(N_a)^\vee\otimes\rho(N)=\text{``}\operatorname*{colim}\text{''}_bj(N_a^\vee\otimes N_b)\),
its classifier factors through \(j(N_a^\vee\otimes N_b)\) for some \(b\).
Thus, after enlarging \(b\), the map \(N_a\to N_b\) is trace-class.

\begin{lemma}\label{lem:dualizable-constant}
Let \(N\) be a dualizable motive. Then \(\rho(N)\simeq j(N)\).
\end{lemma}

\begin{proof}
We first prove that \(N\) is compact. Since \(N\) is dualizable, we
have \(\map(N,-)\simeq\map(\mathbf 1,N^\vee\otimes-)\), and the right-hand
side commutes with colimits since the unit is compact. Thus, for every
formal filtered colimit \(\text{``}\operatorname*{colim}\text{''}_bj(Y_b)\),
we have
\[
 \map\Bigl(j(N),\text{``}\operatorname*{colim}\text{''}_bj(Y_b)\Bigr)
 \simeq\operatorname*{colim}_b\map(N,Y_b)
 \simeq\map\bigl(N,\operatorname*{colim}_bY_b\bigr).
\]
Hence \(j(N)\) satisfies the universal property of the value of the left
adjoint \(\rho\) at \(N\), and we obtain \(\rho(N)\simeq j(N)\).
\end{proof}

This is compatible with the description of nuclear presentations
above: the identity of a dualizable \(N\) is trace-class, and hence the
constant presentation of \(N\) already has trace-class transition maps.

Put \(Q'_\nu=\mathcal U_{\OC}(\Perf(\OC/p^{2^\nu}\OC))\). Applying
\cite[Theorem~2.21]{MW} to the identity invariant and to
\(\Mod_{H\OC}\) as a module over itself gives the cofiber sequence
\begin{equation}\label{eq:support-presentation}
 \operatorname*{colim}_{\nu\geq0}j\bigl((Q'_\nu)^\vee\bigr)
 \longrightarrow j(1_{\OC})\longrightarrow\rho\bigl(\mathcal
 U_{\OC}(\Perf(C))\bigr),
\end{equation}
where \((Q'_\nu)^\vee\) is the internal predual of the algebra \(Q'_\nu\) and
the transition maps are dual to the reductions
\(\OC/p^{2^{\nu+1}}\to \OC/p^{2^\nu}\).

Here the open subcategory is \(\Mod_{HC}\), since
\(\RHom_{\OC}(\OC/p,Y)=0\) precisely when \(p\) acts invertibly on \(Y\).
For \(n=2^\nu\), the reduction \(\OC/p^{2n}\to\OC/p^n\) acts by \(p^n\)
in degree \(-1\) on the Koszul resolutions. After tensoring with
\(\OC/p^n\), this gives the bimodule factorization of
\cite[Assumption~2.20(V)]{MW} through the degree-zero summand.

We also see from \eqref{eq:support-presentation} that the kernel of \(b\)
is generated as a localizing subcategory by the motives of
\(\OC/p^n\)-linear categories. These motives lie in the kernel since
\((\OC/p^n)\otimes^{\mathbf L}_{\OC}C=0\). Conversely, if \(b(N)=0\),
realizing \eqref{eq:support-presentation} and tensoring with \(N\) gives
\(N\simeq\operatorname*{colim}_\nu (Q'_\nu)^\vee\otimes N\) by the projection
formula. The objects of the diagram are \(Q'_\nu\)-modules, where the
action on the predual is induced by right multiplication on \(Q'_\nu\).
The free module resolution expresses the underlying motive of a
\(Q'_\nu\)-module as a geometric realization of free modules. Since
\(Q'_\nu\otimes-\) preserves colimits, it suffices to take free modules
on the generating motives \(\mathcal U_{\OC}(\mathcal V)\). Their
underlying motives are those of the \(\OC/p^{2^\nu}\)-linear categories
\(\Perf(\OC/p^{2^\nu})\otimes_{\OC}\mathcal V\).

We regard a \(C\)-linear localizing motive as an object of
\(\Mot_{\OC}\) via \(b^{\OC}\). We will use \eqref{eq:support-presentation}
in the following form.

\begin{lemma}\label{lem:support-killing}
Let \(\mathcal E\) be a stable monoidal category, let \(\mathcal F\) be a
stable category, let \(G\colon\Mot_{\OC}\to\mathcal E\) be an exact lax
monoidal functor, and let \(\Phi\colon\mathcal E\to\mathcal F\) be an
exact functor which annihilates every module over the algebras
\(G(Q'_\nu)\) for \(\nu\geq0\). Put \(H=\Ind(\Phi\circ G)\), and let \(N\) be an
object of \(\Mot_{\OC}\).
\begin{enumerate}
\item The functor \(H\) carries
\(\rho(N)\to\rho\bigl(b^{\OC}b(N)\bigr)\) to an equivalence.
\item The functor \(H\) carries
\(j(N)\to j(N)\otimes\rho\bigl(\mathcal U_{\OC}(\Perf(C))\bigr)\) to an
equivalence.
\end{enumerate}
\end{lemma}

\begin{proof}
Let us prove (1). We write \(\rho(N)=\operatorname*{colim}_aj(N_a)\) for
the nuclear presentation of \(N\), where the colimit is formal. Since the
tensor product of formal ind-objects preserves formal colimits in each
variable and \(j\) is symmetric monoidal, tensoring
\eqref{eq:support-presentation} with \(\rho(N)\), we obtain the cofiber
sequence
\[
 \operatorname*{colim}_{\nu,a}j\bigl((Q'_\nu)^\vee\otimes N_a\bigr)
 \longrightarrow\rho(N)\longrightarrow
 \rho(N)\otimes\rho\bigl(\mathcal U_{\OC}(\Perf(C))\bigr).
\]
Since \(\rho\) is symmetric monoidal, the last term is
\(\rho(N\otimes\mathcal U_{\OC}(\Perf(C)))\). By the projection formula
\(N\otimes\mathcal U_{\OC}(\Perf(C))\simeq b^{\OC}b(N)\), the second map is
the image of the localization \(N\to b^{\OC}b(N)\) under \(\rho\). Each
\((Q'_\nu)^\vee\otimes N_a\) is a module over \(Q'_\nu\). Since \(G\) is lax
monoidal, its image under \(G\) is a module over \(G(Q'_\nu)\), and hence it
is annihilated by \(\Phi\). Since \(H\) is exact and preserves formal
colimits, it kills the fibre, and we obtain (1).

Next, we prove (2). Tensoring \eqref{eq:support-presentation} with
\(j(N)\), we obtain the cofiber sequence
\[
 \operatorname*{colim}_\nu j\bigl((Q'_\nu)^\vee\otimes N\bigr)
 \longrightarrow j(N)\longrightarrow
 j(N)\otimes\rho\bigl(\mathcal U_{\OC}(\Perf(C))\bigr).
\]
By the same argument as in (1), \(H\) kills the fibre, and we obtain the
claim.
\end{proof}

In general, the target in (2) differs from \(\rho(b^{\OC}b(N))\), and
they agree when \(\rho(N)\simeq j(N)\), for example, when \(N\) is
dualizable (Lemma~\ref{lem:dualizable-constant}).

Put \(U_{\OC}=\mathcal U_{\OC}(\Perf(C))\) and let
\(L_C=(-)\otimes\rho(U_{\OC})\) be the smashing localization of
\(\Ind(\Mot_{\OC})\) at the idempotent algebra \(\rho(U_{\OC})\)
\cite[Lemma~2.14 and Theorem~2.21]{MW}.
The projection formula for \(b^{\OC}\) identifies \(\rho b^{\OC}\) with a
strong symmetric monoidal embedding into the local category, whose
unit is \(L_Cj(1_{\OC})\). The local inclusion preserves colimits because
tensoring with \(\rho(U_{\OC})\) preserves colimits. By the localization
adjunction, \(L_Cj(1_{\OC})\) is compact since the formal constant
\(j(1_{\OC})\) is compact. For a dualizable local object \(M\), the formula
\(\map(M,-)\simeq\map(L_Cj(1_{\OC}),M^\vee\otimes -)\) gives compactness
of \(M\) and likewise of \(M^\vee\). Every local object is a filtered
colimit of objects of the form \(L_Cj(V)\) with \(V\in\Mot_{\OC}\): apply
\(L_C\) to a formal filtered colimit of constants underlying it. Compactness now factors the identity of
\(M\) through one object \(L_Cj(V)\) in such a presentation. In
particular, the image \(M\) of a dualizable \(C\)-linear motive and its
dual are retracts of objects of the form \(L_Cj(V)\). We fix
such retractions \(M\to L_Cj(V)\to M\) and \(M^\vee\to L_Cj(V')\to M^\vee\).

Let \(W\) be a \(Q'_\nu\)-module. For
\(Q'=\text{``}\lim_\mu\text{''}\, Q'_\mu\), the action and
the projection \(Q'\to Q'_\nu\) give a section of the unit-induced
map from the internal Hom out of \(Q'\) into \(j(W)\) to \(j(W)\).
By \cite[Lemmas~2.10 and~2.14]{MW}, this gives \(L_Cj(W)=0\).
In particular this applies to
\((Q'_\nu)^\vee\otimes Y\), with the action on the predual induced by
right multiplication on \(Q'_\nu\).

Next, we explain how the retractions above are represented by maps
between constants. We put \(D_\nu=\cofib((Q'_\nu)^\vee\to1_{\OC})\). By
\eqref{eq:support-presentation}, \(\rho(U_{\OC})\) is the formal colimit
\(\operatorname*{colim}_\nu j(D_\nu)\), and hence we have
\(L_Cj(Y)\simeq\operatorname*{colim}_\nu j(Y\otimes D_\nu)\) for every
object \(Y\) of \(\Mot_{\OC}\). Since \(j(X)\) is compact, the localization
adjunction gives
\begin{equation}\label{eq:denominators}
 \map\bigl(L_Cj(X),L_Cj(Y)\bigr)\simeq\operatorname*{colim}_\nu
 \map\bigl(j(X),j(Y\otimes D_\nu)\bigr).
\end{equation}
Explicitly, a map \(X\to Y\otimes D_\nu\) in the \(\nu\)-th term represents
its localization followed by the inverse of the localization of the map
\(j(Y)\to j(Y\otimes D_\nu)\) induced by \(1_{\OC}\to D_\nu\). The latter is
invertible after localization, since its cofiber is a suspension of
\(j((Q'_\nu)^\vee\otimes Y)\), which is killed by \(L_C\) by the previous
paragraph.

We apply this to the retractions \(M\to L_Cj(V)\to M\) and
\(M^\vee\to L_Cj(V')\to M^\vee\). Let \(e,e'\) be the resulting projectors on
\(L_Cj(V),L_Cj(V')\). The evaluation and coevaluation of \(M,M^\vee\) give maps
\[
 \varepsilon\colon L_Cj(V')\otimes L_Cj(V)\to L_Cj(1_{\OC}),\qquad
 \eta\colon L_Cj(1_{\OC})\to L_Cj(V)\otimes L_Cj(V')
\]
by composing with the retractions. We choose representatives of these
four maps in \eqref{eq:denominators}. Composition and tensoring of these
representatives use the multiplication of \(\rho(U_{\OC})\). By
compactness of the tensor product of formal constants, each required map
\(j(D_\nu\otimes D_\mu)\to\rho(U_{\OC})\) factors through
\(j(D_{\nu'})\) for some larger \(\nu'\). After increasing \(\nu'\), its
composite with the tensor product of the maps \(1_{\OC}\to D_\nu\) and
\(1_{\OC}\to D_\mu\) is the map \(1_{\OC}\to D_{\nu'}\). This determines
the multiplication after inverting the maps \(1_{\OC}\to D_\nu\).

In the homotopy category of local objects we have
\[
 \begin{gathered}
 e^2=e,\qquad (e')^2=e',\qquad
 \varepsilon(e'\otimes e)=\varepsilon,\qquad (e\otimes e')\eta=\eta,\\
 (1\otimes\varepsilon)(\eta\otimes1)=e,\qquad
 (\varepsilon\otimes1)(1\otimes\eta)=e'.
 \end{gathered}
\]
Since \(\pi_0\) commutes with the filtered colimit in
\eqref{eq:denominators}, both sides of each equality agree at some
stage. In the finite set \(S\) of indices used below, we include the
stages of the representatives, the stages used for their compositions
and tensor products, and the stages at which these equalities hold.

\begin{proposition}\label{prop:evaluate-duality}
Let \(M\) be a dualizable \(C\)-linear motive, and fix the retractions of
\(M\) and \(M^\vee\) and the representatives above at a finite set \(S\) of
indices \(\nu\).
\begin{enumerate}
\item Let \(\Phi\) be an exact functor from \(\Ind(\Mot_{\OC})\) to a stable
category which kills the objects \(j((Q'_\nu)^\vee\otimes Y)\) for every
\(Y\) and every \(\nu\in S\). Then \(\Phi\) inverts the maps
\(j(Y)\to j(Y\otimes D_\nu)\) for \(\nu\in S\), and it evaluates the chosen
representatives. In particular, it gives split projectors on
\(\Phi(j(V))\) and \(\Phi(j(V'))\).
\item If moreover \(\Phi\) is strong monoidal, then the images of these two
projectors form a dual pair with evaluation and coevaluation induced by
\(\Phi\).
\item Let \(\Phi\) be strong monoidal and \(\Psi\) lax monoidal, both
satisfying the assumption of (1), and let \(\alpha\colon\Phi\to\Psi\) be a
monoidal transformation which is an equivalence on the unit. Then
\(\alpha\) is an equivalence on
the images of the two projectors, and the image of the projector of
\(M\) under \(\Psi\) is dualizable.
\item Let \((\Phi_r)_{r\geq1}\) be a family of such functors with
transformations \(\Phi_r\to\Phi_{r'}\) for \(r\leq r'\). Suppose that, for
each \(\nu\in S\), there is \(m_\nu\) such that \(\Phi_r\) kills
\(j((Q'_\nu)^\vee\otimes Y)\) for every \(Y\) and every \(r>m_\nu\). Then
(1)--(3) apply to \(\Phi_r\) for every \(r>\max_{\nu\in S}m_\nu\), and the
resulting projectors are compatible with the transformations.
\end{enumerate}
\end{proposition}

\begin{proof}
Let \(\mathcal I\subset\Mot_{\OC}\) be the thick subcategory generated by
\((Q'_\nu)^\vee\otimes Y\) for \(\nu\in S\) and \(Y\in\Mot_{\OC}\). It is
a tensor ideal since tensoring is exact and takes the generators to
generators. Let \(\pi_{\mathcal I}\colon\Mot_{\OC}\to\mathcal D=\Mot_{\OC}/\mathcal I\)
be the stable Verdier quotient. This is the localization at the maps
whose cofibers belong to \(\mathcal I\)
\cite[Theorem~I.3.3(i)]{NSCyclotomic}. Since tensoring with any object
preserves these maps, the quotient is symmetric monoidal and \(\pi_{\mathcal I}\) is
strong symmetric monoidal \cite[Proposition~A.5]{NSCyclotomic}.

Write \(u_\nu\colon 1_{\OC}\to D_\nu\) for the structure map.
The cofiber of \(1_Y\otimes u_\nu\) is
\(\Sigma((Q'_\nu)^\vee\otimes Y)\). Thus, for \(\nu\in S\), a representative
\(f\colon X\to Y\otimes D_\nu\) gives the map
\(\pi_{\mathcal I}(1_Y\otimes u_\nu)^{-1}\pi_{\mathcal I}(f)\colon \pi_{\mathcal I}(X)\to \pi_{\mathcal I}(Y)\).
If \(m\colon D_\nu\otimes D_\mu\to D_\lambda\) is a chosen representative
of multiplication, then \(\pi_{\mathcal I}(m)\pi_{\mathcal I}(u_\nu\otimes u_\mu)=\pi_{\mathcal I}(u_\lambda)\).
It follows by naturality of the tensor product that the image of a
chosen representative of a composition or a tensor product is the
composition or tensor product of the images. Also, a transition carries
the structure map at its source to the structure map at its target.
Consequently the images are equal whenever two representatives agree at
one of the stages in \(S\). In particular the two projectors are
idempotent in the homotopy category of \(\mathcal D\).

Let us show that idempotents split in \(\mathcal D\). The exact functor
\(J(X)=\bigoplus_{n\geq0}X\) on \(\Mot_{\OC}\) preserves \(\mathcal I\).
Indeed,
\(J((Q'_\nu)^\vee\otimes Y)\simeq (Q'_\nu)^\vee\otimes J(Y)\), and
exactness and preservation of retracts give the assertion on the
thick subcategory. Thus \(J\) descends to \(\mathcal D\), where the
equivalence \(\mathrm{id}\oplus J\simeq J\) still holds. It also holds
after extending \(J\) to the idempotent completion of \(\mathcal D\).
For an object \(T\) of this completion, choose a decomposition
\(T\oplus T'\) belonging to \(\mathcal D\). The cofiber of the projector
onto \(T'\) on \(T\oplus T'\) is \(T\oplus\Sigma T\), which therefore
belongs to \(\mathcal D\). Applying the same argument to \(J(T)\), we see
that \(W=J(T)\oplus\Sigma J(T)\) belongs to \(\mathcal D\). Since
\(T\oplus W\simeq W\), the inclusion \(W\to T\oplus W\) is a map in
\(\mathcal D\), and its cofiber \(T\) belongs to \(\mathcal D\). This proves
that \(\mathcal D\) is idempotent-complete.

The evaluated maps \(\varepsilon,\eta\) restrict to the images of the
two projectors by the relations with \(e,e'\). The last two relations
then give the triangle identities on the images, so they form a dual
pair. For (1), the restriction \(\Phi j\) annihilates \(\mathcal I\) and
factors through \(\pi_{\mathcal I}\), carrying the splittings in \(\mathcal D\) to
splittings in the target.

To see (2) and (3), we may work in the homotopy categories, with
duality expressed by the triangle identities. By the universal property
of \(\pi_{\mathcal I}\) applied to ordinary categories, the homotopy category of
\(\mathcal D\) is obtained by inverting the same maps. The tensor
structure maps of the restricted functors descend, since they are natural
in each variable for these maps and hence for their inverses.
Their associativity and unit identities descend as \(\pi_{\mathcal I}\) is essentially
surjective. The tensor structure of \(\Phi j\) remains strong and carries
the dual pair to a dual pair, proving (2). The transformation \(\alpha j\)
also descends, with the same component on the unit. Thus
Lemma~\ref{lem:monoidal-dualizable} gives equivalences on both images.
Transporting the duality along these equivalences proves (3). Finally,
for (4) the restrictions of all \(\Phi_r\) with
\(r>\max_{\nu\in S}m_\nu\) annihilate the same \(\mathcal I\).
The transformations factor through \(\pi_{\mathcal I}\) and so commute with the
projectors and their chosen splittings.
\end{proof}

\subsection{Refined invariants}
\label{subsec:refined}
Let \(\Phi\colon\Mot_{\OC}\to\mathcal D\) be an exact functor to a
presentable stable category. Its \emph{refinement} is the functor on
\(C\)-linear categories
\[
 \Phi^{\mathrm{ref}}(\mathcal V)=\operatorname*{colim}\,
 \Ind(\Phi)\,\rho\,b^{\OC}\,\mathcal U_C(\mathcal V),
\]
where \(\Ind(\Phi)\) is applied to each term of the nuclear presentation and
the colimit is taken in \(\mathcal D\). Thus, if
\(\rho(N)=\text{``}\operatorname*{colim}\text{''}_aj(N_a)\) with
\(N=b^{\OC}\mathcal U_C(\mathcal V)\), then \(\Phi^{\mathrm{ref}}(\mathcal V)\)
is the colimit of the values \(\Phi(N_a)\). Since \(\TC^-\) and \(\TP\) do not
commute with filtered colimits, their refinements differ from the
original invariants in general; on the other hand, by
Lemma~\ref{lem:dualizable-constant}, the colimit of \(\Ind(\Phi)\rho(N)\) is
\(\Phi(N)\) for every dualizable motive \(N\). In the abstract of
\cite{ScholzeTalk}, Scholze explains that the dualizability of
localizing motives gives a refinement of \(\TC^-\) which is nontrivial
on the generic fibre. We use the construction above, as in
\cite[\S12]{EfimovRigidity} and \cite[\S1.3]{MW}, and apply it to
\(\TC^-\), \(\TP\) and \(\TC\) with \(\Zp\)-coefficients. The functors which we apply to each term
first take the cyclotomic realization on \(\Mot_{\OC}\) of
Section~\ref{subsec:thh}. They then take the completed circle homotopy
fixed points, the completed residual circle homotopy fixed points of
the derived \(p\)-completed finite \(C_p\)-Tate construction, or the
fibre of \(\can-\varphi\),
respectively. These are exact functors because the fixed
point, Tate and completion functors between stable categories are
exact. We write \(\TCmref(\mathcal V;\Zp)\),
\(\TPref(\mathcal V;\Zp)\) and \(\TCref(\mathcal V;\Zp)\), respectively,
and similarly for motives. The first two realizations are taken in
ordinary \(\TC^-(\OC;\Zp)\)- and \(\TP(\OC;\Zp)\)-modules and the third in spectra. Write
\(\mathrm{Sp}_{K(1)}\) for the category of \(K(1)\)-local spectra.
Since \(L_{K(1)}\colon\mathrm{Sp}\to\mathrm{Sp}_{K(1)}\) is a left
adjoint, \(\KTCref\) is the realization of the values of \(L_{K(1)}\TC\) on the
terms of the nuclear presentation in \(\mathrm{Sp}_{K(1)}\).

We now compare the refined invariant of the generic fibre with
\(K(1)\)-local topological cyclic homology.

\begin{proposition}\label{prop:generic-descent}
The functor \(\Ind(L_{K(1)}\TC(-;\Zp))\rho\) with values in
\(\Ind(\mathrm{Sp}_{K(1)})\)
carries \(N\to b^{\OC}b(N)\) to an equivalence and kills the kernel of
\(b\). In particular
\[
 L_{K(1)}\TC(\mathcal T;\Zp)\simeq\KTCref(\mathcal T_C;\Zp)
\]
for every smooth proper \(\mathcal T\in\Catperf_{\OC}\). These
identifications are natural for exact equivalences of the generic
fibres, without choosing integral representatives of them.
\end{proposition}

\begin{proof}
Firstly, we show that \(L_{K(1)}\TC(-;\Zp)\) is an exact and lax
symmetric monoidal functor on \(\Mot_{\OC}\). Absolute \(\THH\) is a
finitary localizing invariant with values in spectra by
\cite[Proposition~10.2]{BGT}. The forgetful functor from cyclotomic
\(\THH(\OC)\)-modules to cyclotomic spectra and the forgetful functor from
cyclotomic spectra to spectra both preserve colimits and detect
equivalences \cite[Corollary~II.1.7]{NSCyclotomic}, so the cyclotomic
realization of Section~\ref{subsec:thh} is also a finitary localizing
invariant. On cyclotomic spectra, \(\TC\) is the mapping spectrum out of
the tensor unit, and hence it is lax symmetric monoidal. Moreover, the
fibre sequence \eqref{eq:TC-fibre}, \(p\)-completion and \(L_{K(1)}\) are
exact, and \(p\)-completion and \(L_{K(1)}\) are symmetric monoidal as
functors to the categories of \(p\)-complete and of \(K(1)\)-local spectra.
This proves the claim.

Next, we show that \(L_{K(1)}\TC(-;\Zp)\) kills every module over
\(Q'_\nu\). Let \(C_0=\widehat{\overline{\Qp}}\) be the closure of
\(\overline{\Qp}\) in \(C\). It is stable under \(G_K\) and contains the
chosen roots of unity, so that \(\xi\) lies in \(\Ainf(\mathcal O_{C_0})\).
By \cite[Corollary~2.12]{BCMK1} we have
\(L_{K(1)}\TP(\mathcal O_{C_0}/p^n;\Zp)=0\), and as in the proof of
\cite[Proposition~2.14]{BCMK1}, the norm sequence and
\eqref{eq:TC-fibre} give the same vanishing for \(\TC^-\) and \(\TC\). The
values at \(\OC/p^n\) receive unital maps of ring spectra from the values
at \(\mathcal O_{C_0}/p^n\), and hence they also vanish. By Morita
invariance we obtain \(L_{K(1)}\TC(Q'_\nu;\Zp)=0\), and since
\(L_{K(1)}\TC(-;\Zp)\) is lax monoidal, it kills every module over
\(Q'_\nu\).

Finally, we apply Lemma~\ref{lem:support-killing}~(1) to
\(G=L_{K(1)}\TC(-;\Zp)\), with \(\Phi\) the identity. It shows that
\(\Ind(L_{K(1)}\TC(-;\Zp))\rho\) inverts \(N\to b^{\OC}b(N)\) and kills
the kernel of \(b\). If \(\mathcal T\) is smooth and proper, then the
motive of \(\mathcal T\) is dualizable, and
\(\rho(\mathcal U_{\OC}(\mathcal T))\simeq j(\mathcal U_{\OC}(\mathcal T))\)
by Lemma~\ref{lem:dualizable-constant}. Taking realizations, we obtain the
formula. It is natural for exact equivalences of the generic fibres,
because \(\Ind(L_{K(1)}\TC(-;\Zp))\rho\) factors through the localization
\(b\).
\end{proof}

The \(K(1)\)-localization of a derived \(p\)-complete
\(K(\OC;\Zp)\)-module \(Z\) is obtained by inverting the Bott element.
Indeed, the restriction of scalars to \(K(\mathcal O_{C_0};\Zp)\) does
not change the action of the chosen Bott element \(\beta\), and hence, by
\cite[Construction~2.8]{BCMK1}, the natural map
\(Z\to(Z[1/\beta])^\wedge_p\) is the \(K(1)\)-localization of \(Z\).

We now deduce a relation between \(p\) and \(q\) in the support algebras.
Fix \(\nu\), and let us first consider \(\TC^-(Q'_\nu;\Zp)\). Its
\(K(1)\)-localization vanishes by the proof of
Proposition~\ref{prop:generic-descent}. Since reduction modulo \(p\)
commutes with the Bott telescope and does not change under derived
\(p\)-completion, the telescope \((\TC^-(Q'_\nu;\Zp)/p)[1/\beta]\)
vanishes. The homotopy groups of this telescope are filtered colimits, so
there is \(k\geq1\) such that the product of \(\beta^k\) and the image of
the unit is zero in \(\pi_{2k}(\TC^-(Q'_\nu;\Zp)/p)\). By
\eqref{eq:BMS-coefficients} we have \(\beta v=\mu\) in
\(\pi_*\TC^-(\OC;\Zp)\), and hence the product of \(\mu^k\) and the image
of the unit is zero in \(\pi_0(\TC^-(Q'_\nu;\Zp)/p)\). We choose
\(m\geq1\) such that \(\bar q^{\,m}\) is divisible by \(\bar\mu^{\,k}\) in
\(\OC^\flat\). Lifting the quotient to \(\Ainf\), we can write
\(q^m\equiv a\mu^k\) modulo \(p\) with \(a\in\Ainf\), so that \(q^m\) also
kills the image of the unit. By the cofiber sequence for multiplication by
\(p\), we obtain
\begin{equation}\label{eq:support-relation}
 q^m=p\kappa
\end{equation}
in \(\pi_0\TC^-(Q'_\nu;\Zp)\) for some \(\kappa\). The same argument
applies to \(\TP(Q'_\nu;\Zp)\), using \(\beta\sigma^{-1}=\mu\) in
\(\pi_*\TP(\OC;\Zp)\) in place of \(\beta v=\mu\). If we take the larger
of the two exponents, the relation \eqref{eq:support-relation} holds with
the same \(m\) in both rings. Note that \(m\) may depend on \(\nu\).

\begin{definition}\label{def:witt-branches}
For a \(C\)-linear localizing motive \(M\), we write
\[
 \TCmref(M;\Zp)[1/q]^\wedge_p,\qquad \TPref(M;\Zp)[1/q]^\wedge_p
\]
for the colimits of \(Z\mapsto(Z[1/q])^\wedge_p\) applied to \(\TC^-\)
and \(\TP\) on the nuclear presentation of \(b^{\OC}M\). Here the colimits
are taken in derived \(p\)-complete modules over
\((\TC^-(\OC;\Zp)[1/q])^\wedge_p\) and \((\TP(\OC;\Zp)[1/q])^\wedge_p\),
respectively.
By \eqref{eq:BMS-coefficients} modulo \(p^n\), both coefficient
spectra have degree-zero ring \(W(C^\flat)\). The induced maps on
homotopy are \(W(C^\flat)\)-linear for \(\can\) and
\(\varphi\)-semilinear for cyclotomic Frobenius.
\end{definition}

\begin{proposition}\label{prop:K1-fibre}
For every \(C\)-linear motive \(M\) there is a natural equivalence
\begin{multline*}
 \KTCref(M;\Zp)\\
 \simeq\fib\bigl(\TCmref(M;\Zp)[1/q]^\wedge_p
 \xrightarrow{\,\can-\varphi\,}\TPref(M;\Zp)[1/q]^\wedge_p\bigr).
\end{multline*}
\end{proposition}

\begin{proof}
Firstly, we prove the claim for each term of the nuclear presentation of
\(b^{\OC}M\). The cyclotomic trace is obtained by applying the symmetric
monoidal cyclotomic \(\THH\) to the mapping spectra out of the tensor
units \cite[\S1.1]{HesselholtNikolaus}. Evaluating it on \(\OC\) and
completing gives the unital map \(K(\OC;\Zp)\to\TC(\OC;\Zp)\). The
canonical map and the Frobenius agree on \(\TC(\OC;\Zp)\) by its
definition as an equalizer. With the coefficient actions obtained by
the lax monoidal structures of the fixed point and Tate functors,
\eqref{eq:TC-fibre} is therefore a fibre
sequence of \(K(\OC;\Zp)\)-modules, and the underlying
\(K(1)\)-localizations of its terms are computed by completed Bott
inversion.

We compare completed inversion of \(q\) and \(\beta\) on modules over
the two coefficient rings in \eqref{eq:BMS-coefficients}. By
Lemma~\ref{lem:complete-detection}, invertibility on a derived
\(p\)-complete module \(Z\) is detected on \(Z/p\). If a congruence
of degree-zero scalars is \(a=b+pz\) and \(b\) acts invertibly on
\(Z/p\), then \(b^{-1}pz\) has square zero there by
Lemma~\ref{lem:square-zero}. Hence \(a=b(1+b^{-1}pz)\) also acts
invertibly on \(Z/p\).

In \(\pi_*\TP(\OC;\Zp)\) the Bott element is \(\mu\sigma\), with
\(\sigma\) invertible. In \(\OC^\flat\), a power of \(\bar\mu\) is
divisible by \(\bar q\), and a power of \(\bar q\) is divisible by
\(\bar\mu\). Lifting both divisibilities to \(\Ainf\) and applying the
preceding observation shows that \(\beta\) and \(q\) are invertible on
the same complete modules. In \(\pi_*\TC^-(\OC;\Zp)\), invertibility
of \(\beta=\varphi^{-1}(\mu)u\) implies invertibility of its factors
and hence of \(q\), since \(\bar q\) divides a power of
\(\overline{\varphi^{-1}(\mu)}\). Conversely, if \(q\) is invertible then
so are \(\varphi^{-1}(\mu)\) and \(\xi\), since their reductions both
divide powers of \(\bar q\). Then \(uv=\xi\) implies invertibility of
\(u\) and hence of \(\beta\). It follows that the two completed
localizations agree with their localization units in both cases.

The canonical map and the Frobenius send \(q\) to \(q\) and \(q^p\),
respectively. They therefore extend to the completed \(q\)-inversions,
and by naturality of the localization units these extensions are the
underlying \(K(1)\)-localizations of the original maps.
Applying the exact functor \(L_{K(1)}\) to \eqref{eq:TC-fibre}, we obtain
the fibre sequence in \(\mathrm{Sp}_{K(1)}\) for each term.

Next, we pass to the colimit. Since the Bott element is invertible on
\((\TC^-(\OC;\Zp)[1/q])^\wedge_p\) and on
\((\TP(\OC;\Zp)[1/q])^\wedge_p\), every derived \(p\)-complete module over
these rings is \(K(1)\)-local. The
forgetful functor on ordinary modules preserves colimits, and derived
\(p\)-completion is computed on the underlying spectra. Thus the colimit of
either diagram of such modules has underlying spectrum the derived
\(p\)-completion of its ordinary spectral colimit. This completed colimit
is \(K(1)\)-local, since it still carries the complete coefficient module
structure. Since \(p\)-inverted spectra are \(K(1)\)-acyclic,
\(K(1)\)-localization factors through derived \(p\)-completion. Therefore the
completed colimit also computes the colimit in \(\mathrm{Sp}_{K(1)}\).
The termwise functors and arrows extend to formal ind-objects before
we apply them to \(\rho(b^{\OC}M)\) and take the actual colimits. The
identifications with the \(K(1)\)-local colimits are natural in the
diagrams and compatible with their colimit units. Hence the realized
arrows are the maps of Definition~\ref{def:witt-branches}, functorially
in \(M\). Since colimits in the stable category \(\mathrm{Sp}_{K(1)}\)
preserve fibre sequences, we obtain the claim.
\end{proof}

For a smooth proper \(K\)-linear category \(\mathcal T\), the group
\(G_K\) acts on \(\mathcal T_C\) through its action on \(C\), and hence
on the invariants by functoriality of base change and refinement, with
semilinear actions over the coefficient rings. For \(g\in G_K\), the
quotient \(g(\bar\xi)/\bar\xi\) is a unit in \(\OC^\flat\), since \(g\)
preserves the valuation. Thus \(g(q)=[g(\bar\xi)/\bar\xi]q\), so the
action extends through completed \(q\)-inversion. The \(G_K\)-representations
studied in this paper are
\[
 \pi_i\KTCref(\mathcal T_C;\Zp)[1/p],\qquad i\in\mathbf Z.
\]
By Proposition~\ref{prop:generic-descent}, if \(\mathcal T\) has a
smooth proper \(\OK\)-linear model \(\mathcal T_0\), this is
\(\pi_iL_{K(1)}\TC(\mathcal T_{0,\OC};\Zp)[1/p]\).

%% file: sec3-derham.tex
\section{Noncommutative de Rham comparison}
\label{sec:derham}

In this section \(K\) is a complete discretely valued extension of
\(\Qp\) with perfect residue field \(k\), and \(C=\widehat{\overline K}\).
We use the notation of Section~\ref{subsec:coefficients}.
In this section, we prove the following theorem. The proof will be
completed in Section~\ref{subsec:proof-derham}.

\begin{theorem}[Noncommutative de Rham comparison]\label{thm:derham}
Let \(\mathcal T\) be a small idempotent-complete smooth proper
\(K\)-linear stable category.
\begin{enumerate}
\item For every \(i\), \(\pi_i\KTCref(\mathcal T_C;\Zp)[1/p]\) is a
finite-dimensional continuous representation of \(G_K\). It is natural
for exact \(K\)-linear functors.
\item There is a natural \(G_K\)-equivariant isomorphism
\[
 \pi_i\KTCref(\mathcal T_C;\Zp)[1/p]\otimes_{\Qp}\BdR
 \xrightarrow{\ \sim\ }\HP_i(\mathcal T/K)\otimes_K\BdR,
\]
which carries the lattice
\(\pi_i\KTCref(\mathcal T_C;\Zp)[1/p]\otimes_{\Qp}\BdR^+\) onto
\[
 \textstyle\sum_jt^{-j}\bigl(\mathrm{Fil}^j\HP_i(\mathcal T/K)\otimes_K\BdR^+\bigr),
\]
where \(\mathrm{Fil}^\bullet\) is the Hodge filtration of
Definition~\ref{def:hodge-filtration}. In particular
\(\pi_i\KTCref(\mathcal T_C;\Zp)[1/p]\) is de Rham, and
\[
 D_{\mathrm{dR}}\bigl(\pi_i\KTCref(\mathcal T_C;\Zp)[1/p]\bigr)
 \simeq\HP_i(\mathcal T/K)
\]
as filtered \(K\)-vector spaces.
\item For \(\mathcal T=\Perf(K)\) one has
\(\pi_{2m}\KTCref(C;\Zp)[1/p]=\Qp(m)\) and the odd groups vanish; the
Bott element corresponds to \(t\tau^{-1}\) with the sign of \(\tau\)
chosen in Proposition~\ref{prop:first-divisor}.
\item Taking \(H_K\)-invariants of the periodic term over the extended
Robba ring and then cyclotomic deperfection gives a finite projective
\'etale \((\varphi,\Gamma_K)\)-module over the cyclotomic Robba ring,
canonically isomorphic to
\(D^\dagger_{\mathrm{rig}}(\pi_i\KTCref(\mathcal T_C;\Zp)[1/p])\)
(Theorem~\ref{thm:phi-gamma}).
\end{enumerate}
\end{theorem}

The main difficulty is that \(\TCmref\) and \(\TPref\) are defined only
through nuclear presentations, so one cannot directly compare them with
periodic cyclic homology. The strategy is to work over an intermediate bounded, or
overconvergent, ring between \(\Ainf\) and \(W(C^\flat)\): we construct
bounded versions \(\TCmref(M;\Zp)^\dagger\) and
\(\TPref(M;\Zp)^\dagger\) over the overconvergent ring \(A^\dagger_q\),
prove that the canonical map and the linearized Frobenius between them
are equivalences for dualizable motives
(Theorem~\ref{thm:bounded-comparison}), and then specialize representatives
at a fixed radius \(r\) to the divisors \(\ker\theta_a\) with
\(\theta_a(p/q^r)\in\OC\). The comparisons between successive divisors
then give the lattice at \(\ker\theta_1\), where periodic cyclic homology
appears (Section~\ref{subsec:rees}).

\subsection{Bounded period rings and refined invariants}
\label{subsec:charts-bounded}
We first introduce the bounded period rings \(A_r\) and \(A^\dagger_q\),
which lie between \(\Ainf[1/q]\) and \(W(C^\flat)\), and the functors
\(T_r\) used to define the bounded refined invariants. We apply \(T_r\)
to each term of a nuclear presentation. After taking the colimits over
the presentation and over \(r\), derived \(p\)-completion recovers
\(\TCmref(M;\Zp)[1/q]^\wedge_p\) and \(\TPref(M;\Zp)[1/q]^\wedge_p\)
(Proposition~\ref{prop:one-sided}). The word ``bounded'' refers to the
growth condition on the Witt coordinates in
Lemma~\ref{lem:bounded-rings}~(1), not to bounds on homotopy groups.

\begin{definition}\label{def:bounded-rings}
For \(r\geq1\) put
\[
 A_r=(\Ainf[p/q^r])^\wedge_p[1/q],\qquad
 A^\dagger_q=\bigcup_{r\geq1}A_r,\qquad B^\dagger_q=A^\dagger_q[1/p].
\]
\end{definition}

\begin{lemma}\label{lem:bounded-rings}
Normalize the valuation of \(C^\flat\) by \(v(\bar q)=1\).
\begin{enumerate}
\item Inside \(W(C^\flat)\), the ring \(A_r\) consists of the Witt
expansions \(\sum_{j\geq0}p^j[x_j]\) with \(v(x_j)+rj\to+\infty\). It is
a Euclidean domain, and the maps \(A_r\to A_{r'}\) for \(r'\geq r\) are
injective and flat.
\item \(A^\dagger_q\) is a discrete valuation ring with uniformizer
\(p\), \(A^\dagger_q/p^n=W(C^\flat)/p^n\) and
\(W(C^\flat)\cap B^\dagger_q=A^\dagger_q\). The Frobenius and its
inverse preserve \(A^\dagger_q\), and \(\mu\) is a unit in
\(A^\dagger_q\).
\end{enumerate}
\end{lemma}

\begin{proof}
Let us prove (1). Let \(U\) be a variable and put
\(f=q^rU-p\in\Ainf[U]\). We first prove that \(\Ainf[U]/f\) is
\(q\)-torsion free and \(p\)-torsion free. Since \(\bar q\) is a
nonzerodivisor in \(\Ainf/p\) and \(p\) is a nonzerodivisor in \(\Ainf\),
we see that \(p\) is a nonzerodivisor in \(\Ainf/q\). Since \(f\) reduces to
\(-p\) modulo \(q\), an equation \(qH=fG\) in \(\Ainf[U]\) implies
\(q\mid G\). Cancelling \(q\), we see that \(\Ainf[U]/f\) is \(q\)-torsion
free. Similarly, \(f\bmod p=\bar q^rU\) is a nonzerodivisor, and hence
\(\Ainf[U]/f\) is \(p\)-torsion free. After inverting \(q\), evaluation at
\(p/q^r\) identifies the quotient with \(\Ainf[1/q]\). Thus \(\Ainf[U]/f\)
embeds into \(\Ainf[1/q]\) with image \(\Ainf[p/q^r]\). Since
\(\Ainf[U]/f\) is \(p\)-torsion free, the sequence
\[
 0\longrightarrow\Ainf[U]\xrightarrow{\ f\ }\Ainf[U]\longrightarrow
 \Ainf[p/q^r]\longrightarrow0
\]
stays exact modulo \(p^n\), and the derived quotients are ordinary. The
left-hand terms have surjective transition maps. Thus, taking inverse
limits, we obtain
\[
 \Ainf[p/q^r]^\wedge_p\simeq\Ainf\langle U\rangle/f,
\]
where the angle brackets denote restricted power series for the
\(p\)-adic topology.

The ring \(\Ainf[p/q^r]^\wedge_p\) embeds into \(W(C^\flat)\). Indeed,
evaluation at \(p/q^r\) gives a map \(\Ainf\langle U\rangle\to W(C^\flat)\).
Let \(h=\sum_ia_iU^i\in\Ainf\langle U\rangle\) with \(h(p/q^r)=0\). We put
\[
 g_i=q^{-r}\sum_{j\geq i+1}a_j(p/q^r)^{j-i-1}\in W(C^\flat).
\]
Then we have \(-pg_0=a_0\) and \(q^rg_{i-1}-pg_i=a_i\) for \(i\geq1\).
Since \(pW(C^\flat)\cap\Ainf=p\Ainf\), we see that \(g_i\in\Ainf\) by
induction on \(i\). The tails defining \(g_i\) tend to zero in
\(W(C^\flat)\), and we have \(p^nW(C^\flat)\cap\Ainf=p^n\Ainf\) by Witt
coordinates. Thus \(\sum_ig_iU^i\) lies in \(\Ainf\langle U\rangle\), and the
above equations give \(h=f\sum_ig_iU^i\). Therefore evaluation embeds
\(\Ainf[p/q^r]^\wedge_p\) into \(W(C^\flat)\). Since \(q\) is a unit in
\(W(C^\flat)\), it still embeds after inverting \(q\).

We turn to the description by Witt expansions. By the above, every
element of \(A_r\) has the form \(q^{-N}\sum_ia_i(p/q^r)^i\) with
\(a_i\in\Ainf\) tending \(p\)-adically to zero. Let \(m_i\) be the first
nonzero Witt index of \(a_i\), with \(m_i=\infty\) if \(a_i=0\). In Witt
degree \(j\), only the terms with \(i+m_i\leq j\) contribute, and their
digits through degree \(j\) have valuation at least \(-N-ri\). A common
lower bound for these digits is preserved by addition, since multiplying
the truncated expansions by a Teichm\"uller element reduces this to
integral Witt vectors. Thus we have
\[
 v(x_j)+rj\geq-N+r\min_{i+m_i\leq j}(j-i),
\]
and the right-hand side tends to infinity since \(m_i\to\infty\).
Conversely, let \(\sum_jp^j[x_j]\) be a Witt expansion with
\(v(x_j)+rj\to+\infty\). Multiplying by a power of \(q\), we may assume
\(v(x_j)+rj\geq0\). We put \(k_j=\max(0,\lceil-v(x_j)/r\rceil)\leq j\).
Then we have
\[
 p^j[x_j]=p^{j-k_j}(p/q^r)^{k_j}[\bar q^{rk_j}x_j],
\]
and the series converges since \(j-k_j\to\infty\). In the notation of
\cite[Hypothesis~2.1 and Definitions~2.2, 2.4]{KedlayaNoetherian},
\(\Ainf[1/q]\) consists of Witt expansions with a common lower bound on
their digit valuations, and the growth condition says
\(p^{-j}|x_j|^{1/r}\to0\). Hence \(A_r\) is its completion for the Gauss
norm with parameter \(1/r\), and
it is a Euclidean domain by \cite[Corollary~2.10]{KedlayaNoetherian}.
The maps \(A_r\to A_{r'}\) are injective since all \(A_r\) embed into
\(W(C^\flat)\), and hence they are flat over the principal ideal domain
\(A_r\). Thus we obtain (1).

Next, we prove (2). Let \(x\) be a nonzero element of \(A^\dagger_q\).
Dividing \(x\) by the power of \(p\) of its first nonzero Witt index and
then by its first Teichm\"uller digit, we reduce the invertibility to
elements \(1+y\) with \(y\) of positive Witt index. For large \(r\), the
\(1/r\)-Gauss norm of \(y\) is less than \(1\), and hence the geometric
series converges in \(A_r\). Thus \(A^\dagger_q\) is a discrete valuation
ring with uniformizer \(p\). Truncating Witt expansions, we obtain
\(A^\dagger_q/p^n=W(C^\flat)/p^n\), and dividing by \(p\), we obtain
\(W(C^\flat)\cap B^\dagger_q=A^\dagger_q\). The Frobenius and its inverse
rescale the slope in the growth condition, and hence they preserve
\(A^\dagger_q\). Finally, we write \(q^\ell=\mu b+pe\). For \(r>\ell\), the
element \(p/q^\ell=q^{r-\ell}(p/q^r)\) lies in \(\Ainf[p/q^r]^\wedge_p\) and
\((p/q^\ell)^j\to0\). Thus
\[
 \mu b=q^\ell\bigl(1-(p/q^\ell)e\bigr)
\]
is a unit in \(A_r\), and we obtain the claim.
\end{proof}

\begin{lemma}\label{lem:teichmuller}
Regard \(\OC^\flat\smallsetminus\{0\}\) as a monoid under multiplication.
There are multiplicative maps
\[
 \Sph[\OC^\flat\smallsetminus\{0\}]\to\TC^-(\OC;\Zp),\qquad
 \Sph[\OC^\flat\smallsetminus\{0\}]\to\TP(\OC;\Zp)
\]
lifting the Teichm\"uller representatives in degree zero; \(\can\) is the
identity on \(\OC^\flat\smallsetminus\{0\}\) and \(\varphi\) is the
\(p\)-th power map. They are compatible with all automorphisms of \(C\).
\end{lemma}

\begin{proof}
The untilt map \(a\mapsto a^\sharp\) from \(\OC^\flat\smallsetminus\{0\}\)
to the multiplicative monoid of \(\OC\) induces a map of circle algebras
\[
 \THH(\Sph[\OC^\flat\smallsetminus\{0\}])
 =\Sph[B^{\mathrm{cy}}(\OC^\flat\smallsetminus\{0\})]\longrightarrow
 \THH(\OC;\Zp).
\]
Firstly, we prove that the augmentation
\[
 \Sph[B^{\mathrm{cy}}(\OC^\flat\smallsetminus\{0\})]\longrightarrow
 \Sph[\OC^\flat\smallsetminus\{0\}]
\]
to the trivial circle action is an equivalence after \(p\)-completion.
Modulo \(p\), it is the cyclic bar augmentation of the perfect
\(\mathbf F_p\)-algebra \(\mathbf F_p[\OC^\flat\smallsetminus\{0\}]\). Since
the cotangent complex of this algebra vanishes, the complete HKR
filtration \cite[\S2.2]{BMS2} shows that it is a mod \(p\) homology
equivalence of connective spectra, and we obtain the claim.

For the cyclotomic compatibility, we note that on cyclic monoids the
unstable Frobenius repeats a cyclic word \(p\) times, and hence its
composite with the augmentation is the \(p\)-th power map. Passing to the
Tate construction as in \cite[Lemma~IV.3.1]{NSCyclotomic}, we obtain the
cyclotomic compatibility; here we use that the finite Tate construction
followed by \(p\)-completion preserves the augmentation equivalence. Taking circle
fixed points, we obtain
\(\Sph[\OC^\flat\smallsetminus\{0\}]\to\TC^-(\OC;\Zp)\), and composing it
with \(\can\), we obtain the map to \(\TP(\OC;\Zp)\).

Finally, we prove that these maps lift the Teichm\"uller
representatives. For a nonzero \(a\in\OC^\flat\), let
\(b_j\in\pi_0\TC^-(\OC;\Zp)\) be the image of \(a^{1/p^j}\). By
construction, its evaluation in \(\OC\) is \((a^{1/p^j})^\sharp\). Since
\(b_{j+\ell}^{p^\ell}=b_j\), the \(\ell\)-th coordinate of \(b_j\bmod p\) in
\(\OC^\flat=\lim_{\mathrm{Frob}}\OC/p\) is the image of
\((a^{1/p^{j+\ell}})^\sharp\). Thus we have \(b_j\equiv[a^{1/p^j}]\bmod p\).
By the same \(p\)-power relation, we have \(b_0\equiv[a]\bmod p^{j+1}\) for
all \(j\), and hence \(b_0=[a]\).
\end{proof}

\begin{definition}\label{def:bounded-charts}
Let \(Z\) be a \(p\)-complete module over \(\TC^-(\OC;\Zp)\) or over
\(\TP(\OC;\Zp)\). For \(r\geq1\), let \(Z[U_r]/f_r\) be the cofiber of
\(f_r=q^rU_r-p\) on the polynomial module \(Z[U_r]\), and put
\[
 T_r(Z)=(Z[U_r]/f_r)^\wedge_p[1/q],\qquad
 T^\dagger(Z)=\operatorname*{colim}_{r\geq1}T_r(Z),
\]
where the transition maps are
induced by \(U_r\mapsto q^{r'-r}U_{r'}\) (using
Lemma~\ref{lem:teichmuller}). For a \(C\)-linear motive \(M\) we define
the \emph{bounded negative and periodic terms}
\[
 \TCmref(M;\Zp)^\dagger,\qquad\TPref(M;\Zp)^\dagger
\]
by applying \(T^\dagger\) to the values of \(\TC^-\) and \(\TP\) on the terms
of the nuclear presentation \(\rho b^{\OC}M\) and realizing in ordinary
modules.
\end{definition}

The bounded negative and periodic terms are modules over the rings
\(T^\dagger(\TC^-(\OC;\Zp))\) and \(T^\dagger(\TP(\OC;\Zp))\),
respectively. The
canonical map preserves \(r\), the Frobenius sends \(r\) to \(pr\) and
\(U_r\) to \(U_{pr}\), and an element \(g\in G_K\) sends \(U_r\) to
\(a_g^{-r}U_r\), where \(a_g\) is the Teichm\"uller lift of
\(g(\bar\xi)/\bar\xi\). These give maps \(\can^\dagger\) and
\(\varphi^\dagger\) between the bounded terms and the action of \(G_K\) on
them when \(M\) comes from \(K\).

We also use the following completions of the terms of the nuclear
presentation, besides those of Definition~\ref{def:witt-branches}.

\begin{definition}
\label{def:other-branches}
\leavevmode
\begin{enumerate}
\item Let \(a\geq0\). We define
\[
 \TCmref(M;\Zp)^\wedge_{\xi_a,\mathbf Q},\qquad
 \TPref(M;\Zp)^\wedge_{\xi_a,\mathbf Q}
\]
by applying the operation \(Z\mapsto(Z[1/p])^\wedge_{\xi_a}\)
to each term, realized in
\(\xi_a\)-complete modules. Their degree-zero coefficient ring is
identified with \(\BdR^+\) via \(\varphi^{-a}\). We also use
\(\TCmref(M;\Zp)[1/u]^\wedge_{\xi,\mathbf Q}\), in which \(u\) is
inverted before completing at \(\xi\).
\item For \(s\geq r\), we put \(g_s=q^s-pV_s\), and we consider the
module \((Z[U_r,V_s]/(f_r,g_s))^\wedge_p[1/p]\). Taking first the inverse limit
over \(s\geq r\) and then the colimit over \(r\) on each term of the
nuclear presentation, and realizing, we define
\(\TPref(M;\Zp)_{\Rob}\). Its degree-zero coefficient is
\(\Rob=\operatorname*{colim}_r\lim_{s\geq r}R_{rs}\), with
\(R_{rs}=(\Ainf[p/q^r,q^s/p])^\wedge_p[1/p]\), the extended Robba ring.
\end{enumerate}
\end{definition}

We use the following lemma to show that the operations above which invert
\(q\) kill the modules over the algebras \(Q'_\nu\) of
Section~\ref{subsec:motives}, for large radii.

\begin{lemma}\label{lem:Q-vanishing}
Let \(R\) be an \(\mathbb E_\infty\)-algebra over \(\TC^-(\OC;\Zp)\) or over
\(\TP(\OC;\Zp)\) such that \(q^m=p\kappa\) in \(\pi_0R\) for some \(m\geq1\)
and \(\kappa\in\pi_0R\), and let \(Z\) be an \(R\)-module.
\begin{enumerate}
\item The endomorphism \(q^{2m}\) of \(Z/p\) is zero.
\item For \(r>m\) and \(s\geq r\), the endomorphism \(q^{2m}\) is zero on
\((Z[U_r]/f_r)^\wedge_p\) and on \((Z[U_r,V_s]/(f_r,g_s))^\wedge_p\).
\end{enumerate}
\end{lemma}

\begin{proof}
Since \(R\) and the polynomial algebras \(R[U_r]\) and \(R[U_r,V_s]\) are
\(\mathbb E_\infty\), their elements of degree zero act on modules by natural
endomorphisms which commute with \(\Sigma\), and on a fixed module the
endomorphisms given by these elements commute with each other. We use
Lemma~\ref{lem:square-zero} for these endomorphisms.

Firstly, we prove (1). By Lemma~\ref{lem:square-zero}~(1), the endomorphism
\(p^2\) of \(Z/p\) is zero. Since \(q^m=p\kappa\) in \(\pi_0R\), we have
\(q^{2m}=p^2\kappa^2=0\) on \(Z/p\).

Next, we prove (2). We put \(W=Z[U_r]/f_r\), regarded as an
\(R[U_r]\)-module, and \(Y=W^\wedge_p\). By Lemma~\ref{lem:square-zero}~(1),
\(f_r^2\) is zero on \(W\). Since \(p\)-completion is a functor of
\(R[U_r]\)-modules, \(f_r^2\) is also zero on \(Y\), and on \(Y/p\). By
Lemma~\ref{lem:square-zero}~(1) again, \(p^2\) is zero on \(Y/p\). We put
\(h=1-q^{r-m}U_r\kappa\) in \(\pi_0R[U_r]\). Since \(q^rU_r=f_r+p\), we have
\[
 (q^{r-m}U_r)^r=U_r^m(q^rU_r)^{r-m}=U_r^m(f_r+p)^{r-m}.
\]
On \(Y/p\), the commuting endomorphisms \(f_r\) and \(p\) have zero squares,
and hence \((f_r+p)^3=0\). Since \(r-m\geq1\), the endomorphism
\((q^{r-m}U_r\kappa)^{3r}=\kappa^{3r}U_r^{3m}(f_r+p)^{3(r-m)}\) is zero on
\(Y/p\). Thus \(h\) is invertible on \(Y/p\), with inverse
\(\sum_{k<3r}(q^{r-m}U_r\kappa)^k\). Since \(Y\) is derived \(p\)-complete,
Lemma~\ref{lem:complete-detection} shows that \(h\) is invertible on \(Y\).
In \(\pi_0R[U_r]\), we have the identity
\begin{equation}\label{eq:support-killing}
 q^mh=q^m-(f_r+p)\kappa=-f_r\kappa .
\end{equation}
Hence, on \(Y\), we have \(q^{2m}h^2=f_r^2\kappa^2=0\). Since \(h^2\) is
invertible and commutes with \(q^{2m}\), we obtain \(q^{2m}=0\) on \(Y\).

For the second module, we apply the above to the \(R[V_s]\)-module
\(Z[V_s]/g_s\) in place of \(Z\). Since \(q^m=p\kappa\) also holds in
\(\pi_0R[V_s]\), we see that \(q^{2m}\) is zero on
\(\bigl((Z[V_s]/g_s)[U_r]/f_r\bigr)^\wedge_p=(Z[U_r,V_s]/(f_r,g_s))^\wedge_p\),
and we obtain (2).
\end{proof}

By \eqref{eq:support-relation}, the assumption of
Lemma~\ref{lem:Q-vanishing} holds for \(R=\TC^-(Q'_\nu;\Zp)\) and
\(R=\TP(Q'_\nu;\Zp)\). On their extensions of scalars along the Frobenius,
it holds with \(pm\) in place of \(m\), since the Witt vector Frobenius
carries \(q^m=p\kappa\) to \(q^{pm}=p\varphi(\kappa)\).

\begin{proposition}\label{prop:one-sided}
Let \(Z\) be a derived \(p\)-complete module over \(\TC^-(\OC;\Zp)\) or
over \(\TP(\OC;\Zp)\).
\begin{enumerate}
\item The completion of \(Z[1/q]\to T^\dagger(Z)\) at \(p\) is an
equivalence, and \((Z[1/q])^\wedge_p=(Z[1/\xi])^\wedge_p\).
\item If \(\theta_a(q)^r\) divides \(p\) in \(\OC\), then
\((Z/\xi_a^n)[1/p]\to T_r(Z)/\xi_a^n\) is an equivalence for all
\(n\geq1\). This gives a map \(T_r(Z)\to(Z[1/p])^\wedge_{\xi_a}\) under
\(Z\). The maps for \(r\) and \(r'\geq r\) commute with the transition
\(T_r(Z)\to T_{r'}(Z)\) when \(\theta_a(q)^{r'}\) divides \(p\).
For every \(r\) the condition holds for all sufficiently large \(a\).
\item The bounded terms descend along scalar extension to \(C\)-linear
motives, are computed by applying \(T^\dagger\) to \(\TC^-\) and
\(\TP\) on dualizable \(\OC\)-linear motives, and
their \(p\)-completions are \(\TCmref(M;\Zp)[1/q]^\wedge_p\) and \(\TPref(M;\Zp)[1/q]^\wedge_p\).
\item \(\pi_*T^\dagger(\TC^-(\OC;\Zp))\) and \(\pi_*T^\dagger(\TP(\OC;\Zp))\)
are even, with each even group a line over
\(A^\dagger_q\subset W(C^\flat)\).
\end{enumerate}
\end{proposition}

\begin{proof}
Let us prove (1). Once \(q\) is invertible, \(f_r\) is a unit times the
monic operator \(U_r-p/q^r\). Thus the constants give an equivalence
\[
 Z[1/q]\simeq(Z[U_r]/f_r)[1/q].
\]
The same holds modulo \(p^n\), and completion is detected modulo \(p^n\).
Thus we obtain (1).

Next, we prove (2). We put \(N=Z/\xi_a^n\) and write \(p=q^ry+d\) with
\(d\in(\xi_a)\). Then we have \(d^{2n}=0\) on \(N\). Let \(\mathrm{sh}\) be the
backward shift on \(N[U_r]\). Then the cofiber of the constants in
\(N[U_r]/f_r\) is the cofiber of \(q^r-p\,\mathrm{sh}\) on \(N[U_r]\), and we have
\[
 q^r-p\,\mathrm{sh}=q^r(1-y\,\mathrm{sh})-d\,\mathrm{sh},
\]
We take the \(p\)-completion of this cofiber sequence. The inverse
\(\sum_{j\geq0}(y\,\mathrm{sh})^j\) of \(1-y\,\mathrm{sh}\) on the
ordinary polynomial module is defined on each monomial by a finite sum,
so its completion is again an inverse. The completed error
\(d\,\mathrm{sh}\) still has zero \(2n\)-th power. Hence the completed
operator is an equivalence after inverting \(q\). Since \(\theta_a(q)\)
and \(p\) divide powers of each other in \(\OC\), the corresponding
divisibilities hold modulo \(\xi_a\). The error in lifting either
divisibility acts nilpotently on \(N\) and on its scalar extensions and
completions. Thus inverting either \(p\) or \(q\) makes the other one
invertible on these modules. Since finite scalar cofibers commute with
completion, this identifies the constants map with the equivalence in (2).
The transitions \(T_r\to T_{r'}\) fix the constants and carry \(f_r\)
to \(f_{r'}\), so
the equivalences commute with changes of admissible radius and with
reduction in \(n\).

Next, we prove (3). Let \(Z\) be a module over \(\TC^-(Q'_\nu;\Zp)\) or
over \(\TP(Q'_\nu;\Zp)\). By Lemma~\ref{lem:Q-vanishing}~(2), for all
\(r>m\), a power of \(q\) is zero on \((Z[U_r]/f_r)^\wedge_p\). Since \(T_r\)
inverts \(q\), we have \(T_r(Z)=0\). Thus \eqref{eq:support-presentation}
gives the descent. A dualizable
integral motive has a constant nuclear presentation by
Lemma~\ref{lem:dualizable-constant}, which gives the asserted values.
Since completion commutes with the realization, we obtain
(3) by (1).

Finally, we prove (4). The ordinary quotient of \(\Ainf[U_r]\) by \(f_r\)
is identified with \(\Ainf[p/q^r]\) by \(U_r\mapsto p/q^r\), and it is
\(q\)-torsion free. By
evaluating at \(U_r=p/q^r\), its \(p\)-completion injects into
\(W(C^\flat)\), as in the proof of Lemma~\ref{lem:bounded-rings}. Thus we
obtain (4).
\end{proof}

\subsection{Euler classes and the two telescopes}
\label{subsec:telescopes}
To compare the bounded negative and periodic terms, we need explicit
descriptions of the canonical map and the cyclotomic Frobenius on each
\(T_r\). We describe them as telescopes obtained by inverting Euler
classes: the canonical map inverts \(v\), and the Frobenius inverts
\(u\) (Theorem~\ref{thm:telescopes}).

We first recall Thom trivializations and Euler classes. Let \(J\) be an
\(\mathbb E_\infty\)-ring equipped with an \(S^1\)-action through
\(\mathbb E_\infty\)-ring maps, and suppose that \(\pi_*J\) is concentrated
in even degrees. We put \(A_J=J^{hS^1}\). For \(k\geq1\), let
\(\lambda_k\) be the complex line of weight \(k\).

\begin{lemma}\label{lem:thom}
For every \(k\geq1\), there is an equivariant \(J\)-linear equivalence
\(\Sigma^2J\simeq J\otimes S^{\lambda_k}\).
\end{lemma}

\begin{proof}
The \(J\)-linear maps from \(\Sigma^2J\) to \(J\otimes S^{\lambda_k}\) form
a local system of mapping spectra on \(BS^1=\mathbf{CP}^\infty\), whose
underlying spectrum is equivalent to \(J\). We construct a section of
this local system by induction on the skeleta of \(\mathbf{CP}^\infty\).
Over the zero cell, we choose the suspension of the unit. The obstruction
to extending a section across a \(2d\)-cell lies in \(\pi_{2d-1}J\), which
vanishes since \(J\) is even; this holds also for the twisted local system,
since a cell is contractible. Thus we obtain compatible sections over the
skeleta. Since the sections over \(\mathbf{CP}^\infty\) are the inverse
limit of the sections over the skeleta, we obtain an equivariant map
\(\Sigma^2J\to J\otimes S^{\lambda_k}\), which is an equivalence on the
underlying \(J\)-modules.
\end{proof}

Let \(e_k\in\pi_{-2}A_J\) be the Euler class of \(\lambda_k\), that is, the
class of the composite of \(J\to J\otimes S^{\lambda_k}\), induced by
\(S^0\to S^{\lambda_k}\), with the equivalence of Lemma~\ref{lem:thom}.

\begin{lemma}\label{lem:euler-restriction}
Let \(X\) be an equivariant \(J\)-module, and let \(k\geq1\). Then the
restriction map induces an equivalence
\[
 (A_J/e_k)\otimes_{A_J}X^{hS^1}\simeq X^{hS^1}/e_k
 \xrightarrow{\ \sim\ }X^{hC_k}.
\]
In particular, we have \(A_J/e_1\simeq J\).
\end{lemma}

\begin{proof}
We apply equivariant maps into \(X\) to the cofiber sequence
\[
 (S^1/C_k)_+\longrightarrow S^0\longrightarrow S^{\lambda_k}.
\]
By Lemma~\ref{lem:thom}, the first map of the resulting fibre sequence
\[
 \Sigma^{-2}X^{hS^1}\longrightarrow X^{hS^1}\longrightarrow X^{hC_k}
\]
is multiplication by \(e_k\). Here the last term is identified with
\(X^{hC_k}\), since equivariant maps out of the orbit \((S^1/C_k)_+\) are
given by restriction to \(C_k\). Thus we obtain the first assertion.
Applying this to \(X=J\) and \(k=1\), we obtain \(A_J/e_1\simeq J\).
\end{proof}

\begin{lemma}\label{lem:euler-descent}
\leavevmode
\begin{enumerate}
\item For every equivariant \(J\)-module \(X\), the \(A_J\)-module
\(X^{hS^1}\) is derived \(e_1\)-complete.
\item Taking circle fixed points gives an equivalence from equivariant
\(J\)-modules to derived \(e_1\)-complete \(A_J\)-modules, which is
symmetric monoidal for the completed tensor product. The same holds for
\(p\)-complete objects.
\end{enumerate}
\end{lemma}

\begin{proof}
Let us prove (1). The inverse \(e_1\)-multiplication tower of
\(X^{hS^1}\) is the tower of sections obtained from the desuspended
representation spheres \(S^{-m\lambda_1}\). Each transition map is null on
underlying spectra, and hence the limit of the local systems is zero.
Since taking sections preserves limits, the limit of the tower vanishes,
and we obtain (1).

Next, we prove (2). Equivariant extension of scalars along the
evaluation \(A_J\to J\) is left adjoint to taking sections. Let \(N\)
be a derived \(e_1\)-complete \(A_J\)-module. By
Lemma~\ref{lem:euler-restriction} for \(k=1\), the unit
\(N\to(N\otimes_{A_J}J)^{hS^1}\) reduces modulo \(e_1\) to the
identity of \(N\otimes_{A_J}J\). Since both sides are derived
\(e_1\)-complete by (1), Lemma~\ref{lem:complete-detection} shows that
the unit is an equivalence. On the underlying modules, the counit
\(X^{hS^1}\otimes_{A_J}J\to X\) is the equivalence of
Lemma~\ref{lem:euler-restriction} for \(k=1\). Thus taking sections
is an equivalence. Since extension of scalars preserves tensor products
and \(J=A_J/e_1\) detects equivalences between complete modules, this
equivalence is symmetric monoidal for the completed tensor product. The
proof uses only cofibers and limits, and hence it also applies to
\(p\)-complete objects.
\end{proof}

\begin{lemma}\label{lem:euler-classes}
Let \(J=\THH(\OC;\Zp)\). Then \(e_1\) is a unit times \(v\), and for every
\(a\geq1\) we have
\begin{equation}\label{eq:euler}
 e_{p^a}\sim v\prod_{j=1}^a\xi_j,
\end{equation}
where \(\sim\) means equality up to a unit. Moreover, the corresponding
Euler class for the residual circle is a unit times
\(\sigma^{-1}\prod_{j=1}^a\xi_j\).
\end{lemma}

\begin{proof}
Firstly, we prove that \(e_1\) is a unit times \(v\). By
Lemma~\ref{lem:euler-restriction}, we have the cofiber sequence
\[
 \Sigma^{-2}A_J\xrightarrow{\ e_1\ }A_J\longrightarrow J .
\]
Since \(\pi_{-2}J=0\), multiplication by \(e_1\) from \(\pi_0A_J\) to
\(\pi_{-2}A_J\) is surjective. Since \(\pi_{-2}A_J=\Ainf v\) by
\eqref{eq:BMS-coefficients}, we see that \(e_1\) is a unit times \(v\).

Next, we prove \eqref{eq:euler} by induction on \(a\). A residual line of
weight \(p^{a-1}\) inflates to a line of weight \(p^a\). By the projection
formula, the map from \(C_p\)-fixed points to the finite Tate
construction carries the Thom trivialization of weight \(p^a\) to a
trivialization of the residual line. Indeed, the sphere of the inflated
line has trivial \(C_p\)-action and is dualizable. It passes through
fixed points by dualizability and through Tate by the norm cofiber
sequence, in each case with its residual circle action. Extending the
Thom trivialization of weight \(p^{a-1}\) along the coefficient Frobenius
gives another trivialization of that line over the same coefficient.
The two trivializations differ by a unit of the residual fixed point
ring in degree zero. Thus
\(\can(e_{p^a})\) and \(\varphi(e_{p^{a-1}})\) agree up to a unit. By the
induction hypothesis, or by the first assertion if \(a=1\), and by
\eqref{eq:BMS-coefficients}, we have
\[
 \varphi(e_{p^{a-1}})\sim\varphi(v)\prod_{j=2}^a\xi_j
 =\sigma^{-1}\prod_{j=1}^a\xi_j .
\]
Since \(\pi_{-2}A_J=\Ainf v\), \(\can\) is the identity in degree zero and
\(\can(v)=\sigma^{-1}\), we obtain \eqref{eq:euler}. The last assertion
follows from the above display, since the residual Euler class is
\(\can(e_{p^a})\) up to a unit.
\end{proof}

\begin{proposition}\label{prop:can-telescope}
For a derived \(p\)-complete equivariant \(\THH(\OC;\Zp)\)-module \(X\) there is a
natural equivalence
\[
 (X^{hS^1}[1/v])^\wedge_{p,\xi_1}\xrightarrow{\ \sim\ }
 \bigl((X^{tC_p})^\wedge_p\bigr)^{h(S^1/C_p)},
\]
whose composite with the map from \(X^{hS^1}\) is \(\can\). In particular,
\[
 \TP(\OC;\Zp)\simeq \TC^-(\OC;\Zp)[1/v]^\wedge_{p,\xi_1},
\]
and the canonical map
\(\TC^-(X;\Zp)\to\TP(X;\Zp)\) is completed scalar extension along \(\TC^-(\OC;\Zp)\to
\TC^-(\OC;\Zp)[1/v]\).
\end{proposition}

\begin{proof}
Firstly, we compare the homotopy fixed points of \(X\otimes S^{m\lambda}\)
with the Tate construction of \(X\). Let \(\lambda=\lambda_1\) be the complex
line of weight one, and let \(S(m\lambda)\) be the unit sphere of
\(m\lambda\). For \(m\geq0\), the map \(S^0\to S^\lambda\) induces maps
\(X\otimes S^{m\lambda}\to X\otimes S^{(m+1)\lambda}\). The cofiber of
\(S^0\to S^{m\lambda}\) is the suspension of \(S(m\lambda)_+\). Since
\(S(m\lambda)\) is a finite free \(C_p\)-CW complex, the Tate construction
of \(X\otimes S(m\lambda)_+\) vanishes. Thus the maps
\(X^{tC_p}\to(X\otimes S^{m\lambda})^{tC_p}\) are equivalences, and the
canonical maps from the homotopy fixed points to the Tate constructions
induce a map
\[
 \operatorname*{colim}_m(X\otimes S^{m\lambda})^{hC_p}\longrightarrow
 X^{tC_p},
\]
whose restriction to the term \(m=0\) is the canonical map
\(X^{hC_p}\to X^{tC_p}\). This map is equivariant for \(S^1/C_p\) and linear
over \(\THH(\OC;\Zp)^{hC_p}\).

Let us prove that this map is an equivalence. By the norm cofiber
sequences, its fibre is the colimit of \((X\otimes S^{m\lambda})_{hC_p}\).
Since homotopy orbits commute with colimits, this is the homotopy orbits
of \(\operatorname*{colim}_mX\otimes S^{m\lambda}\). After forgetting the
action, the map \(S^0\to S^\lambda\) is null, and hence this colimit
vanishes. Thus the map is an equivalence.

Next, we take the homotopy fixed points for \(S^1/C_p\). We regard
\(\THH(\OC;\Zp)^{hC_p}\) as an \(\mathbb E_\infty\)-ring with the action of
\(S^1/C_p\). Then we have
\[
 \bigl(\THH(\OC;\Zp)^{hC_p}\bigr)^{h(S^1/C_p)}\simeq\TC^-(\OC;\Zp).
\]
By Lemma~\ref{lem:euler-restriction} for \(k=p\) and
Lemma~\ref{lem:euler-classes}, \(\THH(\OC;\Zp)^{hC_p}\) is the cofiber of
multiplication by a unit times \(v\xi_1\) on \(\TC^-(\OC;\Zp)\). By
\eqref{eq:BMS-coefficients}, \(v\xi_1\) is a nonzerodivisor on
\(\pi_*\TC^-(\OC;\Zp)\), and hence \(\pi_*(\THH(\OC;\Zp)^{hC_p})\) is
concentrated in even degrees. The line of weight one for \(S^1/C_p\) is the
line \(\lambda_p\) for \(S^1\), and hence its Euler class is a unit times
\(e_p\), that is, a unit times \(v\xi_1\). Thus, by
Lemma~\ref{lem:euler-descent} for \(\THH(\OC;\Zp)^{hC_p}\) and \(S^1/C_p\),
taking the homotopy fixed points for \(S^1/C_p\) is an equivalence from
\(p\)-complete equivariant \(\THH(\OC;\Zp)^{hC_p}\)-modules to derived
\((p,v\xi_1)\)-complete \(\TC^-(\OC;\Zp)\)-modules. Colimits in the latter
category are the \((p,v\xi_1)\)-completions of colimits of modules.
Since \(((X\otimes S^{m\lambda})^{hC_p})^{h(S^1/C_p)}\simeq
(X\otimes S^{m\lambda})^{hS^1}\), we obtain
\[
 \bigl((X^{tC_p})^\wedge_p\bigr)^{h(S^1/C_p)}\simeq
 \Bigl(\operatorname*{colim}_m(X\otimes S^{m\lambda})^{hS^1}\Bigr)^\wedge_{p,v\xi_1}.
\]

Next, we compute the colimit on the right. By Lemma~\ref{lem:thom} for
\(J=\THH(\OC;\Zp)\) and \(k=1\), we have
\((X\otimes S^{m\lambda})^{hS^1}\simeq\Sigma^{2m}X^{hS^1}\), and under these
equivalences the maps of the colimit are multiplication by \(e_1\). By
Lemma~\ref{lem:euler-classes}, \(e_1\) is a unit times \(v\). Thus the
colimit is \(X^{hS^1}[1/v]\). Since \(v\) is invertible on it, its
\((p,v\xi_1)\)-completion is its \((p,\xi_1)\)-completion, and we obtain
the equivalence of the statement. Its composite with the map from
\(X^{hS^1}\) is induced by the term \(m=0\), that is, by the canonical map
\(X^{hC_p}\to X^{tC_p}\), and hence it is \(\can\).

Finally, we consider \(X=\THH(\OC;\Zp)\). By \eqref{eq:BMS-coefficients},
the map from \(\TC^-(\OC;\Zp)[1/v]\) to \(\TP(\OC;\Zp)\) induces on homotopy
groups the isomorphism
\[
 \Ainf[v^{\pm1}]\longrightarrow\Ainf[\sigma^{\pm1}],\qquad v\longmapsto\sigma^{-1}.
\] Thus \(\TC^-(\OC;\Zp)[1/v]\) is already
\((p,\xi_1)\)-complete and equivalent to \(\TP(\OC;\Zp)\). Since
\(X^{hS^1}[1/v]\) is the scalar extension of \(X^{hS^1}\) along
\(\TC^-(\OC;\Zp)\to\TC^-(\OC;\Zp)[1/v]\), we obtain the remaining assertions.
If \(X\) is not \(p\)-complete, then \(p\) is invertible on the fibre of
\(X\to X^\wedge_p\). Its \(C_p\)-Tate construction vanishes, and its circle
fixed points vanish after \(p\)-completion. Thus the assertions also hold for
such \(X\), with \(X^{hS^1}\) replaced by \(\TC^-(X;\Zp)\).
\end{proof}

Next, we describe the cyclotomic Frobenius in the same way. The cyclotomic
Frobenius of \(\THH(\OC;\Zp)\) is a map of \(\mathbb E_\infty\)-rings
\[
 \varphi\colon\THH(\OC;\Zp)\longrightarrow(\THH(\OC;\Zp)^{tC_p})^\wedge_p,
\]
which is equivariant for the action of \(S^1\) on the source and that of
\(S^1/C_p\) on the target. Extension of scalars along \(\varphi\), followed by
\(p\)-completion, is a symmetric monoidal functor from \(p\)-complete
equivariant \(\THH(\OC;\Zp)\)-modules to \(p\)-complete equivariant
\((\THH(\OC;\Zp)^{tC_p})^\wedge_p\)-modules. The homotopy fixed points of
the target ring for \(S^1/C_p\) are \(\TP(\OC;\Zp)\), and its Euler class
is a unit times \(\sigma^{-1}\xi_1\) by Lemma~\ref{lem:euler-classes}.
Using the residual Thom equivalence in that proof, the orbit cofiber
sequence for the weight-one line identifies the underlying target
ring with the cofiber of this Euler class on \(\TP(\OC;\Zp)\).
The class is a nonzerodivisor on \(\Ainf[\sigma^{\pm1}]\), so the target
ring is even. By \eqref{eq:BMS-coefficients}, Frobenius on the
homotopy of the coefficient fixed points acts by Witt vector
Frobenius on \(\Ainf\) and sends \(u\) to \(\sigma\). Thus, under the
equivalences of Lemma~\ref{lem:euler-descent}, this functor becomes the
functor
\begin{equation}\label{eq:frobenius-source}
 \varphi^*\TC^-(X;\Zp)=\bigl(\TP(\OC;\Zp)\otimes_{\TC^-(\OC;\Zp),\varphi}\TC^-(X;\Zp)\bigr)^\wedge_{p,\xi_1}
\end{equation}
from derived \((p,v)\)-complete \(\TC^-(\OC;\Zp)\)-modules to derived
\((p,\xi_1)\)-complete \(\TP(\OC;\Zp)\)-modules. In particular, the functor
\eqref{eq:frobenius-source} is strong symmetric monoidal.

For a \(p\)-complete cyclotomic \(\THH(\OC;\Zp)\)-module \(X\), the
cyclotomic Frobenius \(X\to(X^{tC_p})^\wedge_p\) is linear over \(\varphi\),
and hence it factors through the extension of scalars of \(X\) along
\(\varphi\). Taking the homotopy fixed points, we see that the cyclotomic
Frobenius of \(\TC^-(X;\Zp)\) factors as
\[
 \TC^-(X;\Zp)\longrightarrow\varphi^*\TC^-(X;\Zp)\longrightarrow\TP(X;\Zp),
\]
where the first map is the unit of the extension of scalars and the second
map is the \(\TP(\OC;\Zp)\)-linear extension of \(\varphi\). Thus the second
map is a monoidal transformation from the strong monoidal functor
\eqref{eq:frobenius-source} to the lax monoidal functor \(\TP(-;\Zp)\). Its
component at \(X=\THH(\OC;\Zp)\) is the identity of \(\TP(\OC;\Zp)\), and
hence its component at the unit is an equivalence.

\begin{lemma}\label{lem:cofiber-algebras}
Let \(R\) be one of the ring spectra
\[
 \TC^-(\OC;\Zp)[U_r]^\wedge_{p,v},\qquad
 \TC^-(\OC;\Zp)[U_r]^\wedge_{p,q},\qquad
 \TP(\OC;\Zp)[U_r]^\wedge_{p,q},
\]
where \(U_r\) has degree zero, and put \(f_r=q^rU_r-p\).
\begin{enumerate}
\item The homotopy groups of \(R\) vanish in odd degrees, and \(f_r\) is a
nonzerodivisor on \(\pi_*R\). The cofiber \(R/f_r\) admits a unital
associative algebra structure. These structures can be chosen compatibly
with the maps given by \(U_r\mapsto q^{r'-r}U_{r'}\) for \(r'>r\).
\item Let \(D\) be an associative algebra in a stable symmetric monoidal
category with relative tensor products. Give \(D\otimes Z\) the left and
right actions of multiplication on its \(D\)-factor, moving the
right-hand copy of \(D\) past \(Z\) by the symmetry. Then the functor
\(Z\mapsto D\otimes Z\) into \(D\)-bimodules is strong monoidal for the
relative tensor product over \(D\).
\end{enumerate}
\end{lemma}

\begin{proof}
Firstly, we prove that the homotopy groups of \(R\) vanish in odd degrees,
and that each even homotopy group of \(R\) is free of rank one over
\(\Ainf[U_r]^\wedge_{p,q}\). The homotopy groups of \(\TC^-(\OC;\Zp)\) and
\(\TP(\OC;\Zp)\) have this property over \(\Ainf\). For the two
\((p,q)\)-completions, we argue as follows. On \(\Ainf[U_r]/p^a\), the graded
pieces of the \(p\)-adic filtration are isomorphic to \(\OC^\flat[U_r]\), on
which \(q^b\) acts by the nonzerodivisor \(\bar q^b\). Thus \(q^b\) is
regular modulo every \(p^a\), and \(p\) is regular modulo \(q^b\). Hence the
completion at \((p,q)\) can be computed degreewise, and we obtain the claim.
For the \((p,v)\)-completion, modulo \(p^n\), the \(p\)-adic filtration,
whose graded pieces are modules over \(\Ainf/p=\OC^\flat\), shows that \(v\)
is regular on the graded coefficient. In any fixed degree, the powers of
\(v\) correspond, from a sufficiently late exponent on, to powers of \(\xi\)
on the coefficient line. Since the transition maps of the towers of
quotients are surjective, we obtain the claim.

Next, we prove that \(f_r\) is a nonzerodivisor. The degree-zero
coefficient \(\Ainf[U_r]^\wedge_{p,q}\) is \(p\)-torsion free and
\(p\)-adically separated, and its reduction modulo \(p\) is the domain
\(\OC^\flat\langle U_r\rangle\). The element \(f_r\) reduces to the nonzero
element \(\bar q^rU_r\). By reduction and successive division by \(p\), we
see that \(f_r\) is a nonzerodivisor on the degree-zero coefficient, and
hence on \(\pi_*R\).

Finally, we construct the algebra structures. Since \(R\) is even and
\(f_r\) is a nonzerodivisor, Angeltveit's obstruction groups for an
associative structure on \(R/f_r\) lie in odd degrees of an even module,
and hence they vanish by \cite[Theorem~3.1 and Corollary~3.2]{Angeltveit}.
For \(r'>r\), the substitution \(U_r\mapsto q^{r'-r}U_{r'}\) sends \(f_r\) to
\(f_{r'}\), and it preserves the actions of \(p\), \(q\) and \(v\). Thus it
induces maps of the completed polynomial algebras and of their cofibers by
\(f_r\) and \(f_{r'}\). We choose the algebra structure for the first radius,
and we obtain the structures for larger radii by extension of scalars along
these maps. This proves (1). For (2), we have
\[
 (D\otimes Z)\otimes_D(D\otimes Z')\simeq D\otimes Z\otimes Z',
\]
by moving \(Z\) and \(Z'\) outside the relative tensor product and
using \(D\otimes_D D\simeq D\). The two outside \(D\)-actions descend
to multiplication on the remaining \(D\)-factor. Associativity and
the unit follow from those of the relative tensor product.
\end{proof}

\begin{theorem}\label{thm:telescopes}
Let \(X\) be an absolute cyclotomic \(\THH(\OC)\)-module, and put
\(Y_r(Z)=(Z[U_r]/(q^rU_r-p))^\wedge_p\).
\begin{enumerate}
\item Before inverting \(q\), the canonical map on \(Y_r\) is
\[
 Y_r(\TC^-(X;\Zp))\longrightarrow Y_r(\TC^-(X;\Zp))[1/v]^\wedge_{p,q},
\]
and the Frobenius factors as
\[
 \begin{aligned}
 Y_r(\TC^-(X;\Zp))&\to Y_r(\TC^-(X;\Zp))[1/u]^\wedge_{p,q}\\
 &\xrightarrow{\ \sim\ }Y_{pr}(\varphi^*\TC^-(X;\Zp))\to Y_{pr}(\TP(X;\Zp)),
 \end{aligned}
\]
where the middle equivalence uses the Witt vector Frobenius on
coefficients.
\item We give the cofiber \(\TC^-(\OC;\Zp)[U_r]^\wedge_{p,v}/f_r\) the
algebra structure of Lemma~\ref{lem:cofiber-algebras}. Let \(M\)
be a dualizable \(C\)-linear motive. Then, for all sufficiently large
\(r\), there are
dualizable bimodules \(X_r\) over these algebras in the \(q\)-localized
ind-category of \((p,v)\)-complete
\(\TC^-(\OC;\Zp)[U_r]^\wedge_{p,v}\)-modules, compatible with the radius
maps, such that the bounded negative term \(\TCmref(M;\Zp)^\dagger\) is
the colimit of \(\map(\mathbf 1,\mathrm{For}(X_r))\) over \(r\).
\end{enumerate}
\end{theorem}

\begin{proof}
Let us prove (1).
Let \(Z\) be jointly \((p,q)\)-complete, and let \(\mathrm{sh}\) be the backward
shift on \(Z[U_r]\). Modulo \(p^n\), the cofiber of the constants is that
of \(q^r-p\,\mathrm{sh}\). Since \((p\,\mathrm{sh})^{2n}=0\), the
difference of powers expresses \(q^{2nr}\) as a multiple of this
operator on both its source and target. On the cofiber its action
therefore factors through the connecting map and has zero composite
with that map, so \(q^{4nr}\) acts by zero. Since \(Z/p^n\) is
\(q\)-complete, the cofiber sequence of the constants shows that
\((Z/p^n)[U_r]/f_r\) is \(q\)-complete. Taking the limit over \(n\)
shows that \(Y_r(Z)\) is jointly complete. Reduction by \(p^n\) and
\(q^b\) commutes with the polynomial extension and the \(f_r\)-cofiber.
The completion unit on the polynomial module therefore gives
\begin{equation}\label{eq:joint-chart}
 Y_r(Z)\simeq(Z[U_r])^\wedge_{p,q}/f_r .
\end{equation}
For a homogeneous scalar \(x\), reduction by \(p^n\) and \(q^b\) also
commutes with the telescope inverting \(x\). The completion units
induce equivalences on these quotients. By applying polynomial
extension and the \(f_r\)-cofiber to these units and taking the limit
over \(n\) and \(b\), we obtain, under \(Y_r(Z)\),
\[
 (Y_r(Z)[1/x])^\wedge_{p,q}
 \simeq Y_r\bigl((Z[1/x])^\wedge_{p,q}\bigr).
\]
By Lemma~\ref{lem:euler-descent}, \(\TC^-(X;\Zp)\) is \(v\)-complete, and
hence it is \(\xi\)-complete and jointly \((p,q)\)-complete. For \(x=v\),
Proposition~\ref{prop:can-telescope} identifies the completion of the
telescope and its map from the initial term with the canonical map.
For \(x=u\), the coefficient Frobenius identifies
\(\TC^-(\OC;\Zp)[1/u]\) with \(\TP(\OC;\Zp)\) by
\eqref{eq:BMS-coefficients}. Under this identification \(q\) acts
through \(q^p\), which gives the same completion. The substitution
\(U_r\mapsto U_{pr}\) carries \(f_r\) to \(f_{pr}\). The map from the
completed telescope to the periodic term is thus the map induced by
the linearized Frobenius of \eqref{eq:frobenius-source}. All these
identifications use the localization and completion units, and hence
preserve the two maps out of \(Y_r(\TC^-(X;\Zp))\).

Next, we prove (2). We first construct the bimodules. We apply
Lemma~\ref{lem:cofiber-algebras}~(2) to the algebra
\(D=\TC^-(\OC;\Zp)[U_r]^\wedge_{p,v}/f_r\) in the \(q\)-localized
ind-category of \((p,v)\)-complete
\(\TC^-(\OC;\Zp)[U_r]^\wedge_{p,v}\)-modules, and we compose the
bimodule functor of Lemma~\ref{lem:cofiber-algebras}~(2) with the strong
monoidal functors \(\TC^-(-;\Zp)\) (see
Lemma~\ref{lem:euler-descent}~(2)), \(Z\mapsto(Z[U_r])^\wedge_{p,v}\) and
the formal constants with \(q\) inverted. Thus we obtain a strong monoidal
functor \(\Phi_r\) into \(D\)-bimodules.
Since the unit is compact and the cofiber of \(f_r\) commutes with the
two completions, for the bimodule \(X\) associated to a value \(Z\) of
\(\TC^-\), we have
\[
 \map\bigl(\mathbf 1,\mathrm{For}(X)\bigr)\simeq Y_r(Z)^\wedge_v[1/q].
\]

Secondly, we prove that the \(v\)-completion does not change the colimit
over \(r\). Let \(Z\) be jointly \((p,v)\)-complete. We first note that
\(Y_r(Z)^\wedge_{U_r}\) is \(v\)-complete. Indeed, modulo \(U_r^d\), the
cofiber defining \(Y_r(Z)\) is obtained by imposing \(f_r\) on the finite
sum of the monomials of degree less than \(d\) in \(Z[U_r]\). The two
scalar cofibers commute, and hence this finite diagram and its inverse
limit over \(d\) are \(v\)-complete. We also note that, for \(r'>r\), the module
\(Y_{r'}(Z)\) is \(U_r\)-complete, where \(U_r\) acts through the radius
map. Indeed, the radius map takes \(U_r\) to \(q^{r'-r}U_{r'}\), and a
sufficiently large power of this operator is divisible by any prescribed
power of \(q^{r'}U_{r'}=p+f_{r'}\). Since a power of the relation acts
trivially on its cofiber, this operator is nilpotent on each
\(Y_{r'}(Z)/p^n\). Taking the inverse limit over \(n\), we obtain the
claim. Therefore the radius map, which already respects the cofiber
diagrams of \(f_r\) and \(f_{r'}\), extends to
\[
 Y_r(Z)^\wedge_v\longrightarrow
 Y_r(Z)^\wedge_{U_r}\longrightarrow Y_{r'}(Z).
\]
Here the first map is the extension of the \(U_r\)-completion unit by
\(v\)-completeness, and the second map is the \(U_r\)-complete extension
of the radius map. By the completion adjunction, the composite with the
\(v\)-completion of the target is the \(v\)-completed radius map, and its
precomposition with the source unit is the ordinary radius map. These
identifications are compatible with further radius maps by the same
adjunctions. Thus the ordinary and the \(v\)-completed radius diagrams
have the same colimit, and this remains true under the constants after
formal \(q\)-inversion and realization.

Thirdly, we treat a dualizable \(C\)-linear motive \(M\). We extend
\(\Phi_r\) to formal ind-objects. The value of \(\TC^-(-;\Zp)\) on
\((Q'_\nu)^\vee\otimes Y\) is a module over \(\TC^-(Q'_\nu;\Zp)\). Hence, by
Lemma~\ref{lem:Q-vanishing}~(2), for every \(Y\) and every \(r>m\), where
\(m\) is the exponent in \eqref{eq:support-relation} for \(Q'_\nu\), a power
of \(q\) is zero on the integral representative of the value of \(\Phi_r\)
on \(j((Q'_\nu)^\vee\otimes Y)\), which is the \(v\)-completion of a module
of Lemma~\ref{lem:Q-vanishing}~(2). Since \(\Phi_r\) inverts \(q\) formally,
it kills \(j((Q'_\nu)^\vee\otimes Y)\). By
Proposition~\ref{prop:evaluate-duality}~(4), for all sufficiently large
\(r\), the functor \(\Phi_r\) evaluates the chosen duality data of \(M\),
compatibly with the radius maps. We write \(X_r\) and \(X'_r\) for the
images of the evaluated projectors on \(\Phi_r(j(V))\) and
\(\Phi_r(j(V'))\). By Proposition~\ref{prop:evaluate-duality}~(2), they
are dual \(D\)-bimodules. Here the strong monoidality of the first functor
\(\TC^-(-;\Zp)\) is that of circle fixed points in
Lemma~\ref{lem:euler-descent}~(2), and hence the coevaluation of \(X_r\)
is obtained from the coevaluation of the motive by taking circle fixed
points.

Finally, we identify the colimit over \(r\). For each term \(N_a\) of the
nuclear presentation of \(b^{\OC}M\), the spectrum
\(\map(\mathbf 1,\mathrm{For}(\Phi_r(j(N_a))))\) is \(Y_r(\TC^-(N_a;\Zp))^\wedge_v[1/q]\). By the
comparison of the ordinary and the \(v\)-completed radius diagrams above,
its colimit over \(r\) is \(T^\dagger(\TC^-(N_a;\Zp))\). Since the unit is
compact, mapping out of it commutes with the formal colimit of the
nuclear presentation. Thus the bounded negative term
\(\TCmref(M;\Zp)^\dagger\) is the colimit over \(r\) of
\(\map(\mathbf 1,\mathrm{For}(\Phi_r(\rho b^{\OC}M)))\). On the other hand,
\(\rho b^{\OC}M\) is a retract of \(L_Cj(V)\simeq\operatorname*{colim}_\nu
j(V\otimes D_\nu)\). For each \(\nu\), the map
\(j(V)\to j(V\otimes D_\nu)\) becomes invertible under \(\Phi_r\) for all
sufficiently large \(r\), as proved above, and hence it
becomes invertible after the
colimit over \(r\). Thus, after the colimit over \(r\), \(\Phi_r(j(V))\to
\Phi_r(L_Cj(V))\) induces an equivalence after applying
\(\map(\mathbf 1,\mathrm{For}(-))\),
under which the retraction onto \(\rho b^{\OC}M\) corresponds to the
evaluated projector. Therefore the colimit over \(r\) of
\(\map(\mathbf 1,\mathrm{For}(X_r))\) is \(\TCmref(M;\Zp)^\dagger\), and we obtain
(2).
\end{proof}

\subsection{Perfectness and finiteness of the bounded periodic term}
\label{subsec:perfection}
Next, we study the homotopy groups of the bounded periodic term. Since
this term is defined as a colimit over \(r\) of the realizations of nuclear
presentations, it is not clear that its homotopy groups are finite. The
main result of this subsection is Theorem~\ref{thm:perfection}: for a
dualizable \(C\)-linear motive, they are finite over \(A^\dagger_q\), and
their base change to \(W(C^\flat)\) is \(\pi_i\TPref(M;\Zp)[1/q]^\wedge_p\). This
finiteness is used in the rest of this section.

\begin{proposition}\label{prop:formal-duals}
For \(r\geq1\) let \(\mathcal D_r\) be
the category of \((p,q)\)-complete \(\TP(\OC;\Zp)[U_r]^\wedge_{p,q}\)-modules and
\(\mathcal I_r=\Ind(\mathcal D_r)[1/q]\). We write
\(\bar j_r\colon\mathcal D_r\to\Ind(\mathcal D_r)\to\mathcal I_r\) for the
constant functor followed by formal \(q\)-inversion. We write \(D_r\) for
the cofiber \(\TP(\OC;\Zp)[U_r]^\wedge_{p,q}/f_r\) with the algebra structure of
Lemma~\ref{lem:cofiber-algebras}. On derived \((p,q)\)-complete \(\TP(\OC;\Zp)\)-modules \(Z\), with their
completed tensor product, polynomial extension followed by the bimodule functor
of Lemma~\ref{lem:cofiber-algebras}~(2)
\(Z\mapsto D_r\otimes(Z[U_r])^\wedge_{p,q}\) is strong monoidal into
\(D_r\)-bimodules in \(\mathcal I_r\). For the bimodule \(X\)
associated to \(Z\), we have
\[
 \map_{\mathcal I_r}\bigl(\mathbf 1,\mathrm{For}(X)\bigr)\simeq T_r(Z),
\]
where \(\mathrm{For}(X)\) denotes the underlying object of \(X\) in
\(\mathcal I_r\). For a dualizable \(C\)-linear motive, there are
compatible dualizable bimodules \(X_r\) for all sufficiently large \(r\)
such that the bounded periodic term is the colimit of
\(\map(\mathbf 1,\mathrm{For}(X_r))\) over \(r\). Their underlying objects are
dualizable in \(\mathcal I_r\) and are retracts of objects
\(\bar j_r(Z)\) for complete \(\TP(\OC;\Zp)[U_r]^\wedge_{p,q}\)-modules \(Z\) on which \(f_r\) acts nilpotently.
\end{proposition}

\begin{proof}
Firstly, we compute \(\map(\mathbf 1,\mathrm{For}(X))\). The completed
polynomial extension is strong monoidal, and so is the bimodule
functor by Lemma~\ref{lem:cofiber-algebras}~(2). Its underlying object is
\(\bar j_r\bigl((Z[U_r])^\wedge_{p,q}/f_r\bigr)\). By compactness of the
constant unit, mapping from the formal unit commutes with the formal
\(q\)-telescope. Thus its value is
\[
 \bigl((Z[U_r])^\wedge_{p,q}/f_r\bigr)[1/q],
\]
which is \(T_r(Z)\) by \eqref{eq:joint-chart}.

Finally, we prove the assertions on dualizable motives. By
Proposition~\ref{prop:can-telescope}, the values of \(\TP\) on the terms are derived
\((p,\xi_1)\)-complete, and so are the values of the functor
\eqref{eq:frobenius-source} by definition. Thus both of them are jointly
\((p,q)\)-complete,
since on \(p\)-complete modules completion at \((p,\xi_1)\) agrees with
completion at \((p,q)\) (Section~\ref{subsec:coefficients}).
We now construct the bimodules \(X_r\) of a dualizable \(C\)-linear motive
\(M\) and prove that they are dualizable. We apply completed polynomial extension, formal
\(q\)-inversion and the bimodule functor above to the linearized
Frobenius from \eqref{eq:frobenius-source} to \(\TP(-;\Zp)\).
As we saw before Theorem~\ref{thm:telescopes}, this gives a monoidal
transformation \(\alpha_r\) with values in \(D_r\)-bimodules in
\(\mathcal I_r\). Its source is strong monoidal, its target is lax
monoidal, and it is an equivalence on the unit. Before adjoining
\(U_r\), its source on a \(Q'_\nu\)-module is a module over
\[
 \left(\TC^-(Q'_\nu;\Zp)
 \otimes_{\TC^-(\OC;\Zp),\,\varphi}\TP(\OC;\Zp)\right)^\wedge_{p,\xi_1}.
\]
Its target is a module over \(\TP(Q'_\nu;\Zp)\). The coefficient
map in \eqref{eq:frobenius-source} sends \(q^m=p\kappa\) on the negative
side to \(q^{pm}=p\varphi(\kappa)\), where \(\varphi(\kappa)\) denotes
the image in the displayed algebra. The canonical map preserves \(q\)
and gives the original exponent on the periodic side. Thus, by
Lemma~\ref{lem:Q-vanishing}~(2), applied with \(pm\) in place of \(m\)
for the source, a power of \(q\) kills the integral representatives
of both the source and the target of \(\alpha_r\) on
\(j((Q'_\nu)^\vee\otimes Y)\) for \(r>pm\). Both therefore vanish
after formal inversion of \(q\). By
Proposition~\ref{prop:evaluate-duality}~(3) and~(4), there is \(r_0\)
such that, for every \(r\geq r_0\), \(\alpha_r\) is an equivalence on
\(M\) and on \(M^\vee\), and the target \(X_r\) of \(\alpha_r(M)\)
is dualizable in the category of bimodules. We also check the duality of its underlying
object. If \(X'\) is the dual giving the right adjoint to
\(-\otimes_{D_r}X_r\) on right \(D_r\)-modules, the adjoint is
\(-\otimes_{D_r}X'\). The right adjoint to forgetting the right
\(D_r\)-action sends \(Y\) to \(Y\otimes D_r^\vee\), with right action
induced by left multiplication on \(D_r\), since \(D_r\) is a cofiber
of a map between copies of the ambient unit. Applying these
adjunctions to \(W\otimes D_r\) gives
\[
 \map(W\otimes\mathrm{For}(X_r),Y)
 \simeq\map\bigl(W,Y\otimes\mathrm{For}(D_r^\vee\otimes_{D_r}X')\bigr).
\]
Here \(Y\) passes through the relative tensor product by the bar
construction. Thus the underlying object has dual
\(\mathrm{For}(D_r^\vee\otimes_{D_r}X')\).
The projector for \(X_r\) acts on the bimodule of an integral
constant, whose underlying module is the cofiber of \(f_r\); in
particular \(f_r^2\) acts by zero. Its evaluation is the split image
under \(T_r\). For each index \(\nu\) the cofibers of the maps
\(j(Y)\to j(Y\otimes D_\nu)\) are killed after the colimit over \(r\),
by the preceding calculation for \(Q'_\nu\). Evaluation from the
formal unit commutes with filtered colimits, so
\eqref{eq:support-presentation} identifies the colimit of these
split images with the periodic term on the nuclear presentation.
\end{proof}

We also need bounds on projective dimensions.

\begin{lemma}\label{lem:projective-dimension}
\leavevmode
\begin{enumerate}
\item The ring \(\OC^\flat\) has global dimension at most two, and
\(\OC^\flat[U_r]\) has global dimension at most three.
\item Every \(\Ainf\)-module killed by a power of \(p\) has projective
dimension at most three.
\item Every \(\Ainf[U_r]^\wedge_{p,q}\)-module killed by a power of \(p\) and
by a power of \(q\) has projective dimension at most four.
\end{enumerate}
\end{lemma}

\begin{proof}
Firstly, we prove (1). If a nonzero ideal of a valuation ring of rank
one is not principal, choose a decreasing sequence of valuations of
its elements tending to their infimum. The principal ideals generated
by these elements form an increasing sequence with the given ideal
as union. The length-one resolution of this union by the direct sums
in the telescope shows that the ideal has projective dimension at
most one. Thus the
cyclic modules have projective dimension at most two, and \(\OC^\flat\) has
global dimension at most two \cite[Tag~065T]{StacksProper}. Hence
\(\OC^\flat[U_r]\) has global dimension at most three
\cite[Theorem~4.3.7]{WeibelHA}.

Next, we prove (2). The graded pieces of the \(p\)-adic filtration of such
a module are modules over \(\Ainf/p=\OC^\flat\). Since \(p\) is a
nonzerodivisor on \(\Ainf\), they have projective dimension at most three
over \(\Ainf\) by (1) and \cite[Theorem~4.3.3]{WeibelHA}, and so does the
module \cite[Tag~065S]{StacksProper}.

Finally, we prove (3). The reduction modulo \(p\) of
\(\Ainf[U_r]^\wedge_{p,q}\) is \(\OC^\flat\langle U_r\rangle\). The quotients
by \(q^b\) agree over \(\OC^\flat[U_r]\) and \(\OC^\flat\langle U_r\rangle\),
and by regularity, we have
\[
 \OC^\flat\langle U_r\rangle\otimes^{\mathbf L}_{\OC^\flat[U_r]}
 \OC^\flat[U_r]/q^b=\OC^\flat\langle U_r\rangle/q^b.
\]
Thus an \(\OC^\flat\langle U_r\rangle\)-module killed by \(q^b\) is its own
derived extension from \(\OC^\flat[U_r]\), and its projective dimension over
\(\OC^\flat\langle U_r\rangle\) is at most three by (1). Since \(p\) is a
nonzerodivisor on \(\Ainf[U_r]^\wedge_{p,q}\), the bound increases by one on
passing to \(\Ainf[U_r]^\wedge_{p,q}\) \cite[Theorem~4.3.3]{WeibelHA}, and a
finite \(p\)-filtration retains the bound four
\cite[Tag~065S]{StacksProper}.
\end{proof}

\begin{theorem}\label{thm:perfection}
Let \(M\) be a dualizable \(C\)-linear motive.
\begin{enumerate}
\item There exists \(r_0=r_0(M)\) such that, for every \(r\geq r_0\),
the underlying right \(D_r\)-modules of the bimodules \(X_r\) of
Proposition~\ref{prop:formal-duals} lie in the thick subcategory
generated by the free right \(D_r\)-module \(D_r\) of rank one. The
spectra \(X_r(M)=\map(\mathbf 1,\mathrm{For}(X_r))\) are perfect over
\(S_r=\map(\mathbf 1,\mathrm{For}(D_r))\), with
\(\pi_*S_r=A_r[\sigma^{\pm1}]\), and the maps
\(X_r(M)\to X_{r'}(M)\) for \(r'\geq r\) are ordinary scalar extensions
along \(S_r\to S_{r'}\).
\item \(\pi_i\TPref(M;\Zp)^\dagger\) is finite over \(A^\dagger_q\), and
\[
 W(C^\flat)\otimes_{A^\dagger_q}\pi_i\TPref(M;\Zp)^\dagger
 \xrightarrow{\ \sim\ }\pi_i\TPref(M;\Zp)[1/q]^\wedge_p
\]
in every degree. This is natural in
\(M\) and \(G_K\)-equivariant when \(M\) comes from \(K\).
\item For \(r\geq r_0\) as in (1), if \(\theta_a(p/q^r)\in \OC\) then
\((X_r(M)[1/p])^\wedge_{\xi_a}\simeq\TPref(M;\Zp)^\wedge_{\xi_a,\mathbf
Q}\) and \(\pi_iX_r(M)\otimes_{A_r}\BdR^+\simeq\pi_i\TPref(M;\Zp)
^\wedge_{\xi_a,\mathbf Q}\).
\end{enumerate}
\end{theorem}

\begin{proof}
Let \(r_0\) be such that the bimodules of
Proposition~\ref{prop:formal-duals} are defined for \(r\geq r_0\).
We take \(r_0\) large enough that \(r_0v_C(\theta(q))>v_C(p)\).
Then the divisibility in (3), for any \(r\geq r_0\), can hold only at
a positive \(a\), since \(v_C(\theta_a(q))=p^{-a}v_C(\theta(q))\). We fix
\(r\geq r_0\), and we first prove that each \(\pi_iX_r(M)\) is finite. Let
\(X\) be an object with dualizable underlying object which is a retract of
\(\bar j_r(Z)\), where \(f_r\) is nilpotent on \(Z\). Since the formal unit
is compact, the dual of \(X\) is compact, and it is a retract of an
object \(\bar j_r(V)\). By Lemma~\ref{lem:quasi-idempotent-representative}~(1),
applied to \(R=\TP(\OC;\Zp)[U_r]^\wedge_{p,q}\) and \(x=q\), we obtain an endomorphism \(t_Z\) of \(Z\)
with \(t_Z^2=q^dt_Z\) which represents \(q^d\) times the projector of \(X\).
We fix \(n>d+1\) and put \(Z_n=Z/q^n\). The action of \(q\) on \(Z_n\) is
nilpotent, and \(p=q^rU_r-f_r\) is a sum of commuting nilpotent operators
on \(Z_n\). If \(p^a\) and \(q^b\) are zero on \(Z_n\), then
\(Z_n\otimes_{\TP(\OC;\Zp)[U_r]^\wedge_{p,q}}\TP(\OC;\Zp)[U_r]^\wedge_{p,q}/p^a/q^b\simeq Z_n^{\oplus4}\) up to shifts, and hence
\(Z_n\) is a retract of \(Z_n\otimes_{\TP(\OC;\Zp)[U_r]^\wedge_{p,q}}\TP(\OC;\Zp)[U_r]^\wedge_{p,q}/p^a/q^b\). This object lies in
the localizing subcategory generated by the compact \(\TP(\OC;\Zp)[U_r]^\wedge_{p,q}\)-module
\(\TP(\OC;\Zp)[U_r]^\wedge_{p,q}/p^a/q^b\), which lies in \(\operatorname{Thick}(\TP(\OC;\Zp)[U_r]^\wedge_{p,q}/p/q)\). Thus
\(Z_n\) lies in the localizing subcategory generated by \(\TP(\OC;\Zp)[U_r]^\wedge_{p,q}/p/q\), and,
by Lemma~\ref{lem:quasi-idempotent-representative}~(3), it is the colimit
of a filtered diagram of objects \(Z_{n,\alpha}\) of \(\operatorname{Thick}(\TP(\OC;\Zp)[U_r]^\wedge_{p,q}/p/q)\).
Moreover, the \(q^n\)-reduction commutes with completion, and
\(p\)-completion is unnecessary on \(Z_n\widehat\otimes V\) since \(p\) acts
nilpotently. Thus, by
Lemma~\ref{lem:quasi-idempotent-representative}~(2), the composite
\(Z\xrightarrow{t_Z}Z\to Z_n\) factors through one of the \(Z_{n,\alpha}\).

We use an almost finiteness property of \(\pi_iZ_{n,\alpha}\): for every
submodule of \(\pi_iZ_{n,\alpha}\) and every Teichm\"uller scalar of positive
valuation, the multiple of the submodule by the scalar lies in a finite
span of elements of the submodule. For the scalar generators, this
follows from the almost Noetherian property of
\((\OC^\flat/\bar q^b)[U_r]\) \cite[Corollary~2.11.3 and Lemmas~2.5.5,
2.7.2]{Zavyalov}. For finite cofibers, the property passes through the
images and quotients of the long exact sequences, where we use the finite
\(p\)-filtrations and split the desired valuation among the finitely many
approximations. Retracts preserve the property. We apply it to the
preimage in \(\pi_iZ_{n,\alpha}\) of the image of \(I_i=\im(\pi_it_Z)\) in
\(\pi_iZ_n\). Lifting the resulting finite list to \(I_i\), we obtain a
finitely generated submodule \(J_i\subset I_i\) with
\[
 qI_i\subset J_i+q^n\pi_iZ .
\]
Since \(Z\) is derived \(q\)-complete, so is \(\pi_iZ\) as a module over
the derived \(q\)-complete ring \(\pi_0\TP(\OC;\Zp)[U_r]^\wedge_{p,q}\). Since \(t_Z^2=q^dt_Z\) and
\(n>d+1\), Lemma~\ref{lem:quasi-idempotent} with \(e=1\) gives
\begin{equation}\label{eq:perfection-image}
 q^{d+1}I_i\subset t_Z(J_i).
\end{equation}
In particular, \(\pi_iX_r(M)=I_i[1/q]\) is finite.

Next, we bound projective dimensions in order to prove that \(X_r(M)\) is
perfect over \(S_r\). The homotopy groups of \(Z/q^n\) are killed by powers
of \(p\) and \(q\). Since \(\pi_*\TP(\OC;\Zp)[U_r]^\wedge_{p,q}=\pi_0\TP(\OC;\Zp)[U_r]^\wedge_{p,q}[\sigma^{\pm1}]\) with
\(\pi_0\TP(\OC;\Zp)[U_r]^\wedge_{p,q}=\Ainf[U_r]^\wedge_{p,q}\), Lemma~\ref{lem:projective-dimension}~(3)
shows that the graded homotopy of \(Z/q^n\) has projective dimension at
most four over \(\pi_*\TP(\OC;\Zp)[U_r]^\wedge_{p,q}\). Therefore, by
Lemma~\ref{lem:ghosts}~(2), every composite of five ghosts of
\(\TP(\OC;\Zp)[U_r]^\wedge_{p,q}\)-modules starting at \(Z/q^n\) is nullhomotopic.

Next, we prove that if \(\map(\mathbf 1,\mathrm{For}(X))\)
vanishes, then the projector of \(X\) vanishes after inverting \(q\). In
this case, we have \(I_i[1/q]=0\) for all \(i\). Since \(t_Z(J_i)\) is
finitely generated, it is killed by a power of \(q\), and hence so is
\(I_i\) by \eqref{eq:perfection-image}. Since \(\pi_*Z\) is
\(2\)-periodic, only two degrees matter, and hence there exists \(N_0\)
such that \(t'=q^{N_0}t_Z\) is a ghost. By Lemma~\ref{lem:ghosts}~(1),
the square of the endomorphism of \(Z/q^n\) induced by \(t'\) is a ghost.
Thus, by the previous paragraph, the fifth power of this square is
nullhomotopic, that is, \(h=(t')^{10}\) vanishes on each \(Z/q^n\). We put \(N_1=10(N_0+d)\). Then we have \(h^2=q^{N_1}h\). For
\(n>N_1\), the composite \(Z\xrightarrow{h}Z\to Z/q^n\) is nullhomotopic,
and hence the cofiber sequence gives \(h=q^nk\) for an endomorphism \(k\)
of \(Z\). Thus we have
\[
 q^{N_1}\bigl(1-q^{n-N_1}k\bigr)h=0.
\]
Since \(Z\) is complete, the parenthesis is invertible, and hence the
projector vanishes after inverting \(q\).

Now we prove (1). Over the principal ideal domain \(A_r\), a homogeneous
finite free surjection onto \(\pi_*X_r(M)\) has a finite free kernel.
Lifting these generators and then the free kernel, we see that \(X_r(M)\)
is perfect over \(S_r\). Mapping out of the free right module
\(D_r\) computes \(\map(\mathbf 1,\mathrm{For}(-))\). The thick subcategory
generated by \(D_r\) realizes fully faithfully as perfect right
\(S_r\)-modules, and by the adjunction on the unit and exactness, maps
from those objects to any right module are computed by realization. We
lift \(X_r(M)\) through this subcategory and map it to the given right
module. The objects with dualizable underlying object which are retracts
of some \(\bar j_r(Z)\) with a power of \(f_r\) acting trivially on \(Z\)
are closed under finite cofibers and retracts; indeed, we clear the denominator of a map between constants and
add the nilpotence exponents in its ordinary cofiber. Thus the lifted map
has cofiber in the class just tested, and the vanishing of
\(\map(\mathbf 1,\mathrm{For}(-))\) on this cofiber proves the first assertion of (1). The ordinary
scalar-extension comparison for each radius map holds on the free right
\(D_r\)-module \(D_r\), and hence on the thick subcategory it generates.
Thus we obtain (1).

Next, we prove (2). By the flatness of the radius maps
(Lemma~\ref{lem:bounded-rings}), we obtain the finiteness and the
comparison after the colimit over \(r\). The exact sequences
\[
 0\longrightarrow\pi_i/p^n\longrightarrow\pi_i(-/p^n)\longrightarrow
 \pi_{i-1}[p^n]\longrightarrow0
\]
describe the homotopy groups modulo \(p^n\). The former tower is surjective, and the latter tower,
whose transition is multiplication by \(p\), is pro-zero by the bounded
torsion of the finite \(A^\dagger_q\)-modules. Thus the Milnor sequence
identifies \(p\)-completion with ordinary degreewise completion. The equivariance follows from the substitution
\(U_r\mapsto a_g^{-r}U_r\). Thus we obtain (2).

Finally, we prove (3). We first fix \(r\geq r_0\) and then choose \(a\) with
\(\theta_a(p/q^r)\in\OC\). For fixed \(r\), this condition holds for all
sufficiently large \(a\), since the valuation of \(\theta_a(q)\) tends to
zero. For such \(a\), by
Proposition~\ref{prop:one-sided}, we have
\[
 A_r[1/p]/\xi_a^n\simeq\Ainf[1/p]/\xi_a^n,
\]
whose \(\xi_a\)-completion is \(\BdR^+\) via \(\varphi^{-a}\).
We show that, at this fixed divisor, the functor
\(Y\mapsto(\TP(Y;\Zp)/\xi_a^n)[1/p]\) kills
\((Q'_\nu)^\vee\otimes Y\) for every \(\nu\). Let \(C_0\) be as in the
proof of Proposition~\ref{prop:generic-descent}. Since \(\xi\) already
generates the kernel of \(\theta\) over \(\mathcal O_{C_0}\), the
structure map to the relative prismatic ring of
\(\mathcal O_{C_0}/p^{2^\nu}\) modulo \(\xi\) gives
\(\xi y=p^{2^\nu}\) for some \(y\) in that ring before reduction
\cite[proof of Corollary~2.12]{BCMK1}.
Applying \(\varphi^a\) and passing to the Nygaard completion
\cite[Theorem~2.10]{BCMK1} gives
\[
 \xi_a\varphi^a(y)=p^{2^\nu}\quad\text{in}\quad
 \pi_0\TP(\mathcal O_{C_0}/p^{2^\nu};\Zp).
\]
By functoriality, \(\xi_a\) thus acts invertibly on
\(\TP(Q'_\nu;\Zp)[1/p]\) and on all its modules, as desired.

Apply this exact functor to the formal presentation and then take the
ordinary realization. The vanishing just proved inverts every map
\(j(Y)\to j(Y\otimes D_\nu)\) and inverts \(j(Y)\to L_Cj(Y)\) by
\eqref{eq:support-presentation}. Reduction by \(\xi_a^n\) of the
complete realization is computed by this ordinary realization: the
completion unit is an equivalence on the scalar cofiber by \(\xi_a^n\),
and scalar cofibers and rationalization commute with ordinary colimits.
On a constant \(j(Y)\), Proposition~\ref{prop:one-sided}~(2) identifies
the reduction of \(T_r(\TP(Y;\Zp))[1/p]\) with
\((\TP(Y;\Zp)/\xi_a^n)[1/p]\) by the constants map. This is natural in
\(Y\), so it identifies the finite representative of the projector
and the inverses of its denominator maps. Since the divisor functor
inverts \(j(Y)\to L_Cj(Y)\), its split image on the constants is its
value on the entire presented motive. We obtain
\[
 X_r(M)[1/p]/\xi_a^n
 \simeq \TPref(M;\Zp)^\wedge_{\xi_a,\mathbf Q}/\xi_a^n .
\]
The equivalences commute with reduction in \(n\) and with the maps for
changes of admissible radius, because the constants maps do and the
projector is represented by the same finite data. Taking the limit
in \(n\) gives the comparison of complete spectra. Since
\(\pi_iX_r(M)[1/p]\) is finite over the principal ideal domain
\(A_r[1/p]\), its \(\xi_a\)-primary torsion is bounded. Thus the same argument with these exact sequences and the Milnor
sequence gives the degreewise ordinary extension to \(\BdR^+\),
and we obtain (3).
\end{proof}

\subsection{The extended Robba ring}
\label{subsec:robba}
For the descent to \((\varphi,\Gamma_K)\)-modules in
Section~\ref{subsec:phi-gamma}, we need the periodic term over the
extended Robba ring. We show that the bounded periodic term extends to
this ring and that the result is finite free.

\begin{theorem}\label{thm:robba}
For every dualizable \(C\)-linear motive \(M\) and every \(i\), the
natural map \(\TPref(M;\Zp)^\dagger\to\TPref(M;\Zp)_{\Rob}\) induces
natural isomorphisms
\[
 \Rob\otimes_{B^\dagger_q}\pi_i\TPref(M;\Zp)^\dagger[1/p]
 \xrightarrow{\ \sim\ }\pi_i\TPref(M;\Zp)_{\Rob},
\]
and the right side is finite free over \(\Rob\). The maps are
\(G_K\)-equivariant when \(M\) comes from \(K\).
\end{theorem}

\begin{proof}
We fix \(r\geq r_0\) as in Theorem~\ref{thm:perfection}, and let
\(s\geq r\). We first construct a functor \(\Theta_{rs}\) from right
\(D_r\)-modules in \(\mathcal I_r\) to modules over an algebra attached to the
annulus.
On unlocalized jointly complete \(\TP(\OC;\Zp)[U_r]^\wedge_{p,q}\)-modules, we first form the
completed polynomial extension to
\[
 \TP(\OC;\Zp)[U_r,V_s]^\wedge_{p,q}.
\]
For a module \(W\), this is \((W[V_s])^\wedge_{p,q}\). We extend this exact
strong monoidal functor to formal ind-objects, and then we invert \(p\)
and \(q\) formally in the target. This composite inverts \(q\) on the
images of the original maps, and hence it factors through
\(\mathcal I_r\). In the rational target, let \(G_s\) be the central
commutative quotient by \(g_s\). To construct it, we extend the
augmentation of the rational polynomial algebra on one degree-zero
generator along the map sending that generator to \(g_s\). By the
two-term resolution of the augmentation, the underlying object is
identified with the cofiber of multiplication by \(g_s\). Let \(\overline D_r\) be the
image of \(D_r\) under this functor, and we put
\(D'_{rs}=\overline D_r\otimes G_s\). Applying this functor and then
extending scalars along \(\overline D_r\to D'_{rs}\), we obtain an exact
functor \(\Theta_{rs}\) on right modules.
Since formal inversion commutes with the finite cofiber, on a constant
\(j(Z)\) before inverting \(q\) this functor computes the cofiber of
\(g_s\) after completed polynomial extension, followed by formal inversion
of \(p\) and \(q\).

Next, we compute \(\Theta_{rs}\) on the bimodules associated to
constants. Let \(Z\) be as in
Proposition~\ref{prop:formal-duals}. By associativity of completed scalar
extension and exactness on the \(f_r\)-cofiber, the integral
representative of its bimodule before the
inversions is
\[
 (Z[U_r,V_s])^\wedge_{p,q}/(f_r,g_s).
\]
Let us prove that the \(p\)-completed double cofiber of ordinary
polynomials is already \(q\)-complete. On each \(p^n\)-cofiber, the
actions of \(g_s\) and \(p\) are nilpotent, and hence \(q^s=g_s+pV_s\) is
nilpotent there. Since taking the \(p\)-complete limit preserves
\(q\)-completeness, we obtain the claim. Thus completing at \((p,q)\)
before taking the two cofibers gives the same integral module as
\(p\)-completing the double cofiber. After inverting \(p\), the element
\(q^rU_r=p+f_r\) is invertible since \(f_r\) is nilpotent, and hence \(q\) is
also invertible. Thus, for \(X'=\Theta_{rs}(X)\), where \(X\) is the bimodule of \(Z\),
the
spectrum \(\map(\mathbf 1,\mathrm{For}(X'))\) is
\((Z[U_r,V_s]/(f_r,g_s))^\wedge_p[1/p]\) of
Definition~\ref{def:other-branches}, under the map from \(T_r(Z)\)
induced by adjoining \(V_s\). In
particular, both completions in the calculation take place on the
integral representatives.

We now treat the \(C\)-linear motive. By Lemma~\ref{lem:Q-vanishing}~(2),
for \(r>m\) the power \(q^{2m}\) is zero on the integral representatives of
the values on \(j((Q'_\nu)^\vee\otimes Y)\), for every \(s\geq r\). Thus,
after formal inversion, these values vanish uniformly for \(s\geq r\). By
Proposition~\ref{prop:evaluate-duality}~(4), applied to the functors with
values in towers indexed by \(s\geq r\), we can evaluate the chosen
projector in these towers for all sufficiently large \(r\). Taking \(\lim_{s\geq r}\) preserves its
splitting, and then \(\operatorname*{colim}_r\) of these images
evaluates the original projector under the functor
\(\operatorname*{colim}_r\lim_{s\geq r}\) applied to each term. Indeed, the
formal extension of this functor annihilates the objects
\(j((Q'_\nu)^\vee)\) by the same uniform
vanishing, and hence its descent is the annular term of
Definition~\ref{def:other-branches}. Write
\[
 X_{rs}(M)=\map\bigl(\mathbf 1,\mathrm{For}(\Theta_{rs}(X_r))\bigr),
\]
where \(X_r\) denotes the right \(D_r\)-module of
Theorem~\ref{thm:perfection}. The formal extension \(\Theta_{rs}(X_r)\)
is the image of the same projector after annular coefficient extension,
and the displayed spectrum is its ordinary realization. For \(s'\leq s\),
the substitution \(V_s\mapsto q^{s-s'}V_{s'}\) sends \(g_s\) to
\(q^{s-s'}g_{s'}\). This factor is a unit after formal inversion, so
these identifications commute with the restriction maps.

Next, we prove the base change formula \eqref{eq:annulus} below. We put
\(S'_{rs}=\map(\mathbf 1,\mathrm{For}(D'_{rs}))\). Let
us prove that its homotopy is \(R_{rs}[\sigma^{\pm1}]\) with the same
periodic generator. In \(\Ainf[U_r,V_s]\), the element \(f_r\) is
regular, and its reduction modulo \(q\) is \(-p\), which is regular
modulo \(q\). Hence the quotient by \(f_r\) is \(q\)-torsion free and
embeds in \(\Ainf[1/q][V_s]\). The image of \(g_s\) in this domain is
nonzero, so \(g_s\) is regular after \(f_r\).

Put \(h=U_rV_s-q^{s-r}\). If a multiple of its reduction modulo \(p\)
is divisible by \(\bar q^rU_r\), setting \(U_r=0\) shows that the
multiplier is divisible by \(U_r\). After cancelling \(U_r\) and reducing
modulo \(\bar q^r\), the leading monomial of \(h\) has coefficient one,
so the multiplier after cancellation is divisible by \(\bar q^r\).
Thus \(\bar q^rU_r\) and \(U_rV_s-\bar q^{s-r}\) are a regular sequence
modulo \(p\). The quotient by \(f_r,h\) is \(p\)-torsion free, and
evaluation at \(U_r=p/q^r\), \(V_s=q^s/p\) identifies it with
\(\Ainf[p/q^r,q^s/p]\) after embedding into its \(p\)-inversion.
The identity \(ph=q^{s-r}f_r-U_rg_s\) shows that the kernel of the
map from the quotient by \(f_r,g_s\) is killed by \(p\). Since its target
is \(p\)-torsion free, the kernel has zero intersection with the
positive \(p\)-power multiples of the source. It remains the kernel
after ordinary \(p\)-completion, by taking the limit of the surjective
towers modulo \(p^n\). The two regular scalar cofibers have even
homotopy before completion. In their reductions modulo \(p^n\), the
odd groups are killed by \(p\) and have transition maps given by
multiplication by \(p\). The even groups form a surjective tower.
Thus the Milnor sequence and \(p\)-inversion give the stated coefficient
homotopy groups.

For a right module \(X\) and \(X'=\Theta_{rs}(X)\), the algebra map
induces the comparison
\[
 \map(\mathbf 1,\mathrm{For}(X))\otimes_{S_r}S'_{rs}
 \longrightarrow \map(\mathbf 1,\mathrm{For}(X')).
\]
On the free right module of rank one, it is the identity of \(S'_{rs}\).
Since both
functors are exact and preserve retracts, Theorem~\ref{thm:perfection}
gives, for the fixed-radius right module of \(M\),
\begin{equation}\label{eq:annulus}
 X_r(M)\otimes_{S_r}S'_{rs}\xrightarrow{\ \sim\ }X_{rs}(M).
\end{equation}

We then compute the homotopy groups of \(X_{rs}(M)\). By
\cite[Definition~4.2 and Lemma~4.9]{KedlayaNoetherian}, the ring \(R_{rs}\)
is the closed-interval Gauss completion of \(\Ainf[1/p,1/q]\) for the
interval \([1/s,1/r]\). The unit ball in the dense ring
\(\Ainf[1/p,1/q]\) for the maximum of the endpoint Gauss norms is
\(\Ainf[p/q^r,q^s/p]\), and its \(p^n\)-multiples are the norm balls of
radius \(p^{-n}\). Therefore the closed unit ball in \(R_{rs}\) is the
\(p\)-adic completion of \(\Ainf[p/q^r,q^s/p]\). To check flatness,
normalize the valuation of \(\bar q\) to be one. For a Witt digit
\(p^j[x_j]\) with \(j\geq0\), we have
\[
 -j-\frac{v(x_j)}s
 =\frac rs\left(-j-\frac{v(x_j)}r\right)-\left(1-\frac rs\right)j .
\]
Thus a Witt expansion of an element of \(A_r\), which has nonnegative
indices, converges at both endpoints. The formula for the Gauss norms
shows that both endpoint norms are positive for any nonzero such
element. On \(R_{rs}\), the endpoint norms extend as multiplicative
seminorms and their maximum is a norm
\cite[Lemma~2.3 and Definitions~2.4 and~4.2]{KedlayaNoetherian}. Hence if
a nonzero element of \(A_r\) annihilates \(x\in R_{rs}\), both
seminorms of \(x\) vanish and \(x=0\). Thus \(R_{rs}\) is flat over the
principal ideal domain \(A_r\). Combining \eqref{eq:annulus} with the
flatness, we obtain natural isomorphisms
\[
 \pi_iX_{rs}(M)\simeq R_{rs}\otimes_{A_r}\pi_iX_r(M).
\]
Indeed, the comparison on graded homotopy is the identity on the shifts
\(\Sigma^kS_r\), and flatness and exactness extend it to finite cofibers
and retracts.

We turn to the vanishing of \(\lim^1\). We fix \(r\). Since each
\(R_{rs}\) contains the common dense Witt coefficient ring, the countable
tower \((R_{rs})_s\) of Banach spaces has continuous restriction maps with
dense images. Write \(\rho_s\) for the restriction from \(s+1\) to \(s\).
Given \(b_s\in R_{rs}\), a solution to
\(x_s-\rho_s(x_{s+1})=b_s\) on a finite initial segment can be extended
by one equation with arbitrarily small changes to the existing
coordinates. Indeed, choose the new variable by density so that the
new last coordinate is close to its previous value, and determine the
earlier coordinates by the equations in reverse order. Continuity of
the finitely many composite restriction maps bounds the changes in
these earlier coordinates. At the \(m\)-th extension we bound every
change by \(2^{-m}\). Completeness gives a solution in the product,
so the difference map on the product is surjective and
\(\lim^1_s R_{rs}=0\). The same proof applies to finite free powers.

Finally, we prove the claim. For every \(i\), the module
\(N_i=\pi_iX_r(M)\) is finite over \(A_r\) by
Theorem~\ref{thm:perfection}, and we choose a finite free resolution of
\(N_i\) of length at most one over \(A_r\). By flatness, it stays exact
after each extension to \(R_{rs}\). By the derived limit sequence of these
presentations, we obtain
\[
 \lim_s\pi_iX_{rs}(M)\simeq(\lim_sR_{rs})\otimes_{A_r}N_i,
 \qquad \lim\nolimits_s^1\pi_iX_{rs}(M)=0.
\]
The calculation in degree \(i+1\) removes the Milnor term in degree \(i\)
for \(\lim_s\) of the spectra. Taking the colimit over \(r\), we
obtain the isomorphism. Since \(B^\dagger_q\) is a field, the module
\(\pi_i\TPref(M;\Zp)^\dagger[1/p]\) is free, and hence so is its scalar
extension to \(\Rob\). The substitutions \(U_r\mapsto a_g^{-r}U_r\) and
\(V_s\mapsto a_g^sV_s\) give the Galois action.
\end{proof}

\subsection{The divisors \texorpdfstring{\(\ker\theta_a\)}{ker theta a} and the Hodge filtration}
\label{subsec:rees}
We first identify the completed periodic term at \(\xi_1\) with the
lattice \(\sum_jt^{-j}(\mathrm{Fil}^j\HP_i\otimes_K\BdR^+)\) for a smooth
proper \(K\)-linear category. We then compare the completions at
successive divisors \(\xi_a\) for \(a\geq1\). Together with
Theorem~\ref{thm:perfection}, this gives the rank of
\(\pi_i\TPref(M;\Zp)[1/q]^\wedge_p\) over \(W(C^\flat)\)
(Corollary~\ref{cor:exact-rank}).

For a coefficient ring \(\Bbbk\) write \(\Mot_{\Bbbk}\) for the relative finitary
localizing motives of Section~\ref{subsec:motives}. The uncompleted
absolute cyclic bar gives a finitary localizing invariant on
\(\Bbbk\)-linear categories with values in circle-equivariant
\(\THH(\Bbbk)\)-modules. Indeed, the forgetful functor detects equivalences
and computes colimits on the underlying spectra, where localization and
filtered colimits are as in \cite[Proposition~10.2]{BGT}. Extension
along the circle-equivariant cyclic augmentation \(\THH(\Bbbk)\to H\Bbbk\)
gives the relative Hochschild bar. On a spectral category model, this
replaces the smash products of the morphism spectra in each cyclic word
by tensors over \(H\Bbbk\). The replacement commutes with faces,
degeneracies and rotation, and the two-sided coefficient tensor commutes
with realization. By the universal property of \(\Mot_{\Bbbk}\), this
finitary localizing invariant factors through a colimit-preserving
\(S^1\)-equivariant realization
\[
 \HH(-/\Bbbk)\colon\Mot_{\Bbbk}\longrightarrow
 \Fun(BS^1,\Mod_{H\Bbbk}(\Sp)).
\]
It is strong symmetric monoidal: for \(\Bbbk\)-linear categories
\(\mathcal T\) and \(\mathcal T'\), the natural map
\[
 \HH(\mathcal T/\Bbbk)\otimes_{H\Bbbk}\HH(\mathcal T'/\Bbbk)
 \longrightarrow\HH(\mathcal T\otimes_{\Bbbk}\mathcal T'/\Bbbk)
\]
is an \(S^1\)-equivariant equivalence
\cite[Constructions~2.5 and~2.6]{Mathew}. Scalar extension is
induced by applying
\(H\Bbbk'\otimes_{H\Bbbk}(-)\) to the relative cyclic words. These natural
comparisons extend from categories to motives by the same universal
property, and the corresponding absolute base change uses
\(\THH(\Bbbk)\to\THH(\Bbbk')\) as coefficient. For a motive \(N\), form the
circle realization first and set \(\HC^-(N/\Bbbk)=\HH(N/\Bbbk)^{hS^1}\) and
\(\HP(N/\Bbbk)=\HH(N/\Bbbk)^{tS^1}\). These circle operations are exact on
finite cofiber sequences.

\begin{proposition}\label{prop:first-divisor}
The functor
\[
 M\longmapsto\TCmref(M;\Zp)[1/u]^\wedge_{\xi,\mathbf Q}
\]
is strong symmetric monoidal over its coefficient, and the cyclotomic
Frobenius induces a natural equivalence
\[
 \TCmref(M;\Zp)[1/u]^\wedge_{\xi,\mathbf Q}\xrightarrow{\ \sim\ }
 \TPref(M;\Zp)^\wedge_{\xi_1,\mathbf Q}
\]
for every dualizable \(C\)-linear motive \(M\). Let \(N\) be a
\(K\)-linear motive such that \(N_C\) is dualizable. Let \(\tau\) be the
Euler class of
\((HK)^{hS^1}=\HC^-(K/K)\), and put \(w=t\tau^{-1}\) in the periodic
coefficient. Then
\begin{equation}\label{eq:first-divisor}
\begin{aligned}
 &\TCmref(N_C;\Zp)[1/u]^\wedge_{\xi,\mathbf Q}\\
 &\qquad\simeq
 \HC^-(N/K)\otimes_{(HK)^{hS^1}}(\THH(\OC;\Zp)[1/p])^{hS^1}[1/w].
\end{aligned}
\end{equation}
If \(N=\mathcal U_K(\mathcal T)\) for a smooth proper \(K\)-linear
category, then \(\pi_i\) of the right side is the lattice
\(\sum_jt^{-j}(\mathrm{Fil}^j\HP_i(\mathcal T/K)\otimes_K\BdR^+)\). The coefficient
Bott element maps to \(t\tau^{-1}\). The comparisons are natural in
\(N\) and \(G_K\)-equivariant.
\end{proposition}

\begin{proof}
Firstly, we prove that the functor is strong symmetric monoidal. Since
\(v=\xi/u\), the cofiber of multiplication by \(v\) gives
\[
 \THH(\OC;\Zp)[1/p,1/\bar u]\simeq\TC^-(\OC;\Zp)[1/p,1/u]/\xi .
\]
The evaluation pairing gives
\[
 \begin{aligned}
 &\THH(\OC;\Zp)[1/p,1/\bar u]\otimes_{\TC^-(\OC;\Zp)[1/p,1/u]}
 \TC^-(Z;\Zp)[1/p,1/u]\\
 &\qquad\simeq Z^\wedge_p[1/p,1/\bar u]
 \end{aligned}
\]
for every term of the nuclear presentation. On \(Q'_\nu\), that is, for \(\OC/p^n\) with \(n=2^\nu\), the underlying
\(p\)-completed \(\THH\) is a module over \(H(\OC/p^n)\), and hence this
residue vanishes after inverting \(p\). The completed source is derived
\(\xi\)-complete, and its reduction modulo \(\xi\) is this residue. Thus it
kills \(Q'_\nu\) by Lemma~\ref{lem:complete-detection}. The
vanishing of the periodic target on \(Q'_\nu\) at \(\xi_1\) follows independently from
Lemma~\ref{lem:tate-comparison}~(3) for \(a=1\) and the unital canonical
map. Thus \eqref{eq:support-presentation} gives the descent on both
sides.

Next, we prove that the reduction at \(\THH(\OC;\Zp)[1/p,1/\bar u]\)
commutes with the completed realization and is computed by the ordinary
colimit over the terms of the nuclear presentation. For this calculation,
we use the strong colimit-preserving functor
\[
 \Phi(N)=\THH(\OC;\Zp)\otimes_{\THH(\OC)}\THH(N),
\]
with uncompleted absolute \(\THH\) in the tensor product. Since
\(\Phi(N)/p\simeq\THH(N)/p\), the \(p\)-completion of \(\Phi(N)\) is
\(\THH(N;\Zp)\). Let \(\{N_a\}\) be the nuclear presentation. For each
\(a\), choose a later \(b\) for which the transition
\(f\colon N_a\to N_b\) is trace-class, as in the discussion following
Definition~\ref{def:trace-class}. Let
\(\gamma\colon\mathbf 1\to N_a^\vee\otimes N_b\) classify \(f\).
Since \(\Phi\) is strong monoidal, \(\Phi(f)\) is obtained from \(\Phi(\gamma)\)
and the evaluation
\(\Phi(N_a)\otimes \Phi(N_a^\vee)\to\THH(\OC;\Zp)\). Since \(\THH(\OC;\Zp)\) is
\(p\)-complete and tensor products preserve equivalences modulo \(p\), the
evaluation extends over \(\Phi(N_a)^\wedge_p\otimes \Phi(N_a^\vee)\). Thus \(\Phi(f)\)
factors as
\[
 \Phi(N_a)\longrightarrow \Phi(N_a)^\wedge_p\xrightarrow{\ g_{a,b}\ }\Phi(N_b),
\]
and the composite of \(g_{a,b}\) with \(\Phi(N_b)\to \Phi(N_b)^\wedge_p\) is
\(\Phi(f)^\wedge_p\) by the uniqueness of the extension. A homotopy class
represented at the completed term \(a\) maps at \(b\) to the
completion of its image under \(g_{a,b}\). Conversely, if an ordinary
class maps to zero in the colimit of the completed terms, it vanishes
after completion at some later term \(b\). Choosing a trace-class
transition from \(b\) to \(c\) makes that class zero at the ordinary
term \(c\), by the same factorization. Hence the map
\[
 \operatorname*{colim}_a\Phi(N_a)\longrightarrow
 \operatorname*{colim}_a\Phi(N_a)^\wedge_p
\]
is an equivalence. It is induced by the monoidal completion unit, so
the induced maps of the completed functor on tensor products become
equivalences after reduction modulo \(\xi\). Both sides of each map
are derived \(\xi\)-complete. Thus Lemma~\ref{lem:complete-detection}
shows that the completed functor is strong monoidal.

Next, we prove that the cyclotomic Frobenius induces the equivalence of
the statement. By \eqref{eq:BMS-coefficients}, the Frobenius
\(\TC^-(\OC;\Zp)\to\TP(\OC;\Zp)\) sends \(\xi\) to \(\xi_1\) and \(u\) to
\(\sigma\). Since \(\pi_*\TC^-(\OC;\Zp)[1/u]=\Ainf[u^{\pm1}]\) and the Witt
vector Frobenius of \(\Ainf\) is bijective, it induces an equivalence
\[
 \TC^-(\OC;\Zp)[1/u]^\wedge_{\xi,\mathbf Q}\xrightarrow{\ \sim\ }
 \TP(\OC;\Zp)^\wedge_{\xi_1,\mathbf Q}.
\]
To obtain the map on complete realizations, for an uncompleted
circle spectrum \(X\) of a term we compose its cyclotomic map with
\[
 X\longrightarrow X^{tC_p}\longrightarrow
 \bigl((X^\wedge_p)^{tC_p}\bigr)^\wedge_p ,
\]
with the source circle identified with the residual circle. The target
is \(p\)-complete, so the composite extends across \(X\to X^\wedge_p\)
in circle spectra. The extension preserves the monoidal diagrams:
the maps from the completed tensor products into the complete target
are determined by the maps from their uncompleted tensors. Taking
circle fixed points and extending and completing along the displayed
coefficient equivalence gives the Frobenius on the realizations.
It is a monoidal transformation from the strong monoidal functor
\(M\mapsto\TCmref(M;\Zp)[1/u]^\wedge_{\xi,\mathbf Q}\) to the lax monoidal
functor \(M\mapsto\TPref(M;\Zp)^\wedge_{\xi_1,\mathbf Q}\), and its
component at the unit is the displayed equivalence. By
Lemma~\ref{lem:monoidal-dualizable}, it is an equivalence for every
dualizable \(C\)-linear motive \(M\).

Next, we prove \eqref{eq:first-divisor}. We have
\[
 (\THH(\OC;\Zp)[1/p])^{hS^1}\simeq(\TC^-(\OC;\Zp)[1/p])^\wedge_v,
\]
its even homotopy groups are free of rank one over \(\BdR^+\), and
\[
 (\THH(\OC;\Zp)[1/p])^{hS^1}[1/u]\simeq\bigl(\TC^-(\OC;\Zp)[1/p,1/u]\bigr)^\wedge_\xi.
\]
Since the circle parameter \(\tau\) is a unit times \(v\) and \(t\) is a
uniformizer of \(\BdR^+\), the element \(w=t\tau^{-1}\) is a unit times
\(u\). In the uncompleted absolute theory, we have
\(\THH(\OC)[1/p]\simeq\THH(C)\). By the absolute cyclic augmentation and
\cite[Theorem~4.4]{KrauseNikolaus}, the map
\(\THH(K_0)\to\THH(\OC;\Zp)[1/p]\) factors through
\(\THH(W(k);\Zp)[1/p]\simeq HK_0\) with trivial circle action. By the
relative cyclic bar construction and the finite separability of \(K/K_0\),
we have
\[
 \THH(K)\otimes_{\THH(K_0)}HK_0\simeq\HH(K/K_0)\simeq HK,
\]
where the second equivalence follows from the separability idempotent and
the augmentation. Let us identify the circle realization of the terms of the nuclear
presentation \(\rho b^{\OC}(N_C)\). By the trace-class argument above, we
first remove the completion on each term. Then the ordinary realization is
\[
 \THH(\OC;\Zp)[1/p]\otimes_{\THH(\OC)}\THH(b^{\OC}(N_C)).
\]
Since \(\THH(\OC)[1/p]\to\THH(C)\) is an equivalence and
\(bb^{\OC}(N_C)\simeq N_C\), scalar extension to \(C\) identifies it with
\(\THH(\OC;\Zp)[1/p]\otimes_{\THH(C)}\THH(N_C)\). By the absolute base
change from \(K\) and the coefficient factorization through \(HK\), this
circle object is identified with
\(\HH(N/K)\otimes_{HK}\THH(\OC;\Zp)[1/p]\). Here all tensor products are
the ordinary derived coefficient tensor products. The induced map
\(K\to\BdR^+\) is equivariant and reduces to the given map \(K\to C\).
Since \(K\) is a \(p\)-adic field in the sense of
\cite[Definition~1.3.1]{BrinonConrad}, we have \(\BdR^{G_K}=K\)
\cite[Theorem~4.4.13]{BrinonConrad}, and hence this map is the usual
period embedding.

The strong symmetric monoidal functor \(\HH(-/C)\) sends the dualizable
motive \(N_C\) to a circle module whose underlying \(HC\)-module is
dualizable, that is, perfect. Since this is the scalar
extension of \(\HH(N/K)\), the faithfulness of field extensions implies
that \(\HH(N/K)\) is itself perfect over \(HK\). Its finite Postnikov
filtration has graded pieces with trivial circle action. Indeed, the
automorphism space of a finite-dimensional \(HK\)-module in one degree is
discrete, and \(BS^1\) is simply connected. The natural map from the
scalar extension of circle fixed points to the circle fixed points of
the scalar extension, for the ordinary realized input, is an equivalence
on the trivial circle module \(HK\). By exactness, it remains so on the
thick subcategory generated by \(HK\), which contains \(\HH(N/K)\) by its
Postnikov filtration. After inverting \(w\), the result is the right-hand
side of \eqref{eq:first-divisor}, which is a perfect module over the
complete coefficient \((\THH(\OC;\Zp)[1/p])^{hS^1}[1/w]\). The natural maps from the circle sections of
the terms to this input extend through \(u\)-inversion and \(\xi\)-completion. By
naturality of evaluation, their reduction at
\(\THH(\OC;\Zp)[1/p,1/\bar u]\) is the identity on the ordinary
nonequivariant realization with \(\bar u\) inverted. Both sides are
derived \(\xi\)-complete, and the reduction modulo \(\xi\) is the extension
to \(\THH(\OC;\Zp)[1/p,1/\bar u]\). Thus
Lemma~\ref{lem:complete-detection} proves \eqref{eq:first-divisor} for
this map.

Finally, we prove the assertions on the lattice and the Bott element.
Let \(\mathcal T\) be a smooth proper category. The map of graded
coefficients sends \(\tau\) to \(tw^{-1}\) in
\(\BdR^+[w^{\pm1}]\). This is a flat extension of \(K[\tau]\): a
nonzero polynomial in \(\tau\) maps to a nonzero Laurent polynomial
in \(w\), and \(K[\tau]\) is a principal ideal domain. Thus the
spectral tensor product gives ordinary graded base change.
Multiplication by \(\tau\) is injective on \(\pi_*\HC^-\) by
Theorem~\ref{thm:kaledin}; after base change, multiplication by
\(t=w\tau\) is therefore injective. In degree \(i\), a class
\(x\in\HC^-_{i+2j}\) multiplied by \(w^{-j}\) is \(t^{-j}\tau^jx\).
By Definition~\ref{def:hodge-filtration}, these classes span precisely
the indicated lattice in the \(t\)-inverted module. In the negative
coefficient, we put
\(\beta=\varphi^{-1}(\mu)u\), which is \(\mu/v\) in the associated
\(\BdR\)-module. The group
\(\pi_{-2}(\THH(\OC;\Zp)[1/p])^{hS^1}\) is free of rank one over \(\BdR^+\)
with generator \(v\), and we write \(\tau=cv\) with \(c\in\BdR^+\). Under the
edge map of the homotopy fixed point spectral sequence, that is, modulo
\(t\), the images of \(\tau\) and \(v\) agree up to sign by
\cite[Proposition~6.3 and Lemma~6.5]{AnschutzLeBras}. We choose the sign
of \(\tau\) so that \(c=\tau/v\equiv1\bmod t\). Since \(\beta=\mu/v\) and
\(\mu/t\equiv1\bmod t\), we obtain
\[
 t^{-1}\tau\beta=\frac{\mu}{t}\cdot\frac{\tau}{v}\equiv1\bmod t .
\]
Since \(t\) and \(\beta\) transform by the
cyclotomic character, we have \(t^{-1}\tau\beta\in(\BdR)^{G_K}=K\). Thus
its residue gives \(t^{-1}\tau\beta=1\), and we obtain the claim.
\end{proof}

In the following lemma and proposition, for \(a\geq1\) we put
\(G=C_{p^a}\subset S^1\). For a spectrum \(X\) with \(G\)-action, we write
\(X^{\tau G}=\Phi^G(\beta X)\) for the proper Tate construction
\cite[Definition~2.24]{Yuan}, where \(\beta X\) is the Borel
\(G\)-spectrum of \(X\) and \(\Phi^G\) is the geometric fixed point
functor. It is lax symmetric monoidal \cite[Remark~2.25]{Yuan}, and for
\(G=C_p\) it is the ordinary Tate construction. The following lemma
constructs a comparison with \(\TC^-(N;\Zp)[1/p]/\xi_a\).

\begin{lemma}\label{lem:tate-comparison}
Let \(a\geq1\).
\begin{enumerate}
\item The composite
\[
 \begin{aligned}
 \TC^-(\OC;\Zp)=\THH(\OC;\Zp)^{hS^1}&\longrightarrow\THH(\OC;\Zp)^{hG}\\
 &\longrightarrow\THH(\OC;\Zp)^{\tau G}
 \end{aligned}
\]
induces, after inverting \(p\), an equivalence of
\(\TC^-(\OC;\Zp)\)-modules
\[
 \TC^-(\OC;\Zp)[1/p]/\xi_a\xrightarrow{\ \sim\ }
 \THH(\OC;\Zp)^{\tau G}[1/p].
\]
Moreover, the map \(\THH(\OC)^{\tau G}[1/p]\to\THH(\OC;\Zp)^{\tau G}[1/p]\)
induced by \(p\)-completion is an equivalence.
\item There is a natural transformation
\[
 c_a\colon\THH(\OC)^{\tau G}[1/p]\otimes_{\THH(\OC)}\THH(N)
 \longrightarrow\TC^-(N;\Zp)[1/p]/\xi_a
\]
of functors of \(N\in\Mot_{\OC}\) with the following properties. The
source is a strong monoidal colimit-preserving functor, the target is lax
monoidal, and \(c_a\) is a monoidal transformation. Its component at
the unit is the inverse of the first equivalence in (1) after the
proper Tate coefficients have been identified by the second.
Moreover, \(c_a\) is \(\TC^-(\OC;\Zp)\)-linear, where
\(\TC^-(\OC;\Zp)\) acts on the source through the composite in (1).
\item The source and the target of \(c_a\) vanish on \(Q'_\nu\) and on
every module over \(Q'_\nu\) for \(\nu\geq0\). Consequently, by
Lemma~\ref{lem:support-killing}~(1), \(c_a\) induces a natural
transformation between the corresponding functors of \(C\)-linear motives,
computed on their nuclear presentations.
\end{enumerate}
\end{lemma}

\begin{proof}
Firstly, we prove (1). Let \(\lambda\) be the line of weight \(p^{a-1}\).
The subgroup \(C_{p^{a-1}}\) acts trivially on \(\lambda\), and \(G\) fixes no
nonzero vector of \(\lambda\). Since every proper subgroup of \(G\) is
contained in \(C_{p^{a-1}}\), the colimit of \(S^{m\lambda}\) along the maps
induced by \(S^0\to S^\lambda\) is the \(G\)-space \(\widetilde E\mathcal P\)
for the family \(\mathcal P\) of proper subgroups of \(G\). Thus, by
\cite[Definition~2.24]{Yuan}, for a spectrum \(X\) with \(S^1\)-action, the
proper Tate construction \(X^{\tau G}\) is the colimit of
\((X\otimes S^{m\lambda})^{hG}\). Here genuine fixed points commute
with the filtered colimit, and each finite representation sphere
passes through Borel completion by dualizability. For \(X=\THH(\OC;\Zp)\), by
Lemma~\ref{lem:thom}, this is the colimit of \(\Sigma^{2m}X^{hG}\) along
multiplication by \(e_{p^{a-1}}\), that is, \(X^{hG}[1/e_{p^{a-1}}]\). By
Lemma~\ref{lem:euler-restriction}, \(X^{hG}\) is the cofiber of \(e_{p^a}\)
on \(\TC^-(\OC;\Zp)\), and by \eqref{eq:euler}, \(e_{p^a}\) is a unit times
\(e_{p^{a-1}}\xi_a\). Thus \(\THH(\OC;\Zp)^{\tau G}\) is the cofiber of
\(\xi_a\) on \(\TC^-(\OC;\Zp)[1/e_{p^{a-1}}]\). By \eqref{eq:euler},
\(e_{p^{a-1}}\) is a unit times \(v\prod_{j=1}^{a-1}\xi_j\). After inverting
\(p\), these factors are units modulo \(\xi_a\). Indeed, \(\theta_a\)
identifies \(\Ainf/\xi_a\) with \(\OC\), and for \(0\leq j<a\) it carries
\(\xi_j\) to
\[
 \frac{\zeta_{p^{a-j}}-1}{\zeta_{p^{a-j+1}}-1}\neq0 .
\]
Since \(uv=\xi_0\), the element \(v\) is also a unit. Thus the composite
in (1) induces \(\TC^-(\OC;\Zp)[1/p]/\xi_a\simeq
\THH(\OC;\Zp)^{\tau G}[1/p]\). The map is an equivalence on
coefficients as algebras. Indeed, the image of \(\xi_a\) is zero in
degree zero of the target, so the coefficient map factors through
the algebra quotient formed by sending a rational polynomial
generator to \(\xi_a\) and then to zero. Its underlying module is
the scalar cofiber, by the two-term resolution for the augmentation.

Next, we prove that the map
\(\THH(\OC)^{\tau G}[1/p]\to\THH(\OC;\Zp)^{\tau G}[1/p]\) is an
equivalence. The cofiber of \(\THH(\OC)\to\THH(\OC;\Zp)\) has \(p\)
invertible. For any \(G\)-spectrum \(X\) on which \(p\) is invertible,
\(X^{\tau G}\) is the colimit of \((X\otimes S^{m\lambda})^{hG}\).
The composite of restriction to the trivial subgroup and transfer is
multiplication by \(|G|\), which is a unit on these homotopy fixed
points. Hence restriction is injective on homotopy groups. After
forgetting the action, the map \(S^0\to S^\lambda\) is null, so the
transitions are zero on homotopy groups and \(X^{\tau G}=0\).
The map induced by
\(p\)-completion is thus an equivalence, and so is its composite with
the equivalence
\(\THH(\OC;\Zp)^{\tau G}[1/p]\simeq\TC^-(\OC;\Zp)[1/p]/\xi_a\). These maps are
compatible with the composites \(X^{hS^1}\to X^{\tau G}\) for
\(X=\THH(\OC)\) and \(X=\THH(\OC;\Zp)\). Hence they are
\(\TC^-(\OC;\Zp)\)-linear and compatible with the lax monoidal structures.
Thus we obtain (1).

Next, we construct \(c_a\). For an \(\OC\)-linear category \(N\), let
\[
 \Delta_G(N)\colon\THH(N)\longrightarrow\THH(N)^{\tau G}
\]
be the cyclotomic structure map of absolute \(\THH\) for \(G=C_{p^a}\)
\cite[Theorem~B(2) and \S4.4]{AyalaMazelGeeRozenblyum}, where \(G\) acts on
\(\THH(N)\) by restriction of the circle action. On a cyclic word \(W\), it
is induced by the Tate diagonal \(W\to(N_e^GW)^{\tau G}\)
\cite[Example~2.28]{Yuan}, where \(N_e^G\) is the indexed norm, followed by
the inclusion into the edgewise subdivision \cite[Theorem~4.9]{BM}. The map
\(\Delta_G(N)\) is natural in \(N\) and multiplicative. In fact, a word in
the tensor product of spectral categories is the tensor product of
their words. Subdivision repeats each word with the same indexed
\(G\)-action, and the indexed norm distributes over the tensor
products by interleaving the copies. The norm map into Borel
completion and the geometric fixed points give the multiplicativity
diagrams for the proper Tate diagonal, with their units and
symmetries. At realization, the diagonal in the finite product of
the cyclic resolutions computes the iterated realization, and the
map to the proper Tate construction of the realization is induced by
the maps from its terms
\cite[\S\S3.1, 4.1, 4.3--4.4]{AyalaMazelGeeRozenblyum}.

To extend \(\Delta_G\) to motives, consider the category of circle
spectra \(X\) equipped with an equivariant map \(X\to X^{\tau G}\),
where we identify the residual circle with \(S^1\) by the root
isomorphism. The assignment \(N\mapsto(\THH(N),\Delta_G(N))\)
defines a functor to this category. Colimits are formed on the
underlying circle spectra, with structure map induced by the
composites
\[
 X_i\longrightarrow X_i^{\tau G}\longrightarrow
 \bigl(\operatorname*{colim}_j X_j\bigr)^{\tau G}.
\]
Since the forgetful functor also detects equivalences, the finitary
localizing property of \(\THH\) gives the desired extension.

Next, we describe the compatibility of \(\Delta_G\) with the action of
\(\THH(\OC)\). This action is the composite of the lax monoidal structure
map \(\THH(\OC)\otimes\THH(N)\to\THH(\Perf(\OC)\otimes N)\) and the map
induced by the action of \(\Perf(\OC)\) on \(N\). Since \(\Delta_G\) is natural
and multiplicative, the square
\[
 \begin{array}{ccc}
 \THH(\OC)\otimes\THH(N)&\longrightarrow&\THH(N)\\[2pt]
 \Big\downarrow&&\Big\downarrow\\[2pt]
 \THH(\OC)^{\tau G}\otimes\THH(N)^{\tau G}&\longrightarrow&\THH(N)^{\tau G}
 \end{array}
\]
commutes. Here the vertical maps are \(\Delta_G(\OC)\otimes\Delta_G(N)\) and
\(\Delta_G(N)\), and the lower map is the lax monoidal structure map of the
proper Tate construction followed by the action. On the target, we use
the composite
\begin{equation}\label{eq:restriction}
 X^{hS^1}\longrightarrow X^{hG}\longrightarrow X^{\tau G}
\end{equation}
of the restriction from \(S^1\) to \(G\) and the canonical map, which
inverts \(e_{p^{a-1}}\) for \(\THH(\OC;\Zp)\)-modules \(X\) as in the proof of
(1). We check that the resulting equivalence is the scalar extension
along the coefficient map. For equivariant \(\THH(\OC;\Zp)\)-modules
\(X\) and \(Y\), the projection map
\[
 Y^{hS^1}\otimes_{\TC^-(\OC;\Zp)}X^{hS^1}
 \longrightarrow (Y\otimes_{\THH(\OC;\Zp)}X)^{hS^1}
\]
is an equivalence for \(Y=\THH(\OC;\Zp)\), and both sides are exact
in \(Y\). Take
\[
 Y=\THH(\OC;\Zp)\otimes D(S^1/G)_+\otimes S^{m\lambda},
\]
where \(D(S^1/G)_+\) denotes the equivariant dual of the orbit spectrum.
By dualizing the restriction triangle of
Lemma~\ref{lem:euler-restriction} and using the Thom equivalences,
we see that \(Y\) is a cofiber of a map between shifts of
\(\THH(\OC;\Zp)\). Hence the projection map is an equivalence for this
\(Y\). By adjunction for the orbit, it is the map
\[
 (\THH(\OC;\Zp)\otimes S^{m\lambda})^{hG}
 \otimes_{\TC^-(\OC;\Zp)} X^{hS^1}
 \longrightarrow (X\otimes S^{m\lambda})^{hG}
\]
given by restriction \(X^{hS^1}\to X^{hG}\) and multiplication on
homotopy fixed points. This identification follows by evaluating the
adjunction at the identity coset and commutes with the Euler
transitions in \(m\). Passing to the colimit gives the equivalence
\[
 \THH(\OC;\Zp)^{\tau G}\otimes_{\TC^-(\OC;\Zp)}X^{hS^1}
 \xrightarrow{\ \sim\ } X^{\tau G}
\]
induced by restriction and the lax monoidal structure of the proper
Tate construction. After inverting \(p\), (1) identifies the coefficient
ring on the left with \(\TC^-(\OC;\Zp)[1/p]/\xi_a\). In particular,
for \(X=\THH(N;\Zp)\) the identification of \(X^{\tau G}[1/p]\) with
\(\TC^-(N;\Zp)[1/p]/\xi_a\) is monoidal over this quotient, and the
action of \(\TC^-(\OC;\Zp)\) is given by restriction along
\eqref{eq:restriction}.

We now define \(c_a\). The square above shows that \(\Delta_G(N)\)
is linear over \(\Delta_G(\OC)\). By extension of scalars we obtain a
\(\THH(\OC)^{\tau G}\)-linear map
\[
 \THH(\OC)^{\tau G}\otimes_{\THH(\OC),\,\Delta_G(\OC)}\THH(N)
 \longrightarrow\THH(N)^{\tau G}.
\]
The relative cyclic bar comparison identifies the tensor over \(\THH(\OC)\)
of the circle modules for two integral categories with the value on
their relative tensor product, as in
\cite[Construction~2.5]{Mathew}. This comparison extends to motives
by colimit preservation separately in the two variables. Thus the
source of the displayed map is strong monoidal and colimit-preserving,
and multiplicativity of \(\Delta_G\) makes the map monoidal. On the
unit the displayed map is the identity of \(\THH(\OC)^{\tau G}\).

After inverting \(p\), we identify its target with
\(\TC^-(N;\Zp)[1/p]/\xi_a\) by \eqref{eq:restriction}, using the
completion comparison in (1), whose proof applies to \(\THH(N)\).
Under the identification
\(\THH(\OC)^{\tau G}[1/p]\simeq\THH(\OC;\Zp)^{\tau G}[1/p]\),
the \(\TC^-(\OC;\Zp)\)-actions on both sides are obtained by restriction
along the coefficient map in (1). This proves the asserted linearity.
On the unit the map is the inverse of the first equivalence of (1).

Finally, we prove (3). For \(\OC/p^n\), the map \(\Delta_G\) is unital, and
the source unit is killed by \(p^n\). Thus the source of \(c_a\) vanishes
on \(Q'_\nu\) after inverting \(p\), and since \(c_a\) is unital on this
algebra, so does its target. Hence they vanish on every module over
\(Q'_\nu\). Therefore Lemma~\ref{lem:support-killing}~(1) gives the
descent. The tensor products and the comparison extend by filtered
colimits on formal constants and pass to the symmetric monoidal
localization, since the localization maps are inverted in each tensor
variable. The descended unit still has the coefficient value in (1).
Reduction by the scalar \(\xi_a\) commutes with the complete realization,
because it commutes with colimits and is unchanged by \(\xi_a\)-completion.
\end{proof}

\begin{proposition}
\label{prop:divisor-transport}
For \(a\geq1\) and every dualizable \(C\)-linear motive \(M\), the maps
\begin{gather*}
 \can_a\colon\TCmref(M;\Zp)^\wedge_{\xi_a,\mathbf Q}\to
 \TPref(M;\Zp)^\wedge_{\xi_a,\mathbf Q},\\
 \varphi_{a+1}\colon\TCmref(M;\Zp)^\wedge_{\xi_a,\mathbf Q}\to
 \TPref(M;\Zp)^\wedge_{\xi_{a+1},\mathbf Q}
\end{gather*}
are equivalences over the identification of coefficients by \(\can\),
respectively by the coefficient Frobenius. Hence the composites of the isomorphisms \(\varphi_{b+1}\can_b^{-1}\) for
\(1\leq b<a\) carry the lattice of Proposition~\ref{prop:first-divisor} at
\(\xi_1\) to every \(\xi_a\) with \(a\geq1\).
\end{proposition}

\begin{proof}
By Lemma~\ref{lem:tate-comparison}~(3), \(c_a\) descends to
\(C\)-linear motives. For \(b=a,a+1\), the same lemma gives
\(\TC^-(Q'_\nu;\Zp)[1/p]/\xi_b=0\). If \(N\) is a \(Q'_\nu\)-module,
then \(\TP(N;\Zp)[1/p]\) is a module over \(\TC^-(Q'_\nu;\Zp)[1/p]\)
via \(\can\). Hence \(\xi_b\) acts invertibly on it, and
\(\TP(N;\Zp)[1/p]/\xi_b=0\) as well.

We first prove that the maps
\[
 \begin{aligned}
 \TCmref(M;\Zp)^\wedge_{\xi_a,\mathbf Q}/\xi_a&\longrightarrow
 \TPref(M;\Zp)^\wedge_{\xi_a,\mathbf Q}/\xi_a,\\
 \TCmref(M;\Zp)^\wedge_{\xi_a,\mathbf Q}/\xi_a&\longrightarrow
 \TPref(M;\Zp)^\wedge_{\xi_{a+1},\mathbf Q}/\xi_{a+1}
 \end{aligned}
\]
induced by \(\can_a\) and \(\varphi_{a+1}\) are equivalences on dualizable
motives. At the tensor unit \(\mathcal U_C(\Perf(C))=b(1_{\OC})\),
Lemma~\ref{lem:support-killing}~(1) allows us to compute all three
terms on \(\rho(1_{\OC})\simeq j(1_{\OC})\)
(Lemma~\ref{lem:dualizable-constant}). The two maps are therefore
the coefficient maps
\[
 \begin{aligned}
 \can\colon \TC^-(\OC;\Zp)[1/p]/\xi_a&\longrightarrow
          \TP(\OC;\Zp)[1/p]/\xi_a,\\
 \varphi\colon \TC^-(\OC;\Zp)[1/p]/\xi_a&\longrightarrow
          \TP(\OC;\Zp)[1/p]/\xi_{a+1}.
 \end{aligned}
\]
Modulo \(\xi_a\), the image of \(\xi\) is nonzero in \(C\), so \(u\)
is a unit. By \eqref{eq:BMS-coefficients}, the first map is an
equivalence, with \(u\mapsto\xi\sigma\). The second is an equivalence
via the Witt vector Frobenius, with \(u\mapsto\sigma\).

Extend the strong monoidal source of \(c_a\)
along these two coefficient equivalences. The maps from this source to
\(\TCmref(M;\Zp)^\wedge_{\xi_a,\mathbf Q}/\xi_a\) and to the two targets
above are monoidal. The latter two maps are the composites of \(c_a\)
with the maps induced by \(\can_a\) and \(\varphi_{a+1}\),
respectively, using the indicated coefficient maps. All three
are equivalences on the unit by Lemma~\ref{lem:tate-comparison} and
the two coefficient equivalences. By
Lemma~\ref{lem:monoidal-dualizable}, \(c_a\) and both composites are
equivalences on dualizable motives, which proves the assertion for
the reduced maps.

Next, we pass to the completions. The source
and the target of \(\can_a\) are derived \(\xi_a\)-complete, and since
scalar reduction commutes with the complete realization, their
reductions modulo \(\xi_a\) are the objects considered above.
The coefficient Frobenius carries \(\xi_a\) to \(\xi_{a+1}\). Thus, after we
regard the target of \(\varphi_{a+1}\) as a module over the source
coefficient through the Witt vector Frobenius, both sides of \(\varphi_{a+1}\) are derived
\(\xi_a\)-complete, and their reductions are the objects considered
above. Therefore Lemma~\ref{lem:complete-detection} proves that
\(\can_a\) and \(\varphi_{a+1}\) are equivalences on dualizable motives.
In the coordinates \(\varphi^{-a}\) and \(\varphi^{-a-1}\), the
degree-zero map of \(\varphi_{a+1}\can_a^{-1}\) is the identity
of \(\BdR^+\). On the periodic generators it sends the copy of
\(\sigma\) at \(\xi_a\) to \(\xi_1^{-1}\sigma\) at \(\xi_{a+1}\),
since \(\can(u)=\xi\sigma\) and \(\varphi(u)=\sigma\).
As \(\varphi(\mu)=\xi_1\mu\), it preserves the Bott class
\(\mu\sigma\). The ideals \((\xi_a)\) are \(G_K\)-stable, and the
maps are natural. Thus their composites transport both the
periodic space and the equivariant lattice from
Proposition~\ref{prop:first-divisor}.
\end{proof}

\begin{corollary}\label{cor:inverting-t}
Let \(N\) be a \(K\)-linear motive such that \(M=N_C\) is dualizable.
In the coefficient coordinate \(\varphi^{-1}\) at \(\xi_1\), there is a
natural isomorphism
\[
 \pi_i\TPref(M;\Zp)^\wedge_{\xi_1,\mathbf Q}[1/t]
 \simeq \HP_i(N/K)\otimes_K\BdR .
\]
\end{corollary}

\begin{proof}
By Proposition~\ref{prop:first-divisor}, the target
\(\TPref(M;\Zp)^\wedge_{\xi_1,\mathbf Q}\) of the Frobenius equivalence is
identified with
\[
 \HC^-(N/K)\otimes_{(HK)^{hS^1}}(\THH(\OC;\Zp)[1/p])^{hS^1}[1/w].
\]
For \(HK\) with the trivial circle action, we have
\(\pi_*(HK)^{hS^1}=K[\tau]\) and \(\pi_*(HK)^{tS^1}=K[\tau^{\pm1}]\), and
hence the map \((HK)^{hS^1}[1/\tau]\to(HK)^{tS^1}\) is an equivalence.
This is the map from \(\HC^-(N/K)[1/\tau]\) to \(\HP(N/K)\) when
\(\HH(N/K)=HK\). Thus, by exactness and the finite Postnikov filtration
in the proof of Proposition~\ref{prop:first-divisor}, it is an equivalence
on \(\HH(N/K)\). On the target of \eqref{eq:first-divisor}, inverting \(t\)
also inverts \(\tau=tw^{-1}\). Since the resulting coefficient
\(\BdR[\tau^{\pm1}]\) is graded-flat over \(K[\tau^{\pm1}]\), the spectral
scalar extension computes the asserted ordinary tensor product on
homotopy.
\end{proof}

\begin{corollary}\label{cor:exact-rank}
Let \(M\) be a dualizable \(C\)-linear motive. For every \(i\in\mathbf Z\)
and \(a\geq1\), we have
\[
 \rank_{W(C^\flat)}\pi_i\TPref(M;\Zp)[1/q]^\wedge_p
 =\rank_{\BdR^+}\pi_i\TPref(M;\Zp)^\wedge_{\xi_a,\mathbf Q}.
\]
If \(M=N_C\) for a \(K\)-linear motive \(N\), this common rank is
\(\dim_K\HP_i(N/K)\).
\end{corollary}

\begin{proof}
Fix \(r\geq r_0(M)\) as in Theorem~\ref{thm:perfection} and choose
\(b\geq1\) large enough that \(\theta_b(p/q^r)\in\OC\). By
Theorem~\ref{thm:perfection}~(1) and~(2), the rank over \(W(C^\flat)\)
is the rank of \(\pi_iX_r(M)[1/p]\) over \(A_r[1/p]\).
By Theorem~\ref{thm:perfection}~(3), the module at \(\xi_b\) is obtained
from \(\pi_iX_r(M)[1/p]\) by extension of scalars to \(\BdR^+\).
Since the principal ideal domain \(A_r[1/p]\) embeds in its
\(\xi_b\)-adic completion \(\BdR^+\), this extension preserves the rank.

By Proposition~\ref{prop:divisor-transport}, the isomorphisms
\(\varphi_{j+1}\can_j^{-1}\) identify the modules at consecutive
divisors over \(\BdR^+\) in the respective coordinates. Hence the rank
at \(\xi_a\) is the same for every \(a\geq1\). If \(M=N_C\), we may
therefore compute it at \(\xi_1\) by inverting \(t\).
Corollary~\ref{cor:inverting-t} gives \(\dim_K\HP_i(N/K)\), as desired.
\end{proof}

\subsection{The bounded comparisons}
\label{subsec:bounded-comparison}
The results so far concern the periodic term. To pass to the negative
term, and hence to Frobenius fixed vectors, we need that the bounded
canonical map and the bounded linearized Frobenius are equivalences. We
prove this for every dualizable \(C\)-linear motive.

\begin{theorem}[Bounded comparison]\label{thm:bounded-comparison}
For every dualizable \(C\)-linear motive \(M\), the bounded canonical map
\[
 \can^\dagger\colon\TCmref(M;\Zp)^\dagger\to\TPref(M;\Zp)^\dagger
\]
and the linearization of the bounded Frobenius \(\varphi^\dagger\)
along the coefficient Frobenius are equivalences. On the images of the
projectors at each sufficiently large radius \(r\), the canonical map
is an equivalence at radius \(r\), and Frobenius is an equivalence
from radius \(r\) to radius \(pr\) with coefficients identified by
Frobenius. Their derived \(p\)-completions
are the canonical map and the linearized Frobenius between
\(\TCmref(M;\Zp)[1/q]^\wedge_p\) and \(\TPref(M;\Zp)[1/q]^\wedge_p\).
The bounded negative and periodic terms have finitely generated homotopy
over \(A^\dagger_q\), and their \(W(C^\flat)\)-base changes are the
homotopy groups of \(\TCmref(M;\Zp)[1/q]^\wedge_p\) and \(\TPref(M;\Zp)[1/q]^\wedge_p\).
\end{theorem}

\begin{proof}
Firstly, we fix the categories which we use. For a homogeneous scalar
\(x\), we put \(S_x(Z)=(Z[1/x])^\wedge_{p,q}\) on jointly complete modules.
It is an exact symmetric monoidal localization. Let \(\mathcal E\) and
\(\mathcal F\) be the categories of jointly \((p,v)\)-complete and
\((p,q)\)-complete \(\TC^-(\OC;\Zp)\)-modules, respectively.
On a \(p\)-complete module with \(q\) inverted, \(v\) is invertible:
modulo \(p\) the product \(uv=\xi\) acts as \(q\), and the cofiber of
multiplication by \(v\) is \(p\)-complete with zero reduction modulo
\(p\). For a \(p\)-complete module the fibre of the \(q\)-completion
unit is \(q\)-inverted and \(p\)-complete, by the inverse
multiplication tower. Thus it is \(v\)-inverted. Orthogonality of
\(v\)-completion to \(v\)-inverted modules shows that \(v\)-completion
factors through \(q\)-completion. If the module is \(v\)-complete, the
map from the fibre into it is zero, so it is a retract of its
\(q\)-completion and is \(q\)-complete. Hence we have the inclusion
\(i\colon\mathcal E\to\mathcal F\). Its map on tensor products
\[
 (X\otimes_{\TC^-(\OC;\Zp)}Y)^\wedge_{p,q}\longrightarrow
 (X\otimes_{\TC^-(\OC;\Zp)}Y)^\wedge_{p,v}
\]
is the \(v\)-completion unit on the first term by the same
completion comparison. Its fibre, and therefore its cofiber, has
\(v\) invertible.

Next, we describe the bounded negative and periodic terms by bimodules
over the cofiber algebras of \(f_r\), compatibly with the tensor
structures. Let \(J_r\) be the completed polynomial extension from
\(\mathcal F\), followed by the constant functor, formal \(q\)-inversion and
the bimodule functor of Lemma~\ref{lem:cofiber-algebras}~(2) for the
associative algebra
\(\TC^-(\OC;\Zp)[U_r]^\wedge_{p,q}/f_r\) of
Lemma~\ref{lem:cofiber-algebras}. We write \(D_r^-\) for this
algebra, and we give its base changes the associative structures obtained
by extension of scalars. By Theorem~\ref{thm:telescopes}, the composite \(J_ri\TC^-\)
followed by \(\map(\mathbf 1,\mathrm{For}(-))\) is \(Y_r(\TC^-)[1/q]\), and
the comparison
\(S_vi\TC^-\to\TP\) is the canonical map. Since the canonical map
factors through the symmetric monoidal localization \(S_v\), it respects
the lax monoidal structure maps. Over \(\TP(\OC;\Zp)\), we use the single
algebra \(D_r^{\mathrm{per}}=S_vD_r^-\). By
the canonical coefficient identification of
Theorem~\ref{thm:telescopes}~(1), this is an algebra under \(\TP(\OC;\Zp)[U_r]^\wedge_{p,q}\). For a formal
\(\TP(\OC;\Zp)\)-module, we extend first to the completed polynomial
coefficient and then apply the bimodule functor for
\(D_r^{\mathrm{per}}\). This gives one strong monoidal functor on the
common \(\TP(\OC;\Zp)\)-module category of the functor
\eqref{eq:frobenius-source}
and the periodic target, and its monoidal structure map is the
associativity of the relative tensor product over \(D_r^{\mathrm{per}}\).
Its value on the linearized Frobenius is obtained by applying that functor
to the linearized Frobenius from \eqref{eq:frobenius-source} to
\(\TP(-;\Zp)\). For the canonical map, by
strong monoidality of \(S_v\) and the relative tensor bar construction,
the identification
\[
 S_v(D_r^-\otimes Z)\simeq D_r^{\mathrm{per}}\otimes S_vZ
\]
respects both actions and all relative tensor maps. Thus the monoidal
structure maps of both functors are relative tensor products over
\(D_r^{\mathrm{per}}\), and they are compared by the above identification.
Completed polynomial extension and the \(f_r\)-cofiber are exact and
preserve the invertibility of \(v\), so the cofiber of the map on
tensor products for \(J_ri\TC^-\) on two integral constants comes
from a complete module \(Z\) with \(v\) invertible. The unit
\(Z\to S_v Z\) is an equivalence before applying formal constants
and inverting \(q\). The above identification with
the periodic tensor products respects this unit. On constants this
follows by precomposing with the two localization units and using
multiplicativity of the canonical map. The localization adjunction
gives the agreement after localization, and filtered colimits and
retracts preserve it.

We then evaluate the duality data for all sufficiently large radii. We fix a
dualizable \(M\). By Lemma~\ref{lem:Q-vanishing}~(2), for all sufficiently
large \(r\), a power of \(q\) is zero on the values of \(Y_r\) of the
negative term, of the periodic term and of the functor
\eqref{eq:frobenius-source} on \(j((Q'_\nu)^\vee\otimes Y)\). Hence these
values vanish after formal inversion of \(q\). Hence, by
Proposition~\ref{prop:evaluate-duality}~(4) applied to \(M\),
\(M\otimes M^\vee\) and \(M^\vee\otimes M\), these functors evaluate
the projectors, both ordered tensor products and the evaluation and
coevaluation identities for all sufficiently large \(r\).

Next, we prove that, for such \(r\), the bimodules over \(D_r^-\) obtained
from \(M\) and \(M^\vee\) by \(J_ri\TC^-\) are dual to each other. Let
\(\alpha\) be the linearized Frobenius from \eqref{eq:frobenius-source} to
\(\TP(-;\Zp)\), followed by the functor of the previous paragraph. It is a
monoidal transformation from a strong monoidal functor to a lax
monoidal functor, and its component at the unit is an equivalence.
Since the duality data of \(M\) are defined at the
radius \(r\), Lemma~\ref{lem:monoidal-dualizable} shows that \(\alpha\) is an
equivalence on \(M\), \(M^\vee\), \(M\otimes M^\vee\) and \(M^\vee\otimes M\);
its inverse is constructed from the evaluation and the coevaluation as in
the proof of that lemma. Since the source of \(\alpha\) is strong
monoidal, the monoidality of \(\alpha\) implies that the structure
maps of its target are equivalences on the pairs \((M,M^\vee)\)
and \((M^\vee,M)\). The structure maps
of \(J_ri\TC^-\) descend to the Verdier quotient of
Proposition~\ref{prop:evaluate-duality} because both bifunctors invert
its defining maps in each variable. By naturality, at the two ordered
pairs of split images the cofibers are retracts of the corresponding
cofibers on the images of \(j(V)\), \(j(V')\) in the same order.
The unit of \(S_v\) is an equivalence on the latter cofibers by the
calculation on constants. Since \(S_v\) carries the cofibers of the
maps on the split images to the cofibers of these equivalences, they vanish.
Therefore the
evaluation and the coevaluation of \(M\) give the duality of these
bimodules over \(D_r^-\). Their underlying objects are dualizable, as in
the proof of Proposition~\ref{prop:formal-duals}.

Next, we prove that \(\map(\mathbf 1,\mathrm{For}(X))\) has finitely
generated homotopy for such a bimodule \(X\), and
that, if it vanishes, a single power of \(q\) kills \(\im(\pi_*h)\) in all
degrees, where \(h\) is the endomorphism defined below. We fix such a radius \(r\).
Let \(X\) be
such a bimodule, which is a retract of a constant \(Z\) on which \(f_r\)
is nilpotent. By Lemma~\ref{lem:quasi-idempotent-representative}~(1)--(3),
applied to \(R=\TC^-(\OC;\Zp)[U_r]^\wedge_{p,q}\) and \(x=q\) as in the proof of
Theorem~\ref{thm:perfection}, we obtain an endomorphism \(h\) of \(Z\) which
represents \(q^d\) times the projector, with \(h^2=q^dh\), and, for a fixed
\(n>d+1\), the composite \(Z\xrightarrow{h}Z\to Z/q^n\) factors through a term
\(Z_{n,\alpha}\in\operatorname{Thick}(\TC^-(\OC;\Zp)[U_r]^\wedge_{p,q}/p/q)\). Indeed, \(p=q^rU_r-f_r\)
and \(q\) both act nilpotently on \(Z/q^n\), so the argument of
Theorem~\ref{thm:perfection} puts \(Z/q^n\) in the corresponding
localizing subcategory and identifies its completed tensor products
with ordinary ones. Multiplication by \(u\) induces isomorphisms on
the homotopy of \(Z_{n,\alpha}\) in sufficiently high degrees, and multiplication
by \(v\) induces isomorphisms in sufficiently low degrees. Indeed,
this holds for \(\TC^-(\OC;\Zp)[U_r]^\wedge_{p,q}/p/q\) by the coefficient
formula, and hence for \(Z_{n,\alpha}\) by exactness and retracts. We pull back the
image of \(\im(\pi_*h)\) in \(\pi_*(Z/q^n)\) to a graded submodule of
\(\pi_*Z_{n,\alpha}\). In sufficiently high degrees of a fixed parity, powers of
\(u\) carry the homogeneous parts of this submodule into one module, where
they form an increasing sequence.
We apply the almost finite generation used in
Theorem~\ref{thm:perfection} to the union, with the scalar \(q\).
The finite list spanning a submodule containing \(q\) times the union
lies in a common term of the sequence. Its \(u\)-translates then span a
submodule containing \(q\) times the submodule in every subsequent
degree of that parity. We do this in both
parities, and in sufficiently low degrees using \(v\). The remaining degrees are
finite in number, and they can be handled separately.

Lifting the finite homogeneous list to \(I=\im(\pi_*h)\), we obtain a
finitely generated graded submodule \(J\subset I\). In each degree the
translates of the chosen list give a finite span \(J_i'\subseteq J_i\)
with
\[
 qI_i\subset J_i'+q^n\pi_iZ,
\]
since \(q^n\pi_iZ\) is the kernel of reduction to \(\pi_i(Z/q^n)\).
Since \(Z\) is derived \(q\)-complete, each
\(\pi_kZ\) is a derived \(q\)-complete \(\pi_0\TC^-(\OC;\Zp)[U_r]^\wedge_{p,q}\)-module. Thus
Lemma~\ref{lem:quasi-idempotent} with \(e=1\), applied in each degree,
gives \(q^{d+1}I_i\subset h(J_i')\), and hence \(q^{d+1}I\subset h(J)\).
In particular, \(\map(\mathbf 1,\mathrm{For}(X))\) has finite
graded homotopy \(I[1/q]\). If
\(\map(\mathbf 1,\mathrm{For}(X))=0\), each of the finitely many homogeneous
generators of \(h(J)\) is killed by a power of \(q\), and hence one power
\(q^b\) kills \(I\) in all degrees.

Next, we prove that the vanishing of \(\map(\mathbf 1,\mathrm{For}(-))\)
is preserved by the functors \(S_u\) and \(S_v\). Assume that
\(\map(\mathbf 1,\mathrm{For}(X))=0\). Then the endomorphism \(q^bh\)
of \(Z\) is a
ghost, and it is still a ghost after ordinary \(u\)- or \(v\)-inversion,
since homotopy groups commute with filtered colimits. By
Lemma~\ref{lem:ghosts}~(1), the fourth power of a ghost is a ghost
after completion at one scalar: its square is a ghost on each
scalar cofiber, and the square of this endomorphism is a ghost on
the inverse limit. Applying this first at \(q\) and then at \(p\),
we see that \((q^bh)^{16}\) is a ghost on the joint completions.
Since \((q^bh)^{16}=q^{16b+15d}h\), formal \(q\)-inversion gives
\[
 \map(\mathbf 1,S_u\mathrm{For}(X))=
 \map(\mathbf 1,S_v\mathrm{For}(X))=0.
\]

Finally, we prove that the comparisons are equivalences. The evaluation
of the free right module is a ring spectrum \(S_r^-\) with
\(\pi_*S_r^-=A_r[u^{\pm1}]\). Indeed, we write \(\xi=q+pb\). Then we have
\(uv=q(1+q^{r-1}U_rb)\) on the cofiber, and the parenthesis is a unit
since the coefficient is derived \(q\)-complete and \(r\geq2\). The action
on \(\pi_*\map(\mathbf 1,\mathrm{For}(X))\) factors through this coefficient, and hence
\(f_r\) acts by zero. Since \(A_r\) is a principal ideal domain and
\(\map(\mathbf 1,\mathrm{For}(X))\) is finite in both parities, its ordinary module is
perfect. As in the proof of Theorem~\ref{thm:perfection}, we regard \(X\)
as a right module, and we lift its realization to a map \(G\to X\) with
\(G\) in the thick subcategory generated by the free right module of rank
one. Its cofiber has dualizable underlying object. To express it as a
retract of a localized constant, extend the map by zero between
constants containing \(G\) and \(X\), and clear its \(q\)-denominator.
The product of the powers of \(f_r\) annihilating the source and
target annihilates the resulting integral cofiber. The cofiber of
\(G\to X\) therefore has the same description as a retract of a constant.
Its ordinary realization is zero, so the preceding argument gives
zero realization after both completed telescopes.

For \(a=u,v\), consider the natural map of exact functors on right
\(D_r^-\)-modules given by the localization unit,
\[
 \map(\mathbf 1,\mathrm{For}(-))
 \longrightarrow \map(\mathbf 1,S_a\mathrm{For}(-)).
\]
The coefficient \(\TC^-(\OC;\Zp)[U_r]^\wedge_{p,q}[1/a]\) is already \((p,q)\)-complete:
the telescope stabilizes in each degree on the homogeneous lines of the
homotopy groups of \(\TC^-(\OC;\Zp)[U_r]^\wedge_{p,q}\), and their quotients by
\(p^n,q^b\) compute their ordinary completions as in
Lemma~\ref{lem:cofiber-algebras}. Thus
\[
 S_a\bigl(\TC^-(\OC;\Zp)[U_r]^\wedge_{p,q}/f_r\bigr)
 =\TC^-(\OC;\Zp)[U_r]^\wedge_{p,q}[1/a]/f_r .
\]
After inverting \(q\), both \(u\)
and \(v\) are already units on the coefficient cofiber by the formula
for \(uv\) above. The displayed map is therefore an equivalence on
the free right module, hence on \(G\). Its cofiber on \(G\to X\) has
zero values on both sides, so the map is also an equivalence on \(X\).

We identify the two maps thus obtained on the finite-radius
projectors. For \(a=v\), Theorem~\ref{thm:telescopes}~(1) identifies
the localization unit with the canonical map to the periodic
cofiber at \(r\). For \(a=u\), the same theorem gives the completed
linearized source at \(pr\), identifying the polynomial coefficients
by \(\varphi(q)=q^p\) and \(U_r\mapsto U_{pr}\), so that \(f_r\) maps
to \(f_{pr}\). Give the periodic cofiber at \(pr\) the algebra
structure transported from \(S_uD_r^-\) by this coefficient
equivalence. This multiplication need not agree with that of
\(D_{pr}^{\mathrm{per}}=S_vD_{pr}^-\), but the underlying module is the
same, and the maps compared below are maps of underlying modules.
The map from the linearized source to the periodic
value at \(pr\) on \(M\) is the corresponding component of the
monoidal transformation above at radius \(pr\), and is an
equivalence by the same duality argument. Its composite with the
localization unit is the Frobenius of the scalar cofibers. On underlying
modules, these identifications agree with the given maps on the
polynomial cofibers. They commute with the radius transitions because the polynomial
substitutions and the localization and completion units do. They
therefore identify the two maps on the split images of the same
finite projector.

Let \(a\geq1\) with \(\theta_a(p/q^r)\in\OC\). Then
\(\theta_{a+1}(p/q^{pr})=\theta_a(p/q^r)\), so the radius \(pr\)
can be used at \(\xi_{a+1}\). In each quotient by \(\xi_a^n\),
Proposition~\ref{prop:one-sided}~(2) gives the specialization by
the constants map. It commutes with \(\can\) at \(\xi_a\) and with
Frobenius to the quotient by \(\xi_{a+1}^n\) because the substitutions
fix the constants or apply coefficient Frobenius to them, respectively.
On the negative term, Lemma~\ref{lem:tate-comparison}~(3) implies
that \(\xi_a\) acts invertibly after rationalization on the value
at every \(Q'_\nu\) and on its modules, so the same holds for
\(\xi_a^n\). On the periodic term we use the vanishing in the proof
of Theorem~\ref{thm:perfection}~(3). Hence these squares pass to the
split images and the complete realizations, giving the maps
\(\can_a\) and \(\varphi_{a+1}\) of
Proposition~\ref{prop:divisor-transport}.

For each support index \(\nu\), its cofiber in
\eqref{eq:support-presentation} vanishes after taking the radius
colimit, by Lemma~\ref{lem:Q-vanishing}~(2). Evaluation from the
formal unit commutes with the filtered colimits. Thus the radius
colimit recovers the realizations on the entire nuclear presentation
and the maps on it. The radii \(pr\) are cofinal, so the two
finite-radius equivalences give the two stated bounded maps.
Modulo \(p^n\), the constants map to each evaluated radius
cofiber is an equivalence after inverting \(q\): the relation
becomes a unit times the monic operator \(U_r-p/q^r\).
Taking the completions thus gives the original canonical map and the
linearized Frobenius on the \(p\)-complete terms. For Frobenius the
coefficient extension commutes with this completion, since the
completed coefficient map is an equivalence with Witt vector
Frobenius on \(W(C^\flat)\) and \(u\mapsto\sigma\). The remaining
assertions follow from the canonical equivalence and
Theorem~\ref{thm:perfection}~(2).
\end{proof}

%% file: sec3-arithmetic.tex
\subsection{The Frobenius-fixed \texorpdfstring{\(\mathbf Z_p\)}{Zp}-modules}
\label{subsec:fixed}
By the bounded comparisons, the periodic term carries a bijective
semilinear Frobenius. We take its fixed vectors and obtain the
\(\Zp\)-lattices and the Galois representations of
Theorem~\ref{thm:derham}~(1); the continuity of the Galois action requires
a separate argument (Proposition~\ref{prop:continuity}).

\begin{lemma}\label{lem:lang}
Let \(N\) be a finite \(W(C^\flat)\)-module with a bijective
\(\varphi\)-semilinear endomorphism \(\Psi\). Then \(1-\Psi\) is
surjective, \(N^{\Psi=1}\) is a finite \(\Zp\)-module, and
\(W(C^\flat)\otimes_{\Zp}N^{\Psi=1}\simeq N\). If moreover \(N=W(C^\flat)
\otimes_{A^\dagger_q}U\) for a finite \(A^\dagger_q\)-module \(U\) with a
compatible bijective semilinear \(\Psi\), then \(U^{\Psi=1}=N^{\Psi=1}\),
\(A^\dagger_q\otimes_{\Zp}N^{\Psi=1}\simeq U\), and \(1-\Psi\) is surjective on
\(U\).
\end{lemma}

\begin{proof}
Firstly, the assertions on \(N\) are standard. The field \(C^\flat\) is
algebraically closed by the equivalence on finite extensions under
tilting \cite[Theorem~3.7]{ScholzePerfectoid}. We apply Fontaine's
equivalence between \(\Zp\)-representations and \'etale
\(\varphi\)-modules \cite[Proposition~A~1.2.6]{FontaineCorpsLocaux} to the
field \(C^\flat\). Its Galois group is trivial, and \(W(C^\flat)\) is both
the coefficient ring and its completed maximal unramified extension.
Hence \(N^{\Psi=1}\) is a finite \(\Zp\)-module and
\(W(C^\flat)\otimes_{\Zp}N^{\Psi=1}\simeq N\). Moreover, \(1-\Psi\) is
surjective on \(N/pN\) by Lang's lemma
\cite[Expos\'e~XXII, Proposition~1.2]{KatzCongruence}. Since \(N\) is
\(p\)-adically complete and \(1-\Psi\) commutes with multiplication by
\(p\), successive approximation shows that \(1-\Psi\) is surjective on
\(N\).

We now estimate the valuations of the first \(j\) coefficients in the
Teichm\"uller expansion. For
\(x=\sum_{i\geq0}p^i[x_i]\) in \(W(C^\flat)\) and \(j\geq1\), we put
\(b_j(x)=\min_{0\leq i<j}v(x_i)\), and for a vector or a matrix we take
the minimum over its entries. Then we have
\begin{gather*}
 b_j(x+y)\geq\min\bigl(b_j(x),b_j(y)\bigr),\\
 b_j(xy)\geq b_j(x)+b_j(y),\qquad
 b_j(\varphi(x))=pb_j(x).
\end{gather*}
Indeed, the Witt components of \(x\) are \(x_i^{p^i}\), and the
polynomials giving the \(i\)-th Witt component of a sum, respectively of
a product, involve only the components of index at most \(i\), and they
are homogeneous of degree \(p^i\), respectively bihomogeneous of bidegree
\((p^i,p^i)\), when the \(k\)-th component has degree \(p^k\). The third
formula follows from \(\varphi(x)=\sum_ip^i[x_i^p]\). Moreover, since
\(-1\in\Zp\) has digits of valuation \(0\) or \(+\infty\), we have
\(b_j(-y)=b_j(y)\). By Lemma~\ref{lem:bounded-rings}~(1), if \(x\in A_r\),
then there is a constant \(c\) such that \(b_j(x)\geq-rj-c\) for every
\(j\). Conversely, if \(b_j(x)\geq-\rho j-c\) for every \(j\), then
\(v(x_j)\geq b_{j+1}(x)\geq-\rho(j+1)-c\), and hence \(x\in A_{r'}\) for
every \(r'\geq1\) with \(r'>\rho\).

We turn to \(U\). Since \(A^\dagger_q\) is a discrete valuation ring with
uniformizer \(p\) and \(A^\dagger_q/p^n=W(C^\flat)/p^n\)
(Lemma~\ref{lem:bounded-rings}~(2)), the torsion submodule
\(U_{\mathrm{tors}}\) maps isomorphically to the torsion submodule
\(N_{\mathrm{tors}}\) of \(N\). We choose
a basis of the free \(A^\dagger_q\)-module \(U/U_{\mathrm{tors}}\), and we
write \(\Psi=A\varphi\) in this basis. Since \(\Psi\) is bijective and
\(\varphi\) is bijective on \(A^\dagger_q\)
(Lemma~\ref{lem:bounded-rings}~(2)), the matrix \(A\) is invertible over
\(A^\dagger_q\). Thus the entries of \(A^{-1}\) lie in \(A_{r_1}\) for some
\(r_1\), and there is a constant \(c\) with
\(b_j(A^{-1})\geq-r_1j-c\) for every \(j\).

Let \(x\in N\) be a fixed vector. In the chosen basis, the image
\(\bar x\) of \(x\) in \(N/N_{\mathrm{tors}}\) satisfies
\(\varphi(\bar x)=A^{-1}\bar x\). Hence we have
\[
 pb_j(\bar x)=b_j(\varphi(\bar x))\geq b_j(A^{-1})+b_j(\bar x),
\]
and hence \((p-1)b_j(\bar x)\geq-r_1j-c\). Thus the coordinates of
\(\bar x\) lie in \(A_{r'}\) for every \(r'\geq1\) with \(r'>r_1/(p-1)\),
and \(\bar x\) lies
in \(U/U_{\mathrm{tors}}\). We choose a lift \(u\in U\) of \(\bar x\). Then
\(x-u\) lies in \(N_{\mathrm{tors}}=U_{\mathrm{tors}}\), and hence \(x\)
lies in \(U\). Therefore we have \(U^{\Psi=1}=N^{\Psi=1}\). The \(p\)-adic completion
of \(A^\dagger_q\) is \(W(C^\flat)\) by Lemma~\ref{lem:bounded-rings}~(2), and
hence \(W(C^\flat)\) is faithfully flat over \(A^\dagger_q\). After this
extension, the multiplication map \(A^\dagger_q\otimes_{\Zp}N^{\Psi=1}\to U\) becomes
the isomorphism \(W(C^\flat)\otimes_{\Zp}N^{\Psi=1}\to N\). Thus it is an
isomorphism.

Finally, we prove that \(1-\Psi\) is surjective on \(U\). Under the above
isomorphism, \(\Psi\) corresponds to \(\varphi\otimes1\). Writing \(N^{\Psi=1}\) as a
finite direct sum of copies of \(\Zp\) and of \(\mathbf Z/p^m\), we reduce to
the equation \(x-\varphi(x)=y\) in \(A^\dagger_q\) and in
\(A^\dagger_q/p^m\). Since \(A^\dagger_q/p^m=W(C^\flat)/p^m\), the second case
follows from the assertions on \(N\). In the first case, by the assertions
on \(N\), there is \(x\in W(C^\flat)\) with \(x-\varphi(x)=y\). Then we have
\[
 pb_j(x)=b_j(\varphi(x))=b_j(x-y)\geq\min\bigl(b_j(x),b_j(y)\bigr).
\]
If \(b_j(x)<0\), then \(pb_j(x)<b_j(x)\), and hence \(pb_j(x)\geq b_j(y)\).
Thus we have \(b_j(x)\geq\min(0,b_j(y)/p)\) for every \(j\). Since \(y\) lies
in some \(A_r\), we have \(b_j(y)\geq-rj-c'\) for a constant \(c'\geq0\), and
hence \(b_j(x)\geq-(rj+c')/p\). Therefore \(x\) lies in \(A_{r'}\) for every
\(r'\geq1\) with \(r'>r/p\), and hence in \(A^\dagger_q\).
\end{proof}

By Theorem~\ref{thm:bounded-comparison}, \(\Psi=\varphi^\dagger
(\can^\dagger)^{-1}\) is a bijective semilinear endomorphism of
\(\pi_i\TPref(M;\Zp)^\dagger\) and of its Witt completion. By
Lemma~\ref{lem:lang} and Proposition~\ref{prop:K1-fibre}, for every
dualizable \(C\)-linear motive \(M\),
\begin{gather}
 \pi_i\KTCref(M;\Zp)=\bigl(\pi_i\TPref(M;\Zp)^\dagger\bigr)^{\Psi=1},
 \label{eq:fixed-lattice}\\
 A^\dagger_q\otimes_{\Zp}\pi_i\KTCref(M;\Zp)\simeq
 \pi_i\TPref(M;\Zp)^\dagger .\notag
\end{gather}
In particular \(\pi_i\KTCref(M;\Zp)\) is finitely generated over \(\Zp\).

We now define the Frobenius on the periodic term over the extended Robba
ring. Since \(\varphi(q)=q^p\), the Frobenius of \(\Ainf\) induces maps
\(R_{rs}\to R_{pr,ps}\), and hence a Frobenius \(\varphi\) of \(\Rob\)
which extends that of \(B^\dagger_q\). Under the isomorphism of
Theorem~\ref{thm:robba}, we define the Frobenius of
\(\pi_i\TPref(M;\Zp)_{\Rob}\) as \(\varphi\otimes\Psi\). By
\eqref{eq:fixed-lattice}, we obtain an isomorphism
\begin{equation}\label{eq:annular-frobenius}
 \pi_i\TPref(M;\Zp)_{\Rob}\simeq\Rob\otimes_{\Qp}\pi_i\KTCref(M;\Zp)[1/p],
\end{equation}
under which this Frobenius corresponds to \(\varphi\otimes1\). It is
\(G_K\)-equivariant when \(M\) comes from \(K\), since \(\Psi\) commutes
with the action of \(G_K\).

\begin{lemma}\label{lem:moore-objects}
Let \(\mathcal E\) be the category of derived \((p,\xi_1)\)-complete
\(\TP(\OC;\Zp)\)-modules. Let \(X\) be dualizable in the internal
\(p\)-completion of \(\Ind(\mathcal E)[1/\xi_1]\). Then for every
\(n\geq1\), \(X/p^n\) lies in the thick subcategory generated by the
unit of that category.
\end{lemma}

\begin{proof}
We write \(\mathcal A=\Ind(\mathcal E)[1/\xi_1]\), \(j\colon\mathcal E\to
\mathcal A\) for the constant functor followed by formal inversion of
\(\xi_1\), and \(c\colon\mathcal A\to\mathcal E_{\xi_1}\) for internal
\(p\)-completion, \(c(W)=\lim_nW/p^n\), where \(\mathcal E_{\xi_1}\) is the
full subcategory of internally \(p\)-complete objects of \(\mathcal A\). The
functor \(c\) is left adjoint to the inclusion, and the tensor product of
\(\mathcal E_{\xi_1}\) is \(c\) of that of \(\mathcal A\). We put
\(\mathbf 1=j(\TP(\OC;\Zp))\), the unit of \(\mathcal A\); the unit of
\(\mathcal E_{\xi_1}\) is \(c(\mathbf 1)\).

Firstly, we compare \(\mathcal A\) and \(\mathcal E_{\xi_1}\) on objects
killed by a power of \(p\). Let \(A\) be an object of \(\mathcal A\) on
which \(p^N\) is zero. The fibre of \(W\to c(W)\) is the inverse limit
\(T(W)\) of the tower \(\cdots\xrightarrow{p}W\xrightarrow{p}W\), on which
\(p\) acts invertibly. For \(W=A\), the tower is pro-zero, since the
composite of \(N\) consecutive maps is zero, and hence \(T(A)=0\) and \(A\)
is internally \(p\)-complete. For a general \(W\), the element \(p\) acts
invertibly on \(\map(A,T(W))\), and \(p^N\) acts by zero, and hence
\(\map(A,T(W))=0\). Thus
\begin{equation}\label{eq:torsion-maps}
 \map_{\mathcal A}(A,W)\xrightarrow{\ \sim\ }\map_{\mathcal A}(A,c(W)).
\end{equation}
In particular, mapping spectra between objects killed by powers of \(p\)
are the same in \(\mathcal A\) and in \(\mathcal E_{\xi_1}\), and so are
their tensor products, which are again killed by powers of \(p\).

Next, we prove that \(\mathbf 1/p\otimes\mathbf 1/p\simeq\mathbf 1/p\oplus
\Sigma\mathbf 1/p\) in \(\mathcal A\). Since \(\mathbf 1\) is compact and maps
between constants are computed by the colimit along multiplication by
\(\xi_1\), we have \(\pi_*\map(\mathbf 1,\mathbf 1)=\Ainf[1/\xi_1][\sigma^{\pm1}]\).
Since \(p\) is a nonzerodivisor on this ring,
\(\pi_*\map(\mathbf 1,\mathbf 1/p)\) is concentrated in even degrees. Thus
every map \(\Sigma\mathbf 1\to\mathbf 1/p\) is zero, and
Lemma~\ref{lem:square-zero}~(2), applied to \(Z=\mathbf 1\) and \(x=p\),
shows that \(p\) is zero on \(\mathbf 1/p\). Since the cofiber of \(p\) on
\(\mathbf 1/p\) is \(\mathbf 1/p\otimes\mathbf 1/p\), we obtain the claim.
Moreover, for every object \(W\), the endomorphism \(p\) of
\(W\otimes\mathbf 1/p=W/p\) is \(1\otimes p\), and hence it is zero.

Next, we prove that \(X/p\) and its dual are compact in \(\mathcal A\). The
object \(\mathbf 1/p\) is compact in \(\mathcal A\), since it is the cofiber
of a map between compact objects. Since \(p\) is zero on
\(\mathbf 1/p\), it lies in \(\mathcal E_{\xi_1}\). A filtered colimit in
\(\mathcal E_{\xi_1}\) of objects \(W_\alpha\) is \(c(\operatorname{colim}
W_\alpha)\), where the colimit is taken in \(\mathcal A\). By
\eqref{eq:torsion-maps}, we have
\[
 \map\bigl(\mathbf 1/p,c(\operatorname{colim}W_\alpha)\bigr)\simeq
 \map\bigl(\mathbf 1/p,\operatorname{colim}W_\alpha\bigr)\simeq
 \operatorname*{colim}\map(\mathbf 1/p,W_\alpha),
\]
and hence \(\mathbf 1/p\) is compact in \(\mathcal E_{\xi_1}\). Since \(X\) is
dualizable in \(\mathcal E_{\xi_1}\), the object
\(X/p=X\otimes\mathbf 1/p\) is compact in \(\mathcal E_{\xi_1}\), because
\(\map(X/p,-)\simeq\map(\mathbf 1/p,X^\vee\otimes-)\) and the tensor product
preserves colimits. Here the cofiber \(X/p\) of \(p\) on \(X\) is the same
in \(\mathcal A\) and in \(\mathcal E_{\xi_1}\), and it is \(X\otimes\mathbf
1/p\) for both tensor products, since \(c\) does not change the object
\(X\otimes\mathbf 1/p\) of \(\mathcal A\), on which \(p\) is zero. We now
pass to \(\mathcal A\). For a filtered diagram \((W_\alpha)\) in
\(\mathcal A\), we have
\(c(\operatorname{colim}W_\alpha)\simeq\operatorname{colim}c(W_\alpha)\) in
\(\mathcal E_{\xi_1}\), since \(c\) is a left adjoint. Thus, by
\eqref{eq:torsion-maps} for \(X/p\), we have
\begin{align*}
 \map\bigl(X/p,\operatorname{colim}W_\alpha\bigr)
 &\simeq\map\bigl(X/p,\operatorname{colim}c(W_\alpha)\bigr)\\
 &\simeq\operatorname*{colim}\map\bigl(X/p,c(W_\alpha)\bigr)
 \simeq\operatorname*{colim}\map(X/p,W_\alpha),
\end{align*}
and hence \(X/p\) is compact in \(\mathcal A\). The same argument applies to
the dual \((X/p)^\vee\simeq\Sigma^{-1}X^\vee/p\) in \(\mathcal E_{\xi_1}\).

Next, we prove that \(X/p\) and \((X/p)^\vee\) are retracts of objects
\(j(U/p)\) and \(j(W'/p)\) with \(U,W'\in\mathcal E\). The category
\(\mathcal A\) is the ind-completion of the category of the constants
\(j(A)\) for \(A\in\mathcal E\), with mapping spectra computed by the
colimit along multiplication by \(\xi_1\). Since \(\mathcal E\) is closed
under finite colimits, every compact object of \(\mathcal A\) is a retract
of a constant. Thus \(X/p\) is a retract of \(j(U)\) for some
\(U\in\mathcal E\). Tensoring with \(\mathbf 1/p\) and using the splitting
above, we see that \(X/p\oplus\Sigma X/p\simeq X/p\otimes\mathbf 1/p\) is a
retract of \(j(U)\otimes\mathbf 1/p=j(U/p)\), and hence so is \(X/p\). The
same argument applies to \((X/p)^\vee\).

Next, we lift the projector. The evaluation
\((X/p)^\vee\otimes X/p\to c(\mathbf 1)\) lifts uniquely to a map into
\(\mathbf 1\) by \eqref{eq:torsion-maps}, and the coevaluation
\(c(\mathbf 1)\to X/p\otimes(X/p)^\vee\), composed with
\(\mathbf 1\to c(\mathbf 1)\), gives a map from \(\mathbf 1\). The fibre
\(T(\mathbf 1)\) of \(\mathbf 1\to c(\mathbf 1)\) has \(p\) invertible, and
hence \(T(\mathbf 1)\otimes A=0\) for every object \(A\) on which a power
of \(p\) is zero. Thus \(A\simeq\mathbf 1\otimes A\to c(\mathbf 1)\otimes A\)
is an equivalence for such \(A\). Moreover, the tensor products of such
objects in \(\mathcal A\) and in \(\mathcal E_{\xi_1}\) agree. Under these
identifications, the triangle identities in \(\mathcal A\) for the above
maps are the triangle identities in \(\mathcal E_{\xi_1}\). Thus \(X/p\) is
dualizable in
\(\mathcal A\) with dual \((X/p)^\vee\). By
Lemma~\ref{lem:quasi-idempotent-representative}~(1), applied to
\(R=\TP(\OC;\Zp)\), \(x=\xi_1\) and \(\mathcal D=\mathcal E\), we obtain an
endomorphism \(h\) of \(U_0=U/p\) with \(h^2=\xi_1^dh\) which represents
\(\xi_1^d\) times the projector of \(j(U_0)\) onto \(X/p\).

Next, we approximate \(h\) modulo \(\xi_1^m\). We express \(U\) as an
ordinary filtered colimit of perfect \(\TP(\OC;\Zp)\)-modules \(U_\alpha\).
Then \(U_0/\xi_1^m\) is the filtered colimit of the \(U_\alpha/p/\xi_1^m\).
By Lemma~\ref{lem:square-zero}~(1), the endomorphisms \(p^2\) of \(U_0\) and
\(\xi_1^{2m}\) of \(U_0/\xi_1^m\) are zero. Hence \(p^2\) and
\(\xi_1^{2m}\) are zero on the ordinary tensor product
\((U_0/\xi_1^m)\otimes_{\TP(\OC;\Zp)}W'/p\), since they act through the first
factor. Thus the towers along \(p\) and \(\xi_1\) on it are pro-zero, and it
is derived \((p,\xi_1)\)-complete. Hence it agrees with the completed tensor
product. Therefore, by Lemma~\ref{lem:quasi-idempotent-representative}~(2), the
composite \(U_0\xrightarrow{h}U_0\to U_0/\xi_1^m\) factors through
\(U_\alpha/p/\xi_1^m\) for some \(\alpha\).

Next, we prove that \(I_i[1/\xi_1]\) is finite over \(W_2(C^\flat)\), where
\(I_i=\im(\pi_ih)\). In each parity, the homotopy group of \(U_\alpha/p/\xi_1^m\) is a finitely
presented module over \(W_2(\OC^\flat)=\Ainf/p^2\). Indeed, it is killed by
\(p^2\), \(U_\alpha\) is perfect, \(p,\xi_1^m\) is a regular sequence on
\(\pi_*\TP(\OC;\Zp)\), and \(W_2(\OC^\flat)\) is coherent
\cite[Proposition~3.24]{BMS1}. For a
finite module over this ring, the multiple of a submodule by any
Teichm\"uller scalar of positive valuation lies in a finite span of
elements of the submodule. Indeed, for ideals of the valuation ring we
approximate the infimum of the valuations, and in general we use the
exact sequence
\(0\to pW_2(\OC^\flat)\to W_2(\OC^\flat)\to\OC^\flat\to0\), whose outer terms
are isomorphic to \(\OC^\flat\). We choose that scalar to
divide \(\xi_1^2\) modulo \(p^2\). Lifting the finite list, we obtain a
finitely generated submodule \(J_i\subset I_i\) with
\[
 \xi_1^2I_i\subset J_i+\xi_1^m\pi_iU_0 .
\]
Here \(\pi_iU_0\) is a derived \(\xi_1\)-complete module over \(\Ainf\).
For \(m>d+2\), Lemma~\ref{lem:quasi-idempotent} with \(e=2\) gives
\(\xi_1^{d+2}I_i\subset h(J_i)\). Thus \(I_i[1/\xi_1]\) is finite over
\(W_2(C^\flat)\).

Finally, we factor the localized projector. In each parity, the finite
\(W_2(C^\flat)\)-module \(I_i[1/\xi_1]\) is a finite direct sum of cyclic
modules \(W(C^\flat)/p^a\) with \(a\leq2\). We lift generators of these
summands to maps from shifts of \(\TP(\OC;\Zp)/p^a\), using the long exact
sequence of maps out of the cofiber of \(p^a\) and clearing
\(\xi_1\)-denominators.
Composing their sum \(G\to U_0\) with \(h\), we see that \(h\) acts on this
map by \(\xi_1^d\). Since the source of this map is \(\xi_1\)-torsion free
and the map is injective after localization, it is injective on
homotopy. By clearing denominators of the finite lists \(h(J_i)\) in the
two parities, the induced endomorphism of the cofiber becomes zero on
homotopy after multiplication by one power of \(\xi_1\), that is, it
becomes a ghost. The homotopy of the cofiber is killed by a power of
\(p\), and hence, by Lemma~\ref{lem:projective-dimension}~(2), it has
projective dimension at most three over \(\Ainf\), and hence over the graded
coefficient \(\pi_*\TP(\OC;\Zp)=\Ainf[\sigma^{\pm1}]\). Thus, by Lemma~\ref{lem:ghosts}~(2), a composite of
four such ghosts is nullhomotopic. Hence the relation
\(h^4=\xi_1^{3d}h\) factors the localized projector through \(j(G)\). This proves the assertion for \(n=1\). By induction on \(n\), using the
cofiber sequences \(X/p\to X/p^n\to X/p^{n-1}\), we obtain it for all \(n\).
\end{proof}

\begin{lemma}\label{lem:formal-witt-lift}
Let \(\mathcal E\) be the category of
derived \((p,\xi_1)\)-complete \(\TP(\OC;\Zp)\)-modules, and write
\(\mathcal E_{\xi_1}\) for the internal \(p\)-completion of
\(\Ind(\mathcal E)[1/\xi_1]\). For an \(\OC\)-linear motive \(N\), put
\[
 Z_{\varphi}(N)=\bigl((\THH(\OC;\Zp)^{tC_p})^\wedge_p\otimes_{\THH(\OC;\Zp),\varphi}\THH(N;\Zp)\bigr)^{h(S^1/C_p)},
\]
where the tensor product is \(p\)-completed. For a dualizable
\(C\)-linear motive \(M\), the functor \eqref{eq:frobenius-source} induces a
dualizable object \(X_{\varphi}(M)\) of \(\mathcal E_{\xi_1}\). Its mapping spectrum
from the unit is identified with \(\TPref(M;\Zp)[1/q]^\wedge_p\) under the
linearized Frobenius, compatibly with the maps from \(Z_{\varphi}(N_a)\) for the
terms \(N_a\) of the nuclear presentation of \(b^{\OC}M\).
\end{lemma}

\begin{proof}
Firstly, we prove that \(Z_{\varphi}\) is a strong monoidal functor. By
Lemmas~\ref{lem:euler-descent} and~\ref{lem:euler-classes}, taking homotopy
fixed points for \(S^1/C_p\) identifies \(p\)-complete equivariant
\((\THH(\OC;\Zp)^{tC_p})^\wedge_p\)-modules with \((p,\xi_1)\)-complete
\(\TP(\OC;\Zp)\)-modules, and it is strong monoidal for the completed
tensor product. Hence \(Z_{\varphi}\) is exact and strong monoidal, and
\eqref{eq:frobenius-source} computes its values. The cyclotomic Frobenius
of \(\THH(N;\Zp)\) and the lax monoidal structure of the Tate construction
induce the linearized Frobenius from \(Z_{\varphi}(N)\) to \(\TP(N;\Zp)\).

Next, we construct \(X_{\varphi}(M)\). Let \(j_{\xi_1}\) be the constant functor
followed by formal inversion of \(\xi_1\). We apply it to \(Z_{\varphi}\) and
\(\TP(-;\Zp)\), extend to formal ind-objects, and internally
\(p\)-complete. These operations are strong monoidal, where we use the
completed tensor product at the last step. For \(\TP(-;\Zp)\), the algebra
\(\TP(Q'_\nu;\Zp)\) satisfies \(q^m=p\kappa\) by
\eqref{eq:support-relation}. For \(Z_{\varphi}\), the corresponding algebra is the
completed extension along the coefficient Frobenius in
\eqref{eq:frobenius-source} of \(\TC^-(Q'_\nu;\Zp)\), and it satisfies
\(q^{pm}=p\varphi_*(\kappa)\). In either case a power of \(q\) acts by zero
on the cofiber of \(p\) of every module over the corresponding algebra,
by Lemma~\ref{lem:Q-vanishing}~(1). After applying \(j_{\xi_1}\), \(q\) acts
invertibly on each such cofiber, since \(q^p\) differs from \(\xi_1\) by
a multiple of \(p\) and \(p\) acts nilpotently there. The cofibers therefore
vanish, and the internally \(p\)-complete values are zero.
By \eqref{eq:support-presentation}, both functors factor through the
generic localization. The functor induced by \(Z_{\varphi}\) is strong monoidal,
so its value \(X_{\varphi}(M)\) is dualizable. The functor induced by
\(\TP(-;\Zp)\) is lax monoidal, with the comparison maps induced from
the integral motives. The map from the integral unit to the localized
unit is an equivalence for both functors by the same vanishing.
The linearized Frobenius between the descended functors is thus an
equivalence on the unit, and Lemma~\ref{lem:monoidal-dualizable} shows
that it is an equivalence on \(M\).

Next, we compute the evaluation of \(X_{\varphi}(M)\). Let \(\{N_a\}\) be the nuclear presentation of
\(b^{\OC}M\). Let us prove that, on the \(p^n\)-cofiber, the formal object is
\(\operatorname*{colim}_aj_{\xi_1}(Z_{\varphi}(N_a)/p^n)\). This follows since the
\(p\)-completion unit is an equivalence modulo \(p^n\), and since \(p^{2n}\)
is zero on the \(p^n\)-cofiber of the colimit by
Lemma~\ref{lem:square-zero}~(1), this cofiber is already internally
\(p\)-complete. Mapping
from the localized unit commutes with this colimit before internal
completion, and its maps into an internally complete object are unchanged
by completing the unit. Thus the evaluation modulo \(p^n\) is
\[
 \operatorname*{colim}_aZ_{\varphi}(N_a)[1/\xi_1]/p^n .
\]
For the completed evaluation, we take the inverse limit over \(n\).

The same evaluation for the periodic term gives
\[
 \operatorname*{colim}_a\TP(N_a;\Zp)[1/\xi_1]/p^n .
\]
The comparison of evaluations is the colimit of the linearized
cyclotomic maps on the terms. On each \(p^n\)-cofiber, inverting \(q\)
and inverting \(\xi_1\) agree, since \(q^p-\xi_1\) acts nilpotently.
Taking the limit over \(n\) therefore gives the claimed equivalence to
\(\TPref(M;\Zp)[1/q]^\wedge_p\) with the stated maps from the terms.
\end{proof}

\begin{proposition}\label{prop:continuity}
Suppose that \(M\) is dualizable and is obtained from an object over
\(K\) by scalar extension. For each \(i\), the action of \(G_K\) on
the finite \(\Zp\)-module \(\pi_i\KTCref(M;\Zp)\) is continuous.
\end{proposition}

\begin{proof}
Firstly, we compare the constructions over the scalar extensions of
\(\OK\). We choose \(M_K\) with
\(M=M_K\otimes_KC\). Let \(\mathcal O'\) be one of the following \(\OK\)-algebras: the
rings of integers of finite extensions of \(K\), \(\mathcal O_{\overline
K}\) and \(\OC\). We write \(b_{\mathcal O'}\) for scalar extension
of motives along \(\mathcal O'\to\mathcal O'[1/p]\), \(b_{\mathcal O',*}\)
for its right adjoint, and \(e_{\mathcal O'}\) for scalar extension from
\(\OK\) to \(\mathcal O'\). By the projection formula in
Section~\ref{subsec:motives}, \(b_{\mathcal O',*}b_{\mathcal O'}\)
is tensoring with \(\mathcal U_{\mathcal O'}(\Perf(\mathcal O'[1/p]))\).
We put \(N=b_{\OK,*}M_K\). Then the map
\(N\to N\otimes\mathcal U_{\OK}(\Perf K)\) is an equivalence. Its image
under \(e_{\mathcal O'}\) is the localization unit at \(\mathcal U_{\mathcal O'}(\Perf(\mathcal O'[1/p]))\),
and hence \(e_{\mathcal O'}N\) is \(b_{\mathcal O'}\)-local. By associativity of scalar extension,
\(b_{\mathcal O'}e_{\mathcal O'}N\) is identified with \(M_K\otimes_K\mathcal O'[1/p]\). Thus the adjunction
unit identifies \(e_{\mathcal O'}N\) with \(b_{\mathcal O',*}(M_K\otimes_K\mathcal O'[1/p])\), naturally in
\(\mathcal O'\).

These identifications extend to nuclear presentations. We choose a nuclear
presentation \(\rho(N)=\operatorname*{colim}_aj(N_a)\) over \(\OK\). By
\cite[Lemma~2.2]{MW}, a map \(1\to N_a^\vee\otimes N_{a'}\)
exhibiting the transition as trace-class gives such a map after scalar
extension, using the map
\(e_{\mathcal O'}(N_a^\vee)\to(e_{\mathcal O'}N_a)^\vee\) adjoint to the extended evaluation
pairing. Its evaluation is precisely the scalar extension of the original
transition. The realization of \(\operatorname*{colim}_aj(e_{\mathcal O'}N_a)\) is
\(e_{\mathcal O'}N\) with the extended augmentation. Thus the inverse
to realization on nuclear ind-objects identifies this diagram with
\(\rho(b_{\mathcal O',*}(M_K\otimes_K\mathcal O'[1/p]))\). For
\(\mathcal O'=\OC\) this gives the presentation of \(b^{\OC}M\) and its
\(G_K\)-action by extension from the presentation over \(\OK\).

We turn to the values of \(\THH\) on the terms. Let us prove that the
monoidal structure map for absolute \(\THH\) gives the natural scalar
extension equivalence
\[
 \THH(e_{\mathcal O'}N_a)\simeq\THH(\mathcal O')\otimes_{\THH(\OK)}\THH(N_a)
\]
of the uncompleted values of \(\THH\) on the terms. After restriction to \(\OK\), scalar
extension of a generating motive is tensoring with
\(\mathcal U_{\OK}(\Perf\mathcal O')\). In each cyclic degree, the relative tensor
product over the corresponding smash power of \(H\OK\) gives the cyclic
term of the extended category. Geometric realization commutes with the
relative tensor product, which is computed by its two-sided bar
construction. Since both functors preserve colimits on motives, the
equivalence applies to every term. At \(\OC\), we form
\[
 Y_a=(\THH(\OC;\Zp)^{tC_p})^\wedge_p\otimes_{\THH(\OC;\Zp),\varphi}
 \THH(e_{\OC}N_a;\Zp)
\]
in \(p\)-complete residual circle modules, as in
Lemma~\ref{lem:formal-witt-lift}, and we put \(Z_a=Y_a^{h(S^1/C_p)}\). The
incoming map from \(\THH(e_{\OC}N_a;\Zp)\) uses the coefficient Frobenius
\(\THH(\OC;\Zp)\to(\THH(\OC;\Zp)^{tC_p})^\wedge_p\), and its linearized map
to the value of \(\TP\) on \(e_{\OC}N_a\) uses the cyclotomic Frobenius of
\(\THH(e_{\OC}N_a)\). For each augmented transition and each coefficient
map \(\mathcal O'\to\OC\), the square of absolute cyclotomic Frobenius maps commutes,
with the induced Tate map on targets. The same square for \(\THH\) of
the coefficients makes this square compatible with extension along the
coefficient Frobenius. Taking \(S^1/C_p\)-homotopy fixed points and
applying Lemma~\ref{lem:formal-witt-lift} identifies the resulting maps
from \(Z_a\) with the maps to \(\TPref(M;\Zp)[1/q]^\wedge_p\).

Secondly, we descend to finite extensions of \(K\). By density and the
valuation, we have \(\mathcal O_{\overline K}/p^n\simeq\OC/p^n\), and the
absolute cyclic bar construction preserves this equivalence after
reduction modulo \(p^n\). Thus we have
\(\THH(\mathcal O_{\overline K})/p^n\simeq\THH(\OC;\Zp)/p^n\), and the above
equivalence for the terms gives
\(\THH(e_{\mathcal O_{\overline K}}N_a)/p^n\simeq\THH(e_{\OC}N_a)/p^n\). By
the cyclic bar construction and the same equivalence for the terms,
the uncompleted \(\THH\) of \(\mathcal O_{\overline K}\) and of
\(e_{\mathcal O_{\overline K}}N_a\) is obtained by taking filtered colimits
over the rings of integers of finite extensions.

Let us prove that every homotopy class of
\(\Gamma(\mathbf{CP}^{N-1},Y_a/p^n)\) comes from a finite extension and has
an open stabilizer. We identify \(S^1\simeq S^1/C_p\) via the quotient
identification, and we restrict to \(\mathbf{CP}^{N-1}\). The action of the
degree-two class \(u\in\pi_2\THH(\OC;\Zp)^{hS^1}\) on \(\THH(\OC;\Zp)/p^n\)
is a module map in circle local systems on \(\mathbf{CP}^{N-1}\). Since
\(\THH(\OC;\Zp)/p^n\) is the cofiber of \(p^n\) on \(\THH(\OC;\Zp)\), the
mapping spectrum out of it in these local systems is the fibre of \(p^n\) on
a shifted section spectrum. By induction
on the finitely many cells, sections on \(\mathbf{CP}^{N-1}\) commute with filtered
colimits. Thus the class of this map has a representative over
\(\mathcal O_{K'}\) for some finite Galois extension \(K'/K\), as a map from
\(\Sigma^2\THH(\mathcal O_{K'})/p^n\) to \(\THH(\mathcal O_{K'})/p^n\). We tensor this
representative with the uncompleted value of \(\THH\) on the term at each
finite extension
containing \(K'\), and we take the telescope. After passing to
\(\mathcal O_{\overline K}\), the coefficient Frobenius map into
\((\THH(\OC;\Zp)^{tC_p})^\wedge_p\) compares this telescope with the
telescope of its induced action on \(Y_a/p^n\). Since the chosen
representative is over \(\mathcal O_{K'}\), both the descended action and
the comparison are \(G_{K'}\)-equivariant. At a point of
\(\mathbf{CP}^{N-1}\), its action agrees up to homotopy with multiplication
by the image of \(u\). The coefficient Frobenius identifies
\((\THH(\OC;\Zp)^{tC_p})^\wedge_p\) at that point with the completed
localization of \(\THH(\OC;\Zp)\) at this image. Hence the comparison of
telescopes is an equivalence, and the map from \(Y_a/p^n\) to its
telescope is also an equivalence. Here we use that equivalences of local
systems are detected at a point, and that equivariant equivalences are
detected on underlying objects. Applying sections on \(\mathbf{CP}^{N-1}\), we identify
\(\Gamma(\mathbf{CP}^{N-1},Y_a/p^n)\) equivariantly with a filtered colimit
of section spectra of the descended telescopes. Thus every homotopy class
comes from a finite extension and has an open stabilizer.

The restriction map
\[
 \pi_i(Z_a/p^n)\longrightarrow\pi_i\Gamma(\mathbf{CP}^{N-1},Y_a/p^n)
\]
has kernel \(\xi_1^N\pi_i(Z_a/p^n)\). Indeed, we tensor the Thom
trivialization of the weight-one line of
Lemma~\ref{lem:euler-classes} \(N\) times. The sphere of \(N\) copies of
the line is free with quotient \(\mathbf{CP}^{N-1}\). Applying equivariant
maps into \(Y_a/p^n\) to its sphere sequence identifies the restriction
with the cofiber of multiplication by the \(N\)-th power of the Euler
class. This class is a unit times \(\xi_1\sigma^{-1}\), and \(\sigma\) is
invertible. The restriction map itself is equivariant, since it is
induced by the inclusion of the skeleton.

Thirdly, we prove that the orbit maps on
\(\pi_i(\TPref(M;\Zp)[1/q]^\wedge_p/p^n)\) are continuous. Let
\(\mathbf 1\) be the unit of \(\mathcal E_{\xi_1}\).

We apply Lemma~\ref{lem:moore-objects} to the dualizable object \(X_{\varphi}(M)\)
of Lemma~\ref{lem:formal-witt-lift}. Then \(X_{\varphi}(M)/p^n\) lies in the thick
subcategory generated by \(\mathbf 1\), on which evaluation by
\(\map(\mathbf 1,-)\) is fully faithful. Indeed, this is the adjunction for
\(\map(\mathbf 1,-)\) for a free source, and finite cofibers, shifts and
retracts give it on the thick subcategory. Since
\(\pi_*\map(\mathbf 1,\mathbf 1)=W(C^\flat)[\sigma^{\pm1}]\) and \(W(C^\flat)\)
is a discrete valuation ring, in each parity the homotopy of
\(\map(\mathbf 1,X_{\varphi}(M)/p^n)\) is a finite direct sum of cyclic
\(W(C^\flat)\)-modules \(W(C^\flat)/p^{b_j}\). We choose a generator of each
summand. By the long exact sequence of maps out of the cofiber
\(\mathbf 1/p^{b_j}\) of \(p^{b_j}\), these generators lift to maps from
shifts of \(\mathbf 1/p^{b_j}\). By evaluation and periodicity, their finite
sum is an equivalence. Each summand comes from the corresponding shift of
\(\TP(\OC;\Zp)/p^{b_j}\) before formal localization and is internally
\(p\)-complete. By \eqref{eq:torsion-maps}, maps from
\(j_{\xi_1}(Z_a/p^n)\) can be computed before internal completion.
For the map from a fixed term, we choose a representative of each
component by clearing a power of \(\xi_1\). Taking the largest of these
exponents gives one denominator \(\xi_1^d\) for all the components.
Thus the image of this term in degree \(i\) is contained in
\(\xi_1^{-d}\sum_j\Ainf x_j\), where the \(x_j\) are the chosen
generators in degree \(i\), using periodicity. The exponent \(d\) can
depend on the term and on \(n\).
Modulo \(p^{2n}\), the sets \(\xi_1^N\Ainf\) tend uniformly to
zero for the topology given by the Witt coordinates; indeed, writing
\(\xi_1=[\overline{\xi_1}]+p\eta\) with \(\eta\in\Ainf\), the binomial expansion leaves a factor of
\([\overline{\xi_1}]^{N-2n+1}\) for \(N\geq 2n-1\).
We give \(\pi_i(\TPref(M;\Zp)[1/q]^\wedge_p/p^n)\) the topology defined by finitely many Witt coordinates in its
cyclic summands, so multiplication by any fixed coefficient is
continuous. Every class in this module comes from a term after a power of
\(\xi_1\) is inverted, by Lemma~\ref{lem:formal-witt-lift}.
Moreover, for every \(x\in\Ainf\), the map \(G_K\to\Ainf\) given by
\(g\mapsto g(x)\) is continuous for the topology given by the Witt
coordinates. Indeed, \(G_K\) acts on each Witt coordinate through
\(\OC^\flat=\lim_{y\mapsto y^p}\OC/p\), and every element of \(\OC/p\) is
fixed by an open subgroup of \(G_K\). This gives continuity for the
valuation topology of the tilt. The finite Witt-coordinate formulas
for multiplication and inversion then give continuity of the orbit
of \(\xi_1^{-k}\) in \(W(C^\flat)/p^{2n}\).

We now combine these estimates. For \(x\in\pi_i(\TPref(M;\Zp)[1/q]^\wedge_p/p^n)\),
write \(x=\xi_1^{-k}\bar y\),
where \(\bar y\) is the image of a class \(y\in\pi_i(Z_a/p^n)\) for some term
\(a\) and some \(k\geq0\). Given a neighbourhood of zero, choose a
neighbourhood \(U\) whose sum with itself is contained in it. By the
above estimate, we can
choose \(N\) such that \(\xi_1^{N-d-k}\sum_j\Ainf x_j\) is contained in
\(U\). This \(\Ainf\)-module contains \(\xi_1^{-k}\) times the image of
\(\xi_1^N\pi_i(Z_a/p^n)\). By the previous two steps,
the restriction of \(y\) to \(\mathbf{CP}^{N-1}\) has an open stabilizer
\(H\subset G_K\), and the kernel of the restriction is
\(\xi_1^N\pi_i(Z_a/p^n)\). Since the restriction is equivariant, we have
\(h(y)-y\in\xi_1^N\pi_i(Z_a/p^n)\) for every \(h\in H\). Since \(h(\xi_1)\)
is a unit multiple of \(\xi_1\), we have
\[
 h(x)-x=h(\xi_1^{-k})\bigl(h(\bar y)-\bar y\bigr)
 +\bigl(h(\xi_1^{-k})-\xi_1^{-k}\bigr)\bar y,
\]
where the first term lies in \(U\). Since the orbit map of the scalar
\(\xi_1^{-k}\) is continuous, the second term lies in \(U\) for all \(h\)
in an open subgroup of \(H\). Thus the orbit map of \(x\) is continuous
at the identity, and hence everywhere, since each semilinear
automorphism acts continuously in the finite Witt coordinates.

Finally, we pass to the Frobenius-fixed classes. By Lemma~\ref{lem:lang}, the
Frobenius-fixed subgroup of each of these modules is finite, and hence it
is discrete for its induced Hausdorff topology. By the previous step, the
orbit map of each element of this subgroup is a continuous map to a
discrete space, and hence each element has an open stabilizer. By the
surjectivity of \(1-\Psi\) in the adjacent degree, this subgroup is
identified with \(\pi_i(\KTCref(M;\Zp)/p^n)\). By the exact sequence
\[
 \begin{aligned}
 0\to\pi_i\KTCref(M;\Zp)/p^n&\to\pi_i(\KTCref(M;\Zp)/p^n)\\
 &\to\pi_{i-1}\KTCref(M;\Zp)[p^n]\to0,
 \end{aligned}
\]
the group \(\pi_i\KTCref(M;\Zp)/p^n\) embeds equivariantly in this finite
group.
Thus every element of \(\pi_i\KTCref(M;\Zp)/p^n\) has an open stabilizer
for every \(n\). Since \(\pi_i\KTCref(M;\Zp)\) is a finite \(\Zp\)-module,
it is the inverse limit of these quotients, and we obtain the claim.
\end{proof}

\subsection{The \texorpdfstring{\((\varphi,\Gamma_K)\)}{(phi,Gamma)}-module}
\label{subsec:phi-gamma}
For Theorem~\ref{thm:derham}~(4), we compare the periodic term over the
extended Robba ring with the \'etale \((\varphi,\Gamma_K)\)-module of the
representation.

\begin{theorem}\label{thm:phi-gamma}
Let \(K_{\mathrm{cyc}}=\bigcup_nK(\mu_{p^n})\),
\(H_K=\Gal(\overline K/K_{\mathrm{cyc}})\) and \(\Gamma_K=G_K/H_K\). For a
smooth proper \(K\)-linear category \(\mathcal T\), taking
\(H_K\)-invariants of \(\pi_i\TPref(\mathcal T_C;\Zp)_{\Rob}\), with the
Frobenius of \eqref{eq:annular-frobenius}, and then cyclotomic
deperfection gives a finite projective \'etale
\((\varphi,\Gamma_K)\)-module over the cyclotomic Robba ring, with
invertible linearized Frobenius and continuous \(\Gamma_K\)-action. It is
canonically isomorphic to
\(D^\dagger_{\mathrm{rig}}(\pi_i\KTCref(\mathcal T_C;\Zp)[1/p])\).
\end{theorem}

\begin{proof}
We put \(V=\pi_i\KTCref(\mathcal T_C;\Zp)[1/p]\). By
\eqref{eq:annular-frobenius}, we have a \(G_K\)-equivariant isomorphism
\(\pi_i\TPref(\mathcal T_C;\Zp)_{\Rob}\simeq\Rob\otimes_{\Qp}V\), under
which the Frobenius corresponds to \(\varphi\otimes1\). Thus the
\(H_K\)-invariants are \((\Rob\otimes_{\Qp}V)^{H_K}\).

The field \(\widehat{K_{\mathrm{cyc}}}\) is perfectoid
\cite[Example~2.2 and Theorem~2.4]{KedlayaPottharst}. Its algebraic
closure in \(C\) is \(\widehat{K_{\mathrm{cyc}}}\,\overline K\).
Indeed, for \(\alpha\in C\) algebraic over \(\widehat{K_{\mathrm{cyc}}}\),
choose \(\beta\in\overline K\) closer to \(\alpha\) than any of its
distinct conjugates over this field. Every automorphism over
\(\widehat{K_{\mathrm{cyc}}}\) fixing \(\beta\) is an isometry and hence
fixes \(\alpha\). Thus \(\alpha\in\widehat{K_{\mathrm{cyc}}}(\beta)\).
In particular, \(C\) is the completion of this algebraic closure.
Restriction to \(\overline K\) gives an injection
\(G_{\widehat{K_{\mathrm{cyc}}}}\to H_K\). Conversely, each element
of \(H_K\) preserves the valuation and extends to \(C\), fixing
\(\widehat{K_{\mathrm{cyc}}}\). Thus restriction is a continuous
isomorphism \(G_{\widehat{K_{\mathrm{cyc}}}}\simeq H_K\).
The ring \(\Rob\) is
\(\widetilde{\mathcal R}_{C,\Qp}\) of
\cite[Definition~2.5]{KedlayaPottharst}. In Berger's notation it is
\(\widetilde B^\dagger_{\mathrm{rig}}\). Indeed, by
\cite[Lemma~2.7]{Berger}, the valuations on a closed interval
\([a,b]\) are given on Witt expansions by the integer parts of
\(\inf_j(j+\frac{p-1}{p\alpha}v_E(x_j))\) for \(\alpha\in[a,b]\),
where \(v_E\) is Berger's tilt valuation. The corresponding interval
of Gauss exponents is \([ (p-1)/(pb),(p-1)/(pa)]\). Taking integer
parts gives the same topology. The interval completions thus agree
under the identity on Witt coefficients, and the interval limits and
colimits agree with their Frobenius and Galois actions.
On each closed interval, taking endomorphisms of the unit in
\cite[Lemma~2.6]{KedlayaPottharst} gives the fixed-ring equality for
\(C/\widehat{K_{\mathrm{cyc}}}\). Invariants commute with inverse limits and with the union
over the outer endpoint, since the interval restriction maps are
injective \cite[Corollary~4.6]{KedlayaNoetherian}. It follows that
\(\Rob^{H_K}=\widetilde{\mathcal R}_{\widehat{K_{\mathrm{cyc}}},\Qp}\).

By Proposition~\ref{prop:continuity}, \(V\) is continuous. The
multiplication isomorphism
\[
 B^\dagger\otimes_{B_K^\dagger}D^\dagger_K(V)
 \xrightarrow{\ \sim\ } B^\dagger\otimes_{\Qp}V
\]
of \cite[Theorem~1.3 and proof of Proposition~3.17]{Berger} extends
to \(\Rob\). In a basis of \(D^\dagger_K(V)\) over \(B_K^\dagger\),
taking \(H_K\)-invariants amounts to taking invariants of the scalar
coordinates. Hence multiplication gives a canonical isomorphism
\[
 \widetilde{\mathcal R}_{\widehat{K_{\mathrm{cyc}}},\Qp}
 \otimes_{B^\dagger_{\mathrm{rig},K}}D^\dagger_{\mathrm{rig}}(V)
 \xrightarrow{\ \sim\ }(\Rob\otimes_{\Qp}V)^{H_K}
\]
with Frobenius and \(\Gamma_K\)-action.

We identify the coefficient embedding in this isomorphism with
the one in \cite[Definition~4.3]{KedlayaPottharst}. For \(K=K_0=W(k)[1/p]\)
both embeddings send the cyclotomic parameter to \([\epsilon]-1\)
\cite[\S1.1 and Proposition~2.31]{Berger}. The preceding comparison
for \(K_0\) and Theorem~4.4 of \cite{KedlayaPottharst} identify
the two functors on representations of \(G_{K_0}\). Apply this to the
algebra of functions on \(G_{K_0}/G_K\), which gives the coefficients
for \(K\) in \cite[Definition~1.6]{KedlayaPottharst}. On the orbit of
the identity coset under \(H_{K_0}\), an invariant function with
coefficients in \(B^\dagger\) is determined by its value at the
identity coset, which belongs to \((B^\dagger)^{H_K}=B_K^\dagger\).
After Robba extension this component is \(B^\dagger_{\mathrm{rig},K}\)
\cite[Lemma~3.13]{Berger}. The same evaluation on the perfected
coefficients selects the component \(\widetilde{\mathcal R}_{\widehat{K_{\mathrm{cyc}}},\Qp}\),
with stabilizer \(\Gamma_K\) in \cite[Remarks~1.9 and~4.2]{KedlayaPottharst}.
Evaluation commutes with scalar extension, so these are the
coefficient rings and the embedding of the comparison.

By \cite[Theorem~4.4]{KedlayaPottharst}, cyclotomic deperfection
is inverse to this extension of scalars and thus gives
\(D^\dagger_{\mathrm{rig}}(V)\). The module is finite projective with
invertible linearized Frobenius and continuous \(\Gamma_K\)-action,
and is \'etale by \cite[Theorem~4.6]{KedlayaPottharst}.
\end{proof}

\subsection{Proof of the de Rham comparison}
\label{subsec:proof-derham}
We now combine the results above and prove Theorem~\ref{thm:derham}.

\begin{proof}[Proof of Theorem~\ref{thm:derham}]
Let \(M=\mathcal U_C(\mathcal T_C)\), which is dualizable, and we write
\(L_i=\pi_i\KTCref(M;\Zp)\) and \(V_i=L_i[1/p]\). By
\eqref{eq:fixed-lattice} and Proposition~\ref{prop:continuity},
\(L_i\) is finite over \(\Zp\) with continuous action, and its quotient
by torsion is a \(G_K\)-stable lattice in \(V_i\). Naturality gives
claim (1). Claim (4) is
Theorem~\ref{thm:phi-gamma}.

Let us prove (2). We first construct the comparison map. Consider
the ordinary realizations of \(T_r\TC^-\) and \(T_r\TP\) on the nuclear
presentation of \(b^{\OC}M\). Their filtered colimits over \(r\) are the
bounded terms. If \(\theta_a(q)^r\mid p\), then for every \(n\),
Proposition~\ref{prop:one-sided}~(2) identifies their reductions
modulo \(\xi_a^n\), after inverting \(p\), with the corresponding
reductions of
\[
 \TCmref(M;\Zp)^\wedge_{\xi_a,\mathbf Q}
 \quad\text{and}\quad
 \TPref(M;\Zp)^\wedge_{\xi_a,\mathbf Q},
\]
respectively. Indeed, the equivalence induced by the constants holds on
each term, cofibers commute with realization, and completion preserves
these cofibers. Passing to the limit in \(n\) gives specialization maps
from the two realizations with \(p\) inverted to these completions.
The maps on constants commute with radius
changes when both radii satisfy the divisibility condition. They
commute with \(\can\), which preserves \(r\) and \(\xi_a\), and with
\(\varphi\), which sends \((r,\xi_a)\) to \((pr,\xi_{a+1})\).
The divisibility condition is preserved because
\(\theta_{a+1}(q)^{pr}=\theta_a(q)^r\). They also commute with \(G_K\),
since each ideal \((\xi_a)\) is stable and \(g(U_r)=a_g^{-r}U_r\) for
\(g(q)=a_gq\), so the constants maps are equivariant.

Let \(x\in V_i\). We take its fixed class in the bounded periodic term
by \eqref{eq:fixed-lattice}, and take its preimage under
\(\can^\dagger\) in the bounded negative term. We represent both classes
at a common finite radius. Their canonical and Frobenius images agree
in the filtered colimit, so we may enlarge the radius to \(r\) so that
the canonical equality holds at \(r\) and the Frobenius equality at
\(pr\). For all sufficiently large \(a\), \(\theta_a(q)^r\mid p\), and
we specialize the periodic representative to a class
\[
 x_a\in\pi_i\bigl(\TPref(M;\Zp)^\wedge_{\xi_a,\mathbf Q}\bigr).
\]
The two equalities give
\[
 \varphi_{a+1}\can_a^{-1}(x_a)=x_{a+1}
\]
for large \(a\). Any other representatives agree with the chosen ones
at a common later radius, so they give the same \(x_a\) for all
sufficiently large \(a\). Proposition~\ref{prop:divisor-transport} gives
a unique class \(x_1\) in the corresponding group for \(a=1\)
mapping to these classes by the successive
isomorphisms \(\varphi_{b+1}\can_b^{-1}\) for \(1\leq b<a\). These
isomorphisms are \(\BdR^+\)-linear in the respective coordinates
\(\varphi^{-b}\) and \(\varphi^{-b-1}\). Choosing a common radius for
each finite set of representatives verifies that \(x\mapsto x_1\) is
linear, natural and equivariant.
Extending scalars, we obtain a natural \(G_K\)-equivariant map
\[
 V_i\otimes_{\Qp}\BdR^+\longrightarrow
 \pi_i\bigl(\TPref(M;\Zp)^\wedge_{\xi_1,\mathbf Q}\bigr).
\]
To see that this map is an isomorphism, we lift \(\Qp\)-bases of
\(V_i\) and \(V_{i+1}\) to \(X_r(M)[1/p]\) at a common \(r\geq r_0(M)\).
Let \(Q_r\) be the cofiber of the resulting map from the finite sum of
shifts of \(S_r[1/p]\). By Theorem~\ref{thm:perfection}~(1), \(Q_r\)
is perfect and its scalar extension at every later radius is the
cofiber of the corresponding map there. Its filtered colimit vanishes
by \eqref{eq:fixed-lattice} and two-periodicity. Since mapping from
\(Q_r\) commutes with this filtered colimit, the identity becomes zero
at some finite radius \(s\geq r\). By scalar-extension adjunction this
is the identity of the extended cofiber. Thus the map from the shifted
free modules is already an equivalence at \(s\).
For all sufficiently large \(a\), \(s\) satisfies the divisibility
condition. Theorem~\ref{thm:perfection}~(3) identifies completion at
\(\xi_a\) with \(\TPref(M;\Zp)^\wedge_{\xi_a,\mathbf Q}\). Its comparison agrees with specialization
above, since both maps on the projector are induced by the same
maps on constants on the nuclear presentation. Hence the images give
bases at \(\xi_a\), and the inverses of \(\varphi_{b+1}\can_b^{-1}\)
give bases at \(\xi_1\).

By Proposition~\ref{prop:first-divisor}, the image of
\(V_i\otimes_{\Qp}\BdR^+\) is the lattice
\[
 \Lambda_i=\sum_jt^{-j}(\mathrm{Fil}^j\HP_i\otimes_K\BdR^+).
\]
Inverting \(t\) gives the \(\BdR\)-isomorphism. Since the action on the
right is on the coefficient, \(\BdR^{G_K}=K\)
\cite[Theorem~4.4.13]{BrinonConrad} identifies \(D_{\mathrm{dR}}(V_i)\)
with \(\HP_i(\mathcal T/K)\).
In a \(K\)-basis \((e_\ell)\) adapted to \(\mathrm{Fil}^\bullet\), let \(w_\ell\)
be the largest index with \(e_\ell\in \mathrm{Fil}^{w_\ell}\). Then
\[
 \begin{aligned}
 \HP_i(\mathcal T/K)\cap t^j\Lambda_i
 &=\HP_i(\mathcal T/K)\cap\bigoplus_\ell t^{j-w_\ell}\BdR^+ e_\ell\\
 &=\bigoplus_{w_\ell\geq j}K e_\ell=\mathrm{Fil}^j\HP_i(\mathcal T/K),
 \end{aligned}
\]
because every nonzero scalar in \(K\) has \(t\)-adic order zero. This
gives the filtered identification in (2).

Finally, we prove (3). In the periodic coefficient of the point, the Bott
element is \(\beta=\mu\sigma\). It is fixed by \(\varphi^\dagger
(\can^\dagger)^{-1}\), and \(G_K\) acts on it by the cyclotomic
character. Since \(\mu\) is a unit in \(A_q^\dagger\) by
Lemma~\ref{lem:bounded-rings}, \(\beta^m\) is a fixed basis in degree
\(2m\) for every \(m\in\mathbf Z\). Equation~\eqref{eq:fixed-lattice}
therefore gives \(L_{2m}=\Zp\beta^m\) and \(L_{2m+1}=0\). In
Proposition~\ref{prop:first-divisor}, it corresponds to \(t\tau^{-1}\). For
\(\Perf(K)\), we have \(\HP_{2m}=K\tau^{-m}\), and \(\mathrm{Fil}^j\HP_{2m}\neq
\mathrm{Fil}^{j+1}\HP_{2m}\) only for \(j=-m\).
Thus the lattice is \(t^m\BdR^+\tau^{-m}\), the odd groups vanish, and we
obtain (3).
\end{proof}

\subsection{The noncommutative Hodge--Tate decomposition}
\label{subsec:hodge-tate}
Reducing the comparison of \(\BdR^+\)-lattices modulo \(t\), we obtain the noncommutative
Hodge--Tate decomposition. We also record its consequences for potential
semistability and local factors.

\begin{theorem}[Noncommutative Hodge--Tate decomposition]
\label{thm:hodge-tate}
Let \(\mathcal T\) be a small idempotent-complete smooth proper
\(K\)-linear stable category. There is a natural \(G_K\)-equivariant
isomorphism
\[
 \pi_i\KTCref(\mathcal T_C;\Zp)[1/p]\otimes_{\Qp}C\simeq
 \bigoplus_{j\in\mathbf Z}\HH_{i+2j}(\mathcal T/K)\otimes_KC(-j).
\]
In particular the Hodge--Tate weight \(j\) occurs in
\(\pi_i\KTCref(\mathcal T_C;\Zp)[1/p]\) with multiplicity
\(\dim_K\HH_{i+2j}(\mathcal T/K)\), where \(C(1)\) has weight \(-1\).
\end{theorem}

\begin{proof}
Let \(I=\ker(\BdR^+\to C)=t\BdR^+\), and let
\[
 \Lambda_i=\sum_j\mathrm{Fil}^j\HP_i(\mathcal T/K)\otimes_KI^{-j}
\]
be the image of \(\pi_i\KTCref(\mathcal T_C;\Zp)[1/p]\otimes_{\Qp}\BdR^+\)
under Theorem~\ref{thm:derham}~(2). Multiplication gives a map
\[
 \bigoplus_j\gr^j_{\mathrm{Fil}}\HP_i(\mathcal T/K)\otimes_K(I^{-j}/I^{1-j})
 \longrightarrow\Lambda_i/I\Lambda_i.
\]
This map is well defined, since
\(\mathrm{Fil}^{j+1}\HP_i(\mathcal T/K)\otimes I^{-j}\) and
\(\mathrm{Fil}^j\HP_i(\mathcal T/K)\otimes I^{1-j}\) map into \(I\Lambda_i\). In a basis
adapted to the finite filtration, each basis vector with largest
filtration index \(j\) contributes \(I^{-j}/I^{1-j}\) on both sides,
and hence the map is an isomorphism. The map is equivariant, since it
is given by multiplication. In the quotient \(I^{-j}/I^{1-j}\),
the class of \(t^{-j}\) transforms by \(\chi^{-j}\), so the quotient
is \(C(-j)\). Also
\(\gr^j_{\mathrm{Fil}}\HP_i(\mathcal T/K)\simeq\HH_{i+2j}(\mathcal T/K)\) by
Proposition~\ref{prop:hodge-graded}. Reducing the comparison of
\(\BdR^+\)-lattices of Theorem~\ref{thm:derham} modulo \(I\), we obtain
the claim.
\end{proof}

\begin{example}\label{ex:hodge-tate}
By the Hochschild--Kostant--Rosenberg theorem \cite{HKR1962}, for an
elliptic curve \(E\) over \(K\),
\(\HH_{\pm1}(E)\) and \(\HH_0(E)\) have dimensions \(1\) and \(2\), and
\(\pi_1\KTCref(\Perf(E)_C;\Zp)[1/p]\) has Hodge--Tate weights \(0\) and
\(-1\), as \(V_pE\) does. For a cubic fourfold the Hodge decomposition
gives one-dimensional \(\HH_{\pm2}\) and \(\dim\HH_0=25\): the
middle diagonal Hodge number is \(21\), and the four other diagonal
entries are \(1\). The three exceptional terms in the standard
semiorthogonal decomposition contribute one copy of \(K\) each
in degree zero. Thus its Kuznetsov component has one-dimensional
\(\HH_{\pm2}\) and \(22\)-dimensional \(\HH_0\)
\cite[\S4.1]{FuVialCubic}. These are also the Hochschild dimensions
of a K3 surface by HKR. In both cases the degree-zero representation
has dimension \(24\), with weights \(-1,0,1\) of multiplicities
\(1,22,1\), respectively.
\end{example}

By Berger's \(p\)-adic monodromy theorem \cite[Th\'eor\`eme~0.7 and Corollaire~5.22]{Berger},
which is proved for any perfect residue field \(k\), every de Rham
representation of \(G_K\) is potentially semistable. For the Weil--Deligne
representations and local factors below, we assume that \(k\) has
cardinality \(p^f\).
Theorem~\ref{thm:derham} gives:

\begin{corollary}\label{cor:pst}
For every \(i\) the representation
\(\pi_i\KTCref(\mathcal T_C;\Zp)[1/p]\) is potentially semistable. If
moreover \(k\) is finite, a smooth proper \(K\)-linear category has a
Weil--Deligne representation and a local factor
\[
 P_K(\mathcal T,i;X)=\det\bigl(1-Xr(\mathrm{Fr})\bigm|
 (\ker N)^{I_K}\bigr)
\]
attached to each \(\pi_i\KTCref(\mathcal T_C;\Zp)[1/p]\). Here
\(\mathrm{Fr}\) is a lift of geometric Frobenius and
\(r(g)=\varphi^{-a(g)}g\) is the linear Weil action on \(D_{\mathrm{pst}}\),
where \(a(g)=f\deg(g)\) and \(g\) acts on \(\overline k\) by the
\(\deg(g)\)-th power of arithmetic Frobenius. These are invariant under exact
\(K\)-linear equivalences, and \(P_K(\mathcal T,i+2;X)=P_K(\mathcal
T,i;p^{-f}X)\).
\end{corollary}

\begin{proof}
The first assertion follows from Theorem~\ref{thm:derham} and Berger's
theorem. Suppose \(k=\mathbf F_{p^f}\), and write \(V\) for the
representation in degree \(i\). Let \(K'/K\) be a finite Galois extension
over which \(V\) is semistable, let \(k_{K'}\) be its residue field, and put
\(K'_0=W(k_{K'})[1/p]\). The semistable comparison gives
\[
 D_{\mathrm{pst}}(V)=\Qp^{\mathrm{nr}}\otimes_{K'_0}
             (B_{\mathrm{st}}\otimes_{\Qp}V)^{G_{K'}},
\]
where \(\Qp^{\mathrm{nr}}\) is the algebraic maximal unramified
extension. Indeed, for \(D_{K'}=(B_{\mathrm{st}}\otimes_{\Qp}V)^{G_{K'}}\)
the semistable comparison
\(B_{\mathrm{st}}\otimes_{K'_0}D_{K'}\simeq B_{\mathrm{st}}\otimes_{\Qp}V\)
is \(G_{K'}\)-equivariant \cite[\S9.2]{BrinonConrad}. For a finite
extension \(K''/K'\), taking \(G_{K''}\)-invariants and using
\(B_{\mathrm{st}}^{G_{K''}}=K''_0\) \cite[Theorem~9.2.10]{BrinonConrad}
gives \(K''_0\otimes_{K'_0}D_{K'}\). Taking the union over \(K''\) gives
the displayed formula. The actions of \(G_K\), \(\varphi\) and \(N\) on the resulting
union satisfy \(g\varphi=\varphi g\), \(gN=Ng\) and \(N\varphi=p\varphi N\).
The operator \(N\) is nilpotent, since it acts locally nilpotently
on the polynomial variable of \(B_{\mathrm{st}}\) and the period
space is finite dimensional. For \(g\in W_K\), the action on the
coefficient field is the \(a(g)\)-th power of the Witt Frobenius.
Thus \(r(g)=\varphi^{-a(g)}g\) is linear and satisfies
\(r(g)Nr(g)^{-1}=p^{a(g)}N\), with inertia acting through a finite
quotient since \(I_K\cap G_{K'}\) acts trivially.

On \((\ker N)^{I_K}\) the action of geometric Frobenius is independent
of the lift. This space is stable under the bijective semilinear
operator \(\varphi\), which commutes with \(r(\mathrm{Fr})\). Its
linearization therefore identifies the Witt Frobenius twist of
\(r(\mathrm{Fr})\) with \(r(\mathrm{Fr})\) itself. Hence the coefficients
of \(P_K(\mathcal T,i;X)\) are fixed by the Witt Frobenius and belong
to \(\Qp\). All these constructions are natural under exact \(K\)-linear
equivalences.

Next, we prove the shift formula. In both terms of the fibre in
Proposition~\ref{prop:K1-fibre} the coefficient Bott element is
invertible and transforms by the cyclotomic character. Its
multiplication commutes with both arrows, and hence identifies the
shift by two with the integral Tate twist on the homotopy of the
fibre. After inverting \(p\), this gives \(V_{i+2}\simeq V_i(1)\).
For a cyclotomic basis vector \(e\), the period \(t^{-1}e\) of
\(\Qp(1)\) is invariant, killed by \(N\), and has Frobenius multiplier
\(p^{-1}\). Thus the twist multiplies the geometric Frobenius on
\((\ker N)^{I_K}\) by \(p^{-f}\), and we obtain the claim.
\end{proof}

Corollary~\ref{cor:pst} allows us to attach an \(L\)-function to a smooth
proper category over a number field. Let \(F\) be a number field, and let
\(\mathcal T\) be a small idempotent-complete smooth proper \(F\)-linear
stable category. For a finite place \(v\) of \(F\), we write \(F_v\) for the
completion of \(F\) at \(v\), \(\ell_v\) for the residue characteristic of
\(v\), and \(\mathrm Nv=\ell_v^{f_v}\) for the order of the residue field of
\(v\). The base change \(\mathcal T_{F_v}\) is a smooth proper
\(F_v\)-linear category. Applying Corollary~\ref{cor:pst} with
\(p=\ell_v\) and \(K=F_v\), we obtain for each \(i\in\mathbf Z\) a
polynomial
\[
 P_v(\mathcal T,i;X)=P_{F_v}(\mathcal T_{F_v},i;X)\in\mathbf Q_{\ell_v}[X].
\]
We fix a field embedding \(\iota_\ell\colon\mathbf Q_\ell\to\mathbf C\) for
each prime \(\ell\).

\begin{definition}\label{def:L-function}
For \(i\in\mathbf Z\), we define the \(L\)-function of \(\mathcal T\) in
degree \(i\) as the Euler product
\[
 L(\mathcal T,i;s)=
 \prod_v\bigl(\iota_{\ell_v}P_v(\mathcal T,i;(\mathrm Nv)^{-s})\bigr)^{-1},
\]
where \(v\) runs over the finite places of \(F\), and
\(\iota_{\ell_v}P_v\) denotes the polynomial obtained by applying
\(\iota_{\ell_v}\) to the coefficients of \(P_v\).
\end{definition}

We regard \(L(\mathcal T,i;s)\) as a formal Euler product, and we do not
discuss its convergence in this paper. A priori, it depends on the choice of
the embeddings \(\iota_\ell\).

\begin{proposition}\label{prop:L-function}
Let \(F\) and \(\mathcal T\) be as above.
\begin{enumerate}
\item The \(L\)-function \(L(\mathcal T,i;s)\) is invariant under exact
\(F\)-linear equivalences.
\item We have \(L(\mathcal T,i+2;s)=L(\mathcal T,i;s+1)\).
\item Let \(v\) be a finite place of \(F\), and put \(p=\ell_v\) and
\(K=F_v\). Suppose that \(\mathcal T_K\) has a smooth proper model
\(\mathcal T_0\) over \(\OK\). Then
\[
 P_v(\mathcal T,i;X)=\det\bigl(1-X\varphi^f\bigm|
 \pi_i\TP(\mathcal T_{0,k};\Zp)[1/p]\bigr),
\]
where \(\varphi\) is the Frobenius of \(\pi_i\TP(\mathcal T_{0,k};\Zp)[1/p]\)
which corresponds to the Frobenius of \(D_{\mathrm{crys}}\) in
Theorem~\ref{thm:generic-independence}.
\end{enumerate}
\end{proposition}

\begin{proof}
Firstly, an exact \(F\)-linear equivalence induces an exact
\(F_v\)-linear equivalence after base change to \(F_v\). Hence (1) follows
from Corollary~\ref{cor:pst}. Next, by Corollary~\ref{cor:pst}, we have
\(P_v(\mathcal T,i+2;X)=P_v(\mathcal T,i;(\mathrm Nv)^{-1}X)\). Substituting
\(X=(\mathrm Nv)^{-s}\), we obtain (2). Finally, we prove (3). Let
\(V=\pi_i\KTCref(\mathcal T_C;\Zp)[1/p]\). By
Theorem~\ref{thm:generic-independence}, the representation \(V\) is
crystalline with \(D_{\mathrm{crys}}(V)\simeq\pi_i\TP(\mathcal
T_{0,k};\Zp)[1/p]\). Thus we have \(N=0\) and
\(D_{\mathrm{pst}}(V)=\Qp^{\mathrm{nr}}\otimes_{K_0}D_{\mathrm{crys}}(V)\),
on which the inertia group \(I_K\) acts trivially. Since a geometric
Frobenius \(\mathrm{Fr}\) satisfies \(a(\mathrm{Fr})=-f\), the linear
action \(r(\mathrm{Fr})\) is given by \(\varphi^f\) on
\(D_{\mathrm{crys}}(V)\). Hence we obtain (3).
\end{proof}

When \(F=\mathbf Q\) and \(\mathcal T\) has a smooth proper model at every
prime, (3) expresses all the local factors by the periodic topological
cyclic homology of the reductions and its Frobenius, as in the construction
of \(L\)-functions by Tabuada \cite{TabuadaWeil}.

\subsection{Independence of the integral model}
\label{subsec:integral-models}
We first recall the results of \cite{Matsu25} for the fields \(K\)
of Notation~\ref{not:intro}, which are also the fields of
\cite[Notation~1.1]{Matsu25}.
Let \(\mathcal T_0\) be a smooth proper
\(\OK\)-linear category and \(\fS=W(k)[[z]]\) the Breuil--Kisin ring, with
\(\OK=\fS/E(z)\). By \cite[Theorems~1.9 and~1.11 and \S3.1]{Matsu25} there is an
integer \(n_0\) such that for \(i\geq n_0\) the group
\(\pi_i\TC^-(\mathcal T_0/\Sph[z];\Zp)\) is a Breuil--Kisin module, its
\(\fS\)-dual \(\pi_i\TC^-(\mathcal T_0/\Sph[z];\Zp)^\vee\) is a
Breuil--Kisin \(G_K\)-module of finite \(E\)-height in the sense of Gao
\cite{Gao}, and its \'etale realization
\(T_{\Ainf}(\pi_i\TC^-(\mathcal T_0/\Sph[z];\Zp)^\vee)\) is a
\(\Zp\)-lattice in a crystalline representation with
\[
 \pi_i\TP(\mathcal T_{0,k};\Zp)^\vee\otimes_{W(k)}\Bcrys\simeq
 T_{\Ainf}\bigl(\pi_i\TC^-(\mathcal T_0/\Sph[z];\Zp)^\vee\bigr)
 \otimes_{\Zp}\Bcrys
\]
compatibly with Frobenius and \(G_K\). In \cite{Matsu25} this was compared
with \(L_{K(1)}K(\mathcal T_{0,C})\) under the assumption that
\(\mathcal T_{0,C}\) has a geometric realization in the sense of Orlov.

\begin{theorem}[Independence of the integral model]
\label{thm:generic-independence}
Let \(\mathcal T_0\) be a smooth proper \(\OK\)-linear category with
generic fibre \(\mathcal T\). For all \(i\), with \(z\mapsto[\pi^\flat]\)
and \(\Phi=\can^{-1}\varphi\),
\[
 \Bigl(\pi_i\bigl(\TC^-(\mathcal T_0/\Sph[z];\Zp)[1/u]\bigr)
   \otimes_{\fS}W(C^\flat)\Bigr)^{\Phi=1}\simeq
 \pi_i\KTCref(\mathcal T_C;\Zp)
\]
compatibly with the action of \(G_{K_\infty}\), where
\(K_\infty=K(\pi^{1/p^\infty})\). For \(i\geq n_0\) there is a
\(G_K\)-equivariant isomorphism
\[
 T_{\Ainf}\bigl(\pi_i\TC^-(\mathcal T_0/\Sph[z];\Zp)^\vee\bigr)[1/p]
 \simeq\bigl(\pi_i\KTCref(\mathcal T_C;\Zp)[1/p]\bigr)^\vee .
\]
Here the duals on the two sides are over \(\fS\) and \(\Qp\),
respectively.
In particular the crystalline representations of \cite{Matsu25} depend
only on the \(K\)-linear category \(\mathcal T\), and
\(\pi_i\KTCref(\mathcal T_C;\Zp)[1/p]\) is crystalline with
\(D_{\mathrm{crys}}\simeq\pi_i\TP(\mathcal T_{0,k};\Zp)[1/p]\).
\end{theorem}

\begin{proof}
Firstly, we prove the first isomorphism. By
Proposition~\ref{prop:generic-descent}, we have
\[
 \KTCref(\mathcal T_C;\Zp)\simeq L_{K(1)}\TC(\mathcal T_{0,\OC};\Zp).
\]
The proof of Proposition~\ref{prop:K1-fibre} identifies the
\(K(1)\)-localization of the two absolute terms of the fibre sequence
for \(\mathcal T_{0,\OC}\) with their completed \(q\)-localizations,
by the same coefficient Bott inversion used there. Thus
\(\KTCref(\mathcal T_C;\Zp)\) is the fibre of \(\can-\varphi\) from
\(\TC^-(\mathcal T_{0,\OC};\Zp)[1/q]^\wedge_p\) to
\(\TP(\mathcal T_{0,\OC};\Zp)[1/q]^\wedge_p\), with its \(G_K\)-action
by naturality.

We write \(N_i^{\mathrm{rel}}=\pi_i(\TC^-(\mathcal T_0/\Sph[z];\Zp)[1/u])\).
Let \(\iota\colon\fS\to\Ainf\) send \(z\) to \([\pi^\flat]\) and fix \(W(k)\).
The map on \(\THH\) is obtained by adjoining the compatible \(p\)-power
roots of \(z\) to \(\Sph[z]\), mapping each \(z^{1/p^n}\) to
the corresponding root of \(\pi\), and using the inverse of the
absolute-to-relative equivalence of \cite[Lemma~2.10]{Matsu25}.
That equivalence is induced by the augmentation of \(\THH\) of the
spherical monoid algebra, which commutes with the \(p\)-power maps on
the monoids. Thus the comparisons commute with \(\can\) and with
cyclotomic Frobenius. The coefficient map on the negative terms is
\(\iota\), and the composite through the relative periodic term by
Frobenius has coefficient map \(\iota\varphi_{\fS}=\varphi_{\Ainf}\iota\).
The relative \(u\) maps to a unit multiple of the absolute \(u\),
since Frobenius sends both to periodic generators and
\(\varphi_{\Ainf}\) is an automorphism. We obtain a map
\[
 a_i\colon N_i^{\mathrm{rel}}\otimes_{\fS,\iota}\Ainf
 \longrightarrow\pi_i(\TC^-(\mathcal T_{0,\OC};\Zp)[1/u]).
\]

Let us prove that \(a_i\) is an isomorphism. In the commuting square for
the linearized Frobenius, the composite from
\(\varphi_{\Ainf}^*(N_i^{\mathrm{rel}}\otimes_{\fS,\iota}\Ainf)\) to
\(\pi_i\TP(\mathcal T_{0,\OC};\Zp)\) is the isomorphism of
\cite[Theorem~2.13, equation~(2.16)]{Matsu25} after the identification
of the periodic terms in its Lemma~2.10. The localized absolute
Frobenius is the isomorphism \cite[equation~(3.7)]{Matsu25}. Both
equations apply after inverting \(u\) in every degree. Thus
\(\varphi_{\Ainf}^*a_i\) is an isomorphism, and so is \(a_i\), since
\(\varphi_{\Ainf}\) is an automorphism. For sufficiently large \(i\)
this is the direct map of \cite[equation~(3.11)]{Matsu25}.
The map \(\fS\to\Ainf\) is flat by \cite[Lemma~4.30]{BMS1}, since
undoing the coefficient Frobenius twist preserves flatness. Thus
the isomorphisms \(a_i\) give an equivalence of the negative spectra
after inverting \(u\) and extending to the absolute coefficient.

Next, we pass to the completions \((-)[1/q]^\wedge_p\). Inverting \(q\)
before \(p\)-completion inverts \(\xi\) and \(u\) in the completed
coefficient. In the categories of circle-equivariant modules,
\(\THH(\mathcal T_0/\Sph[z];\Zp)\) and
\(\THH(\mathcal T_{0,\OC};\Zp)\) belong to the thick subcategories
generated by their respective coefficient modules
\cite[Propositions~2.6 and~2.12]{Matsu25}, where perfectness is used in
the sense of \cite[Definition~1.2]{AMN}. The exact negative and periodic
functors take these generators to the respective coefficient spectra.
They therefore take these thick subcategories into perfect modules.
The functor
\((-)[1/q]^\wedge_p\) and scalar extension to the coefficient with \(q\)
inverted and completed at \(p\) are exact, and they agree on the
coefficient itself. Hence they agree on these module spectra.
The completed negative coefficient has
homotopy \(W(C^\flat)[u^{\pm1}]\), since \(\Ainf[1/q]/p=C^\flat\) and
\(uv=\xi\) with \(\xi\) invertible after completion.
The reduction of \(\fS\to W(C^\flat)\) modulo \(p\) is injective, since the first
nonzero term of a power series in \(k[[z]]\) evaluated at \(\pi^\flat\)
has strictly smaller valuation than all subsequent terms. Thus each
element outside \((p)\) maps to a unit of \(W(C^\flat)\), and the extension
factors through the discrete valuation ring \(\fS_{(p)}\).
Since \(W(C^\flat)\) is \(p\)-torsion free, it is flat over \(\fS_{(p)}\) and
hence over \(\fS\). Extending the comparison after \(u\)-inversion to
the completed coefficient and taking homotopy gives
\[
 N_i=\pi_i\bigl(\TC^-(\mathcal T_{0,\OC};\Zp)[1/q]^\wedge_p\bigr)
 \simeq N_i^{\mathrm{rel}}\otimes_{\fS,\iota}W(C^\flat),
\]
which is finite by \cite[Lemma~2.8]{Matsu25}. The canonical comparison
is an equivalence after inverting \(\xi\) by
\cite[equations~(3.8)--(3.9)]{Matsu25}, so it is an equivalence after
applying \((-)[1/q]^\wedge_p\) as well. The linearized Frobenius is
invertible there by \cite[equation~(3.7)]{Matsu25} and extension of
scalars. Thus \(\Phi=\can^{-1}\varphi\) acts bijectively and
semilinearly on \(N_i\). By Lemma~\ref{lem:lang}, \(1-\Phi\) is
surjective on \(N_{i+1}\). The long exact sequence of the fibre
therefore identifies \(L_i=\pi_i\KTCref(\mathcal T_C;\Zp)\) with
\(N_i^{\Phi=1}\). The map from \(L_i\) to the absolute \(N_i\) is
\(G_K\)-equivariant. Since \(G_{K_\infty}\) fixes the chosen roots
and hence \(\iota\), the relative expression for \(N_i\) is
\(G_{K_\infty}\)-equivariant. This proves the first isomorphism.

We turn to the second assertion. We take \(n_0\) large enough for
multiplication by \(u\) to induce isomorphisms in degrees at least
\(n_0\) in both negative terms \cite[Lemmas~2.8 and~3.4]{Matsu25}.
Let \(i\geq n_0\). Write \(c\) for the canonical map from
\(\pi_i\TC^-(\mathcal T_0/\Sph[z];\Zp)\) to
\(\pi_i\TP(\mathcal T_0/\Sph[z];\Zp)\) and \(f\) for the linearization
of Frobenius with the same target. The relative homotopy of the
negative term is finitely presented over the noetherian ring \(\fS\).
Its dual is the kernel of the map of finite free duals of a finite
presentation, and this kernel commutes with extension to both
\(\Ainf\) and \(W(C^\flat)\), by flatness. Write
\(U_i=\pi_i\TC^-(\mathcal T_{0,\OC};\Zp)\). Using \(u\)-stability in
these degrees, we obtain
\[
 \Ainf\otimes_{\fS,\iota}\pi_i\TC^-(\mathcal T_0/\Sph[z];\Zp)^\vee
 \simeq\operatorname{Hom}_{\Ainf}(U_i,\Ainf),
\]
which is the comparison of \cite[equation~(3.12)]{Matsu25}. The
same finite presentation gives a canonical isomorphism
\[
 W(C^\flat)\otimes_{\Ainf}\Hom_{\Ainf}(U_i,\Ainf)
 \xrightarrow{\ \sim\ }\Hom_{W(C^\flat)}(N_i,W(C^\flat)).
\]
The action of \(G_K\) on the left is obtained from
the contragredient action on the absolute \(U_i\) by
\cite[equation~(3.12) and Theorem~3.6]{Matsu25}, so this last
isomorphism is equivariant by naturality of evaluation.

Next, we compute the Frobenius. Over \(W(C^\flat)\), the map \(c^{-1}f\) is the
linearization of \(\Phi\). Dualizing its inverse gives
\(c^\vee(f^\vee)^{-1}\), as in \cite[equation~(2.13)]{Matsu25}.
The two commutative squares for \(\can\) and \(\varphi\) identify
the associated semilinear operator on \(\Hom_{W(C^\flat)}(N_i,W(C^\flat))\)
with
\[
 \ell\longmapsto\varphi_{\mathrm{Witt}}\circ\ell\circ\Phi^{-1},
\]
where \(\varphi_{\mathrm{Witt}}\) is the Witt vector Frobenius on
\(W(C^\flat)\). The fixed module of this operator is the \'etale realization
\(T_{\Ainf}(\pi_i\TC^-(\mathcal T_0/\Sph[z];\Zp)^\vee)\)
by \cite[\S3.1]{Matsu25}. By Lemma~\ref{lem:lang}, multiplication gives
\[
 W(C^\flat)\otimes_{\Zp}L_i\simeq N_i,\qquad
 \Phi=\varphi_{\mathrm{Witt}}\otimes 1.
\]
A fixed functional takes \(L_i\) into
\(W(C^\flat)^{\varphi_{\mathrm{Witt}}=1}=\Zp\). Conversely, every
\(\Zp\)-linear functional on \(L_i\) extends uniquely to a fixed
\(W(C^\flat)\)-linear functional. Restriction and extension commute
with \(G_K\) on the absolute modules. Since \(L_i\) is finite over
\(\Zp\), inverting \(p\) gives the asserted perfect pairing and the
second isomorphism.

Finally, \(\pi_i\TP(\mathcal T_{0,k};\Zp)\) is finite over \(W(k)\).
Indeed, the periodic term is perfect over \(\TP(k;\Zp)\) by
\cite[Theorem~3.3 with \(H=S^1\)]{AMN}, and the homotopy of the
coefficient is \(W(k)[\sigma_k^{\pm1}]\) by
\cite[Proposition~6.2]{BMS2}. Dualizing a finite free presentation
shows that its \(W(k)\)-linear dual, after inverting \(p\), is the
\(K_0\)-linear dual of its rationalization. Thus dualizing the
Frobenius- and \(G_K\)-equivariant \(\Bcrys\)-comparison of
\cite[Theorem~1.11(1)]{Matsu25} and using double-dual evaluation gives
the crystalline comparison for \(i\geq n_0\).
To treat all degrees, multiplication by the coefficient Bott
class on the generic fibre gives the integral twist by \(\Zp(1)\)
on shifting the degree by two. On the special fibre the canonical map
is an equivalence after inverting \(p\). In fact, the circle-equivariant
\(\THH(k;\Zp)\)-module \(\THH(\mathcal T_{0,k};\Zp)\) belongs to the
thick subcategory generated by \(\THH(k;\Zp)\)
\cite[Theorem~3.2 and proof of Theorem~3.3]{AMN}. The canonical map on
the generator is an equivalence after inverting \(p\), since \(uv\)
is a unit times \(p\) and \(\can(v)=\sigma_k^{-1}\)
\cite[Propositions~6.2--6.3]{BMS2}. Exactness gives the result on the
whole thick subcategory. In the preceding crystalline comparison the
covariant Frobenius on the special fibre is this composite
\(\varphi\can^{-1}\), as the relative canonical and cyclotomic maps
commute with specialization at \(z=0\)
\cite[equation~(2.11) and proof of Theorem~2.14]{Matsu25}.
The degree-two
generator \(\sigma_k\) of \(\TP(k;\Zp)\) comes from
\(\TP(\mathbf F_p;\Zp)\). There one has \(uv=p\),
\(\can(v)=\sigma^{-1}\) and \(\varphi(v)=p\sigma^{-1}\)
\cite[\S IV.4, after Corollary~IV.4.16]{NSCyclotomic}.
It follows by naturality
that \(\varphi\can^{-1}(\sigma_k x)=
p^{-1}\sigma_k(\varphi\can^{-1})(x)\) on the rational periodic term.
The covariant Frobenius on \(D_{\mathrm{crys}}(\Qp(1))\) is
\(p^{-1}\varphi_{K_0}\), so the generic and special fibre shifts
agree under \(D_{\mathrm{crys}}\). This proves the crystalline
comparison in every degree.
\end{proof}